\documentclass[11pt]{article}
\usepackage[letterpaper,margin=1in]{geometry}
\usepackage[square,comma,sort&compress]{natbib}
\usepackage{amsmath,amsthm}
\usepackage{fontspec,unicode-math}
\usepackage{float}
\usepackage[bookmarksnumbered,bookmarksopen,unicode]{hyperref}
\usepackage{booktabs,tabularx,xcolor,placeins,needspace,graphicx}
\usepackage{algorithm,algpseudocode,tikz}
\usetikzlibrary{arrows.meta,calc}
\usepackage{aliascnt}
\usepackage[capitalise,nameinlink,noabbrev]{cleveref}
\makeatletter
\providecommand{\theHALG@line}{}
\renewcommand{\theHALG@line}{\thealgorithm.\arabic{ALG@line}}
\makeatother
\definecolor{paperdarkblue}{HTML}{17365D}
\newcommand{\papertitle}{The Optimal \texorpdfstring{$T^{-4}$}{T⁻⁴} Rate for Linear-Oracle Optimization\texorpdfstring{\\}{ }over Strongly Convex Sets}
\newcolumntype{Y}{>{\raggedright\arraybackslash}X}

\newif\ificmlversion
\NewDocumentEnvironment{widetable}{O{htbp}}
  {\ificmlversion\begin{table*}[t]\else\begin{table}[#1]\fi}
  {\ificmlversion\end{table*}\else\end{table}\fi}
\NewDocumentEnvironment{widefigure}{O{htbp}}
  {\ificmlversion\begin{figure*}[t]\else\begin{figure}[#1]\fi}
  {\ificmlversion\end{figure*}\else\end{figure}\fi}
\NewDocumentEnvironment{widealgorithm}{O{htbp}}
  {\ificmlversion\begin{algorithm*}[t]\else\begin{algorithm}[#1]\fi}
  {\ificmlversion\end{algorithm*}\else\end{algorithm}\fi}

\newcommand{\R}{\mathbb R}
\newcommand{\E}{\mathbb E}
\newcommand{\eps}{\varepsilon}
\newcommand{\Tr}{\mathord{\text{\normalfont\textsc{Tr}}}}
\newcommand{\diam}{\operatorname{diam}}
\newcommand{\LMO}{\mathtt{LMO}}
\newcommand{\proj}{\operatorname{proj}}
\newcommand{\norm}[1]{\lVert #1\rVert}
\newcommand{\ip}[2]{\langle #1,#2\rangle}
\newcommand{\one}{\mathbf 1}
\DeclareMathOperator*{\argmin}{arg\,min}
\DeclareMathOperator{\sgn}{sign}
\providecommand{\doi}[1]{\href{https://doi.org/#1}{\nolinkurl{doi:#1}}}

\theoremstyle{plain}

\newcommand{\newsharedtheorem}[2]{%
  \newaliascnt{#1}{theorem}%
  \newtheorem{#1}[#1]{#2}%
  \aliascntresetthe{#1}}
\newsharedtheorem{lemma}{Lemma}
\newsharedtheorem{proposition}{Proposition}
\newsharedtheorem{corollary}{Corollary}
\theoremstyle{definition}
\newsharedtheorem{definition}{Definition}
\theoremstyle{plain}
\crefname{lemma}{Lemma}{Lemmas}
\crefname{proposition}{Proposition}{Propositions}
\crefname{corollary}{Corollary}{Corollaries}
\crefname{definition}{Definition}{Definitions}
\crefname{algorithm}{Algorithm}{Algorithms}
\Crefname{algorithm}{Algorithm}{Algorithms}
\crefname{appendix}{Appendix}{Appendices}
\Crefname{appendix}{Appendix}{Appendices}
\crefname{subappendix}{Appendix}{Appendices}
\Crefname{subappendix}{Appendix}{Appendices}
\crefname{subsubappendix}{Appendix}{Appendices}
\Crefname{subsubappendix}{Appendix}{Appendices}
\AddToHook{cmd/appendix/after}{%
  \crefalias{section}{appendix}%
  \crefalias{subsection}{subappendix}%
  \crefalias{subsubsection}{subsubappendix}}

\newif\ifproofsinappendix
\proofsinappendixfalse
\newcommand{\savedhead}{}
\newtheorem*{restatedclaim}{\savedhead}
\newif\ifrepeatingclaim
\makeatletter
\NewDocumentEnvironment{restatable}{m o m +b}{%
  \expandafter\gdef\csname claimbody@#3\endcsname{%
    \begingroup\repeatingclaimtrue\let\label\@gobble
    \renewcommand{\savedhead}{\Cref{#3}}%
    \IfValueTF{#2}{\begin{restatedclaim}[#2]}{\begin{restatedclaim}}%
    #4\end{restatedclaim}\endgroup}%
  \IfValueTF{#2}{\begin{#1}[#2]}{\begin{#1}}\label{#3}#4\end{#1}}{}
\makeatother
\NewDocumentCommand{\restateclaim}{m}{%
  \ifcsname claimbody@#1\endcsname\csname claimbody@#1\endcsname
  \else\PackageError{restatable}{No restatable claim with label #1}{}\fi}
\newcommand{\claimequation}[2]{\ifrepeatingclaim
  \begin{equation*}#2\tag{\ref*{#1}}\end{equation*}\else
  \begin{equation}\label{#1}#2\end{equation}\fi}
\makeatletter
\NewDocumentCommand{\proofpointer}{m m}{\par
  \begingroup\normalfont\topsep6\p@\@plus6\p@\relax
  \trivlist\item[\hskip\labelsep\itshape#1\@addpunct{.}]\ignorespaces
  See #2.\endtrivlist\endgroup\@endpefalse}
\makeatother
\NewDocumentCommand{\proofin}{m}{\proofpointer{\proofname}{\cref{#1}}}
\NewDocumentCommand{\proofref}{m m}{\proofpointer{\proofname}%
  {\ifproofsinappendix\cref{proof:#1}\else\cref{#2}\fi}}
\ExplSyntaxOn
\seq_new:N \g_paper_proofs_seq
\bool_new:N \g_paper_proofs_printed_bool
\cs_new_protected:Npn \paper_proof_inline:nn #1#2
  { \begin{proof}[Proof~of~\cref{#1}] #2 \end{proof} }
\cs_new_protected:Npn \paper_proof_defer:nn #1#2
  {
    \proofpointer{Proof~of~\cref{#1}}{\cref{proof:#1}}
    \seq_gput_right:Nn \g_paper_proofs_seq
      {
        \subsection{Proof~of~\texorpdfstring{\cref{#1}}{\ref*{#1}}}\label{proof:#1}
        \cs_if_exist:cT { claimbody@#1 } { \use:c { claimbody@#1 } }
        \begin{proof} #2 \end{proof}
      }
  }
\NewDocumentEnvironment{paperproof}{O{auto} m +b}
  {
    \str_case:nnF {#1}
      {
        {inline}{\paper_proof_inline:nn {#2}{#3}}
        {appendix}{\paper_proof_defer:nn {#2}{#3}}
        {auto}{\bool_if:NTF \g_paper_proofs_printed_bool
          {\paper_proof_inline:nn {#2}{#3}}
          {\ifproofsinappendix
            \paper_proof_defer:nn {#2}{#3}
            \else\paper_proof_inline:nn {#2}{#3}\fi}}
      }
      {\PackageError{proof-placement}{Unknown~proof~placement:~#1}
        {Use~auto,~inline,~or~appendix.}}
  }{}
\NewDocumentCommand{\PrintDeferredProofs}{}
  {
    \bool_gset_true:N \g_paper_proofs_printed_bool
    \seq_if_empty:NF \g_paper_proofs_seq
      {
        \section{Proofs~of~the~main~results}\label{app:deferred-proofs}
        \seq_map_inline:Nn \g_paper_proofs_seq {##1}
        \seq_gclear:N \g_paper_proofs_seq
      }
  }
\AtEndDocument{
  \seq_if_empty:NF \g_paper_proofs_seq
    {\PackageError{proof-placement}{Deferred~proofs~were~not~printed}
      {Call~PrintDeferredProofs~after~the~last~deferred~proof.}}
}
\ExplSyntaxOff

\algrenewcommand\algorithmicrequire{\textbf{Input}}
\algrenewcommand\algorithmicensure{\textbf{Output}}
\newcommand{\ReturnIf}[2]{\State \textbf{if} #1 \textbf{then return} #2}
\newcommand{\modelcall}{\textsc{DualProject}}

\DeclareRobustCommand{\leanverified}{%
  \mbox{\normalfont\footnotesize\hyperref[sec:verification]{[\textsc{Lean}]}}}
\proofsinappendixfalse
\hypersetup{colorlinks=true,allcolors=paperdarkblue,
  pdftitle={\papertitle},
  pdfauthor={Sebastian Pokutta},
  pdfsubject={Matching oracle complexity for smooth strongly convex minimization}}

\title{\papertitle}
\author{Sebastian Pokutta\\[2pt]\normalsize Zuse Institute Berlin and TU Berlin\\
  \normalsize\href{mailto:pokutta@zib.de}{\texttt{pokutta@zib.de}}}
\date{December 10, 2026}

\begin{document}
\maketitle

\begin{abstract}
Frank--Wolfe with exact line search or short steps can exhibit an objective
error of $\Omega(T^{-2})$ after $T$ iterations, even for a quadratic over the
$\ell_2$-ball in $\R^2$ \citep{halbey2026lower}, matching the short-step upper bound of
\citet{garber2015faster}. For methods that may query arbitrary linear
directions, \citet{grimmer2026lower} and \citet{pokutta2026randomized} prove
lower bounds of order $LD^2/T^2$, where $D$ is the diameter of their hard set.
These sets must shrink with the horizon: at fixed set curvature $\alpha$ their
diameter is $\Theta(1/(\alpha T))$, which turns the bound into order $T^{-4}$.
For any prescribed $\alpha$ and $D$, however, these constructions exist only
for horizons $T=O(1/(\alpha D))$ and give no rate as $T\to\infty$, so the
optimal rate at fixed geometry was open. We fix $\alpha$ and $D$
independently of $T$, with $0<\alpha D<2$ (every $\alpha$-strongly convex set
has $\alpha D\le2$, with equality only for balls, where the rate is linear),
together with the smoothness $L$ and the strong convexity $\mu\in(0,L]$ of the
objective. In this setting, we give a deterministic algorithm that, in every
dimension, attains objective error
$O(T^{-4})$ after a total of $T$ gradient evaluations and linear
minimizations, only $O(\kappa\log T)$ of which are gradient evaluations, where
$\kappa=L/\mu$; an accelerated outer loop lowers this to
$O(\sqrt\kappa\log T)$ and improves the dependence of the constant on
$\kappa$. We prove a matching lower bound of $\Omega(T^{-4})$ on the
expected error of every randomized method, on one distribution of instances
for each $T$; mixing these distributions over dyadic horizons gives a single
distribution on which the bound holds for every $T$ up to a factor
$(\log T)^2$. In contrast, even exact fully corrective Frank--Wolfe can
leave error $\Omega(T^{-2})$ after $T$ atom additions. Finally, both
bounds extend to $(\alpha,q)$-uniformly convex sets with $q\ge2$: for
$2^q\alpha D^{q-1}\le1$ the optimal rate is $T^{-(q+2)/(q-1)}$, which improves
the Frank--Wolfe rate $T^{-q/(q-1)}$ by a factor $T^{-2/(q-1)}$.
\end{abstract}

\section{Introduction}\label{sec:intro}

We consider the optimization problem
\begin{equation}
\label{eq:mainProb}
    \min_{x \in S} f(x),
\end{equation}
where $S$ is an $\alpha$-strongly convex set of diameter $D$ and $f$ is an $L$-smooth and $\mu$-strongly convex function. Conditional gradients \citep{levitin1966constrained} and Frank--Wolfe style algorithms \citep{frank1956algorithm} are projection-free and typically access the feasible set $S$ by minimizing linear functions over it: at a point $x$, the method minimizes $\langle\nabla f(x),s\rangle$
over $s\in S$ and moves toward the point returned. For this class, the
classical Frank--Wolfe algorithm with short steps attains objective error
$O(T^{-2})$ after $T$ iterations \citep{garber2015faster}. Is that exponent a limitation of linear oracle access, or of how Frank--Wolfe chooses its queries?

It is a limitation of the update. We show that when the objective
smoothness $L$, its strong convexity $\mu$, the set curvature $\alpha$ and
the diameter $D$ are prescribed with $0<\alpha D<2$, the optimal worst-case
expected error after $T$ oracle calls is of order $T^{-4}$. Equivalently,
for every sufficiently small $\eps>0$, the minimum number of oracle calls
that guarantees expected objective error at most $\eps$ is
\begin{equation}\label{eq:intro-rate}
 \Theta_{L,\mu,\alpha,D}(\eps^{-1/4}).
\end{equation}
The upper bound holds in every dimension and is attained by a new algorithm;
the lower bound allows arbitrary randomized methods and arbitrary query
points. The constants in the two bounds need not have the same dependence on
the four parameters.

Lower bounds also differ in what may depend on the horizon $T$. Following the distinction between horizon-dependent and fixed-objective worst-case rates in \citet{pokutta2026nesterov}, we call the worst case over instances that may be chosen after $T$, with $L$, $\mu$, $\alpha$ and $D$ fixed, the \emph{horizon-dependent complexity} $V_T(L,\mu,\alpha,D)$ (\cref{sec:model}). Our lower bound is of this type: its parameters do not depend on $T$, but its instances do, since their dimension $64(T+1)+2$ grows with $T$ and the part of the set that encodes the hidden optimizer has size of order $1/(\alpha T)$. In the lower bounds of \citet{grimmer2026lower} and \citet{pokutta2026randomized} even the parameters depend on $T$, as for fixed $\alpha$ the diameter of the constructed sets shrinks like $1/(\alpha T)$. A \emph{horizon-independent} lower bound, in contrast, fixes one distribution over instances before $T$ and bounds the error for every $T$ simultaneously. Mixing our distributions over dyadic horizons gives such a bound up to a factor $(\log T)^2$ (\cref{prop:horizon} in \cref{app:horizon}); each single instance of our construction, however, is eventually easy, e.g., for Frank--Wolfe, since its unconstrained minimizer lies outside the set.

\subsection*{Related work}

With exact projections onto $S$, problem \eqref{eq:mainProb} is well
understood. Let $\kappa=L/\mu$ denote the \emph{condition number}. After $T$ gradient and projection steps,
projected gradient descent has objective error $O((1-1/\kappa)^T)$
(\cref{prop:proj-oracle} with exact projections), and Nesterov's
accelerated projected gradient method has error $O((1-1/\sqrt\kappa)^T)$.
If only a linear minimization oracle (LMO) for $S$ is available,
conditional gradient or Frank--Wolfe methods
\citep{frank1956algorithm,levitin1966constrained} are the standard choice.
For a short introduction see \citet{pokutta2024intro};
\citet{jaggi2013revisiting} provides a modern treatment trading off sparsity
vs.\ error, \citet{lacoste2015global} compare away, pairwise and
fully-corrective steps on polytopes, and \citet{braun2025conditional} provide
a comprehensive overview of Frank--Wolfe-like methods. If $S$ is strongly convex, short steps give error
$O(T^{-2})$ after $T$ iterations, each with one gradient and one LMO call
\citep{garber2015faster}. One can also keep projected gradient descent and
compute each projection approximately with LMO calls. Conditional gradient
sliding \citep{lan2016sliding} does this with an accelerated outer loop:
it uses only $O(\sqrt\kappa\log T)$ gradients, but its guarantee after $T$
LMO calls is only $O(LD^2/T)$, since its analysis does not use the curvature of
$S$.

These upper bounds are complemented by lower bounds. On a Euclidean ball,
\citet[Theorem~6]{halbey2026lower} give, for each horizon, an initialization from
which ordinary FW with short steps or exact line search has error
$\Omega(T^{-2})$, and \citet[Theorem~1]{pokutta2026sharp} gives a single initialization, independent of the horizon, with the same rate. For unrestricted methods, \citet{grimmer2026lower} and
\citet{pokutta2026randomized} prove lower bounds of order $LD_T^2/T^2$,
where $D_T$ is the diameter of the constructed set. This needs care: at
fixed curvature $\alpha$ the constructed diameter is
$D_T=\Theta(1/(\alpha T))$, so the instance and its diameter are not chosen
independently. Substituting $D_T$ gives $LD_T^2/T^2=\Theta(L/(\alpha^2T^4))$,
an effective lower bound of order $T^{-4}$ (\cref{tab:comparison}), but
not a lower bound at an independently prescribed diameter $D$. Moreover,
\citet{grimmer2026lower} choose an instance for each deterministic method,
whereas \citet{pokutta2026randomized} chooses a
distribution before the method draws its random seed (\cref{sec:earlier}).
This raises an important question: if $L$, $\mu$, $\alpha$ and $D$ are
fixed independently of $T$, what is the optimal rate?

\subsection*{Contribution}

Our contributions can be roughly summarized as follows. If not stated otherwise we consider Problem~\eqref{eq:mainProb} and in particular $f$ and $S$ are strongly convex; see also \Cref{tab:comparison} for a comparison.

\paragraph{New algorithm with $O(T^{-4})$ convergence.} In \Cref{sec:algorithm} we first design a new algorithm (\cref{alg:outer}) that achieves an $O(T^{-4})$ convergence rate in the total number $T$ of gradient evaluations and LMO calls, uniformly over all instances with given $L$, $\mu$, $\alpha$ and $D$, in every dimension and from every feasible starting point. More precisely, after at most $T$ oracle calls it returns $x_T\in S$ with
\[
 f(x_T)-f^\star\ \le\ C\left(1+\frac{128}{(\alpha D)^3}\right)^{4}\kappa^{5}\,\frac{L}{\alpha^2T^4}\qquad(T\ge2)
\]
for an absolute constant $C$, and only $O(\kappa\log T)$ of these calls are gradient evaluations (\cref{thm:upper}). We emphasize that this rate is neither in conflict with the lower bounds of \citet{halbey2026lower}, as our algorithm is not the vanilla Frank--Wolfe algorithm, nor with \citet{grimmer2026lower} as their lower bound, after substituting the diameter $D_T=\Theta(1/(\alpha T))$ of their construction, is also of order $T^{-4}$ for fixed $\alpha$, as we discussed before. Our algorithm is in some sense dual to conditional gradient sliding of \citet{lan2016sliding}: we run an unaccelerated projected gradient algorithm with approximate projections, whereas conditional gradient sliding accelerates the outer loop and solves the projection subproblems with Frank--Wolfe steps in the primal. However, the key point is that in order to leverage the geometric structure of the feasible region, i.e., its strong convexity, we solve the \emph{dual} of the projection problem approximately with an accelerated gradient method, which only accesses the feasible region through an LMO. Fixing a given gradient of $f$ leaves a Euclidean projection problem, and each such approximate projection needs only $O_{\alpha,D}(\delta^{-1/4})$ linear minimizations for an additive error $\delta$ in the projection \emph{objective}; as the outer iterations decrease $\delta$ geometrically, the sum of their costs has the same exponent, which yields the $T^{-4}$ rate. A significant challenge lies now in dealing with these approximate solutions to the dual as they do not directly provide points in $S$ (i.e., we might be primal infeasible), and we need to restore feasibility without deteriorating the solution quality.

In \Cref{sec:accelerated} we then improve the parameter dependence by also running the outer loop via an accelerated method, namely the restarted outer loop of conditional gradient sliding \citep{lan2016sliding} with our approximate projections as subproblems. This lowers the number of gradient evaluations from $O(\kappa\log T)$ to $O(\sqrt\kappa\log T)$, the order of Nesterov's accelerated projected gradient method with exact projections, and the power of $\kappa$ in the leading coefficient from $\kappa^{5}$ to $\kappa^{3/2}$ (\cref{prop:accelerated}): after at most $T$ oracle calls,
\[
 f(x_T)-f^\star\ \le\ C\left(1+\frac{128}{(\alpha D)^3}\right)^{4}\kappa^{3/2}\,\frac{L}{\alpha^2T^4}
\]
for all $T\ge T_0$, where $C$ is an absolute constant and the threshold $T_0$ depends only on $\kappa$ and $\alpha D$ through a lower-order logarithmic term. Whether this dependence on $\kappa$ and $\alpha D$ is optimal remains open.

\paragraph{An $\Omega(T^{-4})$ lower bound for arbitrary $\alpha$ and $D$.}
In \Cref{sec:lower} we then provide a new lower bound of $\Omega(T^{-4})$ based on the constructions of \citet{grimmer2026lower} and \citet{pokutta2026randomized}, however breaking the dependence between $\alpha$ and $D$ and allowing them to be chosen arbitrarily, apart from the necessary condition that $D \leq 2/\alpha$ due to strong convexity of $S$ (see e.g., \citet[Section~2.2.3]{braun2025conditional}); at $\alpha D=2$ the set $S$ is a ball that is determined by two linear minimizations, so projections are explicit and the rate is linear (\cref{prop:ball}); we therefore assume $\alpha D<2$. To this end, we enlarge the permuted sets of \citet{grimmer2026lower} by two coordinates, which let us set the diameter without revealing the hidden optimizer: every linear query to the enlarged set can be answered using at most one query to the original set. This way we can then apply the distributional estimate of \citet{pokutta2026randomized}. For every randomized method that makes $T$ oracle calls we obtain (\cref{thm:lower})
\[
 \E[f(\widehat x_T)-f^\star]\ \ge\ c_0L\min\left\{\frac{D^2}{(T+1)^2},\frac{(1-\alpha D/2)^3}{\alpha^2(T+1)^4}\right\}
\]
for an absolute constant $c_0>0$, on one distribution of instances for each $T$, all of which attain the prescribed $L$, $\mu$, $\alpha$ and $D$ exactly. Together with the upper bound this shows that $T^{-4}$ is the optimal rate for fixed parameters (\cref{cor:main}). This lower bound is horizon-dependent in the sense discussed above, as the distribution depends on $T$. By mixing these distributions over dyadic horizons, we also obtain a horizon-independent lower bound: one distribution $P$, fixed before $T$, such that every randomized method satisfies for all $T\ge1$ (\cref{prop:horizon})
\[
 \E_{P,U}[f(\widehat x_T)-f^\star]\ \ge\ \frac{3c_0}{8\pi^2(2+\log_2T)^2}\,L\min\left\{\frac{D^2}{(T+1)^2},\frac{(1-\alpha D/2)^3}{\alpha^2(T+1)^4}\right\},
\]
i.e., up to a factor $(\log T)^2$ the rate $T^{-4}$ persists even if the instance distribution may not depend on the horizon. Both bounds are distributional and therefore also give randomized and deterministic lower bounds, as distributional lower bounds imply randomized ones and these imply deterministic ones; see \citet[Appendix~A.1]{pokutta2026randomized} for an in-depth discussion.

\paragraph{An $\Omega(T^{-2})$ lower bound for Fully-corrective Frank--Wolfe (FCFW).}
Given that projected gradient descent with exact projections already achieves a linear rate and the lower bound of $\Omega(T^{-4})$ from \Cref{sec:lower}, it is tempting to suspect that already the Fully-corrective Frank--Wolfe (FCFW) algorithm of \citet{holloway1974extension} (see also \citet{lacoste2015global}) achieves an $O(T^{-4})$ rate, as in each step it minimizes $f$ exactly over the convex hull of all atoms collected so far. We show that this is not the case by establishing a new lower bound for FCFW on strongly convex sets of $\Omega(T^{-2})$ in \Cref{sec:fcfw}: for every horizon $T$ there is a body with fixed $\alpha$ and $D$ on which exact FCFW, even with free corrections, still has error $\Omega(T^{-2})$ after $T$ atom additions (\cref{thm:fcfw}). Here $T$ counts atom additions, i.e., LMO calls, while all corrections are free; since every addition requires an LMO call, counting only additions makes the lower bound stronger.

\paragraph{The optimal rate for uniformly convex sets.}
Both bounds extend to $(\alpha,q)$-uniformly convex sets with $q\ge2$, a class that contains the strongly convex sets as the case $q=2$ (see \eqref{eq:uc}). On such sets Frank--Wolfe with short steps or exact line search has error $O(T^{-q/(q-1)})$ for strongly convex $f$ \citep[Theorem~2.9]{kerdreux2021projection}. We show that the optimal rate for fixed parameters with $2^q\alpha D^{q-1}\le1$ is
\[
 \Theta\bigl(T^{-(q+2)/(q-1)}\bigr)
\]
(\cref{thm:uc,cor:uc}); the upper bound holds for all $\alpha$ and $D$. For the upper bound, the dual of the projection problem is smooth only up to an additive error, and our algorithm applies with correspondingly longer stages. For the lower bound, the hard family of \Cref{sec:lower} is modified so that its hidden part has a smaller diameter; the modified sets can still be simulated after a short first phase that locates the modified coordinates. The exponent equals $4$ for $q=2$ and decreases to $1$ as $q\to\infty$. The optimal rate improves the Frank--Wolfe rate by the factor $T^{-2/(q-1)}$, and it is the square of the Frank--Wolfe rate only for $q=2$.

\begin{widetable}
\centering\small
\caption{Objective error after $T$ steps. For the three
Frank--Wolfe variants (short steps, exact line search, and full correction),
$T$ counts iterations; each iteration adds at most one atom, i.e., uses one LMO call,
and for full correction the minimization over the collected atoms is assumed
to be at no computational cost. For \citet{grimmer2026lower}, $T$ counts rounds in which the method
may choose its LMO direction after seeing the current gradient; one such
round takes two oracle calls in our model. For \citet{pokutta2026randomized}
and for this paper, $T$ counts oracle calls as in \cref{sec:model}. For
\citet{grimmer2026lower} and \citet{pokutta2026randomized}, $D_T$ is the \emph{constructed} diameter, so the
two forms of their error bound describe the same scale rather than two
independent guarantees. In the last row, $D$ and $\alpha$ are prescribed
independently of $T$, with $0<\alpha D<2$.} \medskip
\label{tab:comparison}
\setlength{\tabcolsep}{4pt}
\renewcommand{\arraystretch}{1.14}
\begin{tabularx}{\linewidth}{@{}>{\raggedright\arraybackslash}p{.29\linewidth}Y
 >{\raggedright\arraybackslash}p{.19\linewidth}>{\raggedright\arraybackslash}p{.18\linewidth}@{}}
\toprule
Result & Method & Geometry & Error bound\\
\midrule
\citet{garber2015faster} & Short-step Frank--Wolfe
  & Strongly convex set & $O(T^{-2})$\\
\citet{halbey2026lower}; one start for all $T$: \citet{pokutta2026sharp} & Exact-line-search or short-step Frank--Wolfe
  & $\ell_2$-ball & $\Omega(T^{-2})$\\
\textbf{This paper (\Cref{thm:fcfw})}  & Fully-corrective FW
  & Given $\alpha,D$ & $\Omega(T^{-2})$\\
\citet{grimmer2026lower} & Unrestricted deterministic method
  & $\alpha D_T=\Theta(1/T)$ & $\Omega(LD_T^2/T^2)$\newline $=\Omega(L/(\alpha^2T^4))$\\
\citet{pokutta2026randomized} & Unrestricted randomized method
  & $\alpha D_T=\Theta(1/T)$ & $\Omega(LD_T^2/T^2)$\newline $=\Omega(L/(\alpha^2T^4))$\\
\textbf{This paper (\Cref{thm:upper,thm:lower})} & \cref{alg:outer} (upper bound); every randomized method (lower bound)
  & Given $\alpha,D$ & $\Theta_{\kappa,\alpha D}(L/(\alpha^2T^4))$\\
\bottomrule
\end{tabularx}
\end{widetable}

\subsection*{Outline}
In \Cref{sec:model} we introduce the notation, the oracle model and the
complexity $V_T$, and in \Cref{sec:results} we state our main results.
\Cref{sec:algorithm} presents the algorithm: the outer projected gradient
step, the approximate projection computed in the dual (\cref{alg:inner}),
the outer loop with the proof of the upper bound (\cref{alg:outer}), and
the accelerated outer loop. In \Cref{sec:lower} we prove the matching lower
bound, and in \Cref{sec:fcfw} the $\Omega(T^{-2})$ lower bound for
Fully-corrective Frank--Wolfe.
The appendix collects the proofs of the geometric facts (\cref{app:geometry}), the remaining proofs for the algorithm, the separate counting of projections and linear minimizations together with improvements for actual implementations, in particular a compact update that reuses oracle answers and a backtracking variant that does not need $L$ (\cref{sec:implementation}), the proofs for uniformly convex sets (\cref{app:uniform}), and the scope of the formal verification (\cref{sec:verification}).

\ificmlversion\else
\paragraph{Historical note.}
After submitting the first version of this paper to arXiv, we learned
that \citet{grimmer2026lower} had concurrently worked on an extension and developed
an accelerated LMO method for perfectly conditioned objectives
($\mu=L$) over strongly convex sets (see v3;
\citet[Theorem~4.1]{grimmer2026lowerrev}). As in the quadratic case
at the end of \Cref{sec:upper}, one initial first-order evaluation suffices.
With $m$ additional LMO calls, their method attains objective error
$O(L/(\alpha^2 m^4))$ without the diameter-dependent factor in our bound
for this case. Our upper bounds also cover $\mu<L$ and extend to uniformly
convex sets.
\fi

\section{Preliminaries}\label{sec:model}

\paragraph{Notation.} All norms are Euclidean, $B(c,r)$ denotes the closed ball
with center $c$ and radius $r$, and $[t]_+=\max\{t,0\}$. The projection onto a
segment $[a,b]$ with $a\ne b$ is given in closed form by
\begin{equation}\label{eq:segment}
 \proj_{[a,b]}(y)=a+
 \min\!\left\{1,\max\!\left\{0,\frac{\ip{y-a}{b-a}}{\norm{b-a}^2}\right\}\right\}(b-a),
\end{equation}
and $\proj_{[a,a]}(y)=a$. In an arbitrary finite dimension $n$, let
$S\subset\R^n$ be compact and convex with diameter $D>0$, let
$\sigma_S(p)=\max_{s\in S}\ip ps$ be its support function, and let
$f^\star=\min_{x\in S}f(x)$. The \emph{primal gap} of $x\in S$ is
$f(x)-f^\star$, and for iterates $x_k$ we write $H_k=f(x_k)-f^\star$. A function
$f:\R^n\to\R$ is \emph{$L$-smooth} if its gradient is $L$-Lipschitz, and it is
\emph{$\mu$-strongly convex} if
\[
 f(z)\ge f(x)+\ip{\nabla f(x)}{z-x}+\tfrac{\mu}{2}\norm{z-x}^2
 \qquad(x,z\in\R^n).
\]
For sets we use the following notion of strong convexity.
\begin{definition}[Strong convexity of a set]\label{def:set}
A set $S$ is
\emph{$\alpha$-strongly convex} if, for every $x,z\in S$ and $\theta\in[0,1]$,
\[
 B\!\left((1-\theta)x+\theta z,\,
          \tfrac{\alpha}{2}\theta(1-\theta)\norm{x-z}^2\right)\subseteq S .
\]
\end{definition}
With this convention $D\le 2/\alpha$, and at equality $S$ is a ball; this is
standard (see, e.g., \citet[Section~2.2.3]{braun2025conditional}), and for
completeness we provide a proof in \cref{app:geometry}. Throughout, we assume that $S$ is
$\alpha$-strongly convex with diameter $D$, and $f$ is $L$-smooth and
$\mu$-strongly convex with $0<\mu\le L$ and condition number $\kappa=L/\mu$.

The only exceptions are \cref{thm:uc,cor:uc}, which concern a weaker
notion. For $q\ge2$, a set $S$ is \emph{$(\alpha,q)$-uniformly convex} if, for
all $x,z\in S$, $\theta\in[0,1]$ and unit vectors $w$,
\begin{equation}\label{eq:uc}
 \theta x+(1-\theta)z+\theta(1-\theta)\,\alpha\norm{x-z}^q\,w\in S ;
\end{equation}
see \citet[Definition~2.18]{braun2025conditional}. A convex set is
$\alpha$-strongly convex if and only if it is $(\alpha/2,2)$-uniformly convex,
so in this convention the case $q=2$ carries half the constant of
\cref{def:set}.

\paragraph{Oracle model.} We standardize the oracle access as in
\citet{pokutta2026randomized} to properly deal with randomization. A method interacts with the instance only
through \emph{oracle calls}: in each call it chooses a point $x\in\R^n$ and
a direction $p\in\R^n$ and receives
\[
 \bigl(f(x),\nabla f(x),\LMO_S(p)\bigr)\quad\text{with}\quad
 \LMO_S(p)\in\argmin_{s\in S}\ip p s .
\]
We call the points $\LMO_S(p)$ returned by the oracle \emph{atoms}. Since
$S$ is strongly convex, the linear minimizer is unique for $p\ne0$
(\cref{lem:support}); for $p=0$ the oracle may return any feasible point. Both
arguments of a call are fixed before any of its answers is received, so the
direction of a call cannot depend on the gradient returned by the same
call. This convention only standardizes the bookkeeping and changes counts
by at most a factor of two: a method that queries first-order information
and linear minimizations separately uses one call per query and ignores the
unused part of the answer. Standard Frank--Wolfe, for example, needs
$\nabla f(x_t)$ before it can ask for the atom $\LMO_S(\nabla f(x_t))$; it
therefore uses two calls per iteration, and $T$ of its iterations cost at
most $2T$ calls. Conversely, a lower bound in this model also holds when the
two oracles are queried separately, since separate queries are a special
case. For our algorithms we additionally report separate counts of
first-order evaluations and linear minimizations. An exact line search on an unknown $f$ is not part of
this oracle, and the segment minimizations in our algorithms are only
applied to known quadratics. All methods know $L$, $\mu$, $\alpha$ and $D$
and may start from a given feasible point $x_{\rm in}$; without such a point, a single linear minimization in
a fixed nonzero direction provides one. \Cref{sec:backtracking} shows how our
algorithm can dispense with $L$.

Two facts about strongly convex sets are used throughout; their proofs are
in \cref{app:geometry}. For $p\ne0$, a \emph{support point} of $S$ in
direction $p$ is a maximizer of $\ip p\cdot$ over $S$, i.e., a linear
minimizer in direction $-p$, and a unit vector $\nu$ is an \emph{outward
normal} at $x\in S$ if $x$ is a support point in direction $\nu$.

\begin{restatable}{lemma}[Support points~\leanverified]{lem:support}
Suppose that $S$ is $\alpha$-strongly convex with $\alpha>0$. If $\nu$ is
a unit outward normal at $x\in S$, then, for all $z\in S$,
\claimequation{eq:support-ball}{ \ip{\nu}{x-z}\ge\tfrac{\alpha}{2}\norm{x-z}^2\quad\text{and}\quad
 S\subseteq B(x-\nu/\alpha,1/\alpha).
}
Moreover, there is a unique support point $v(p)$ in any direction $p\ne0$, and
\claimequation{eq:support-lip}{ \norm{v(p)-v(q)}\le\frac1\alpha
       \left\lVert\frac{p}{\norm p}-\frac{q}{\norm q}\right\rVert
       \qquad(p,q\ne0).
}
In particular, $v(p)=\LMO_S(-p)$, the support function $\sigma_S$ is
differentiable at every $p\ne0$ with $\nabla\sigma_S(p)=v(p)$, and on every
halfspace $\{p:\ip pu\ge h\}$ with $\norm u=1$ and $h>0$ this gradient is
$1/(\alpha h)$-Lipschitz.
\end{restatable}
\proofin{app:geometry}

\begin{restatable}{lemma}[A ball from two linear minimizations~\leanverified]{lem:inball}
For any nonzero $g$, let $s_\pm=\LMO_S(\pm g)$,
$c=(s_++s_-)/2$, and $r=\alpha\norm{s_+-s_-}^2/8$. Then
\[
 B(c,r)\subseteq S\quad\text{and}\quad \frac{\alpha^3 D^4}{128}\le r\le D/2 .
\]
\end{restatable}
\proofin{app:geometry}

\paragraph{Randomized methods and complexity.} The lower bound applies to
randomized methods. The random seed $U$ is independent
of the instance, and the \emph{transcript} $\Tr_t$ records the seed and all queries
and answers through call $t$. Query directions, evaluation points,
stopping decisions and the final output are measurable functions of the
information available when they are chosen, and the output must be feasible for every
instance and every seed.
For a horizon $T$, the \emph{horizon-dependent complexity} is
\begin{equation}\label{eq:complexity}
 V_T(L,\mu,\alpha,D)=\inf_{\mathcal A}\ \sup_{n,\,f,\,S,\,x_{\rm in}}\
 \E_U\bigl[f(\widehat x_T)-f^\star\bigr],
\end{equation}
where the infimum ranges over all randomized methods $\mathcal A$ in the
model above that make at most $T$ calls, $\widehat x_T$ denotes the output
of $\mathcal A$, and the supremum ranges over all dimensions $n$, all
$L$-smooth and $\mu$-strongly convex $f$, all $\alpha$-strongly convex $S$ of
diameter $D$, all feasible starting points $x_{\rm in}$, and all admissible
oracle selections. Here $L$, $\mu$ and $\alpha$ are bounds rather than exact
values, which is natural since all three definitions are monotone in the
constant, whereas $D$ is the diameter of $S$ itself. The instances in our
lower bound attain all four constants exactly.

\section{Main results}\label{sec:results}
\begin{restatable}{theorem}[Upper bound~\leanverified]{thm:upper}
Let $f$ be $L$-smooth and $\mu$-strongly convex, with $0<\mu\le L$,
let $S$ be $\alpha$-strongly convex with diameter $D>0$, and put
$\kappa=L/\mu$. Given $\eps>0$, \cref{alg:outer} returns a point
$x\in S$ with $f(x)-f^\star\le\eps$ after at most
\claimequation{eq:upper}{ C\left[1+
   \left(1+\frac{128}{(\alpha D)^3}\right)\kappa^{5/4}
   \left(\frac{L}{\alpha^2\eps}\right)^{1/4}\right]
}
oracle calls, where $C$ is an absolute constant. The same bound holds for
the total number of gradient evaluations and linear minimizations when the
two oracles are queried separately, and at most
$C[1+\kappa\log(2+LD^2/\eps)]$ of the calls are first-order evaluations.
All bounds hold uniformly over the starting point and the dimension.
\end{restatable}
\proofref{thm:upper}{sec:upper}

\begin{restatable}{theorem}[Distributional lower bound~\leanverified]{thm:lower}
For every integer $T\ge0$, all $0<\mu\le L$, and all $\alpha,D>0$ with
$\alpha D<2$, there exist a distribution over sets in dimension
$64(T+1)+2$ and a single quadratic $f$, common to all sets and known to the
method, such that every set in the support has diameter exactly $D$ and
largest strong convexity constant exactly $\alpha$, $f$ is $L$-smooth and
$\mu$-strongly convex with neither constant improvable, and every
randomized method in the model above that makes at most $T$ calls satisfies
\claimequation{eq:lower}{ \E_{\Pi,U}[f(\widehat x_T)-f^\star]\ \ge\
 c_0 L\min\left\{\frac{D^2}{(T+1)^2},
  \frac{(1-\alpha D/2)^3}{\alpha^2(T+1)^4}\right\}
}
for an absolute constant $c_0>0$. Here $\Pi$ indexes the random set, and its
distribution is fixed before the seed is drawn. Moreover, for each method
some fixed member of the family satisfies the same bound in expectation
over the seed alone.
\end{restatable}
\proofref{thm:lower}{sec:lower-proof}

\paragraph{Dimension and horizon.} The oracle lower bounds of
\citet{grimmer2026lower}, \citet{pokutta2026randomized}, and
\cref{thm:lower} use dimensions $2(T+1)$, $64(T+1)$, and $64(T+1)+2$,
respectively, so each construction yields its lower bound only for numbers of
calls up to the order of its dimension. The upper bound, in contrast, holds
uniformly in the dimension.

When $\alpha D=O(1/(T+1))$, \eqref{eq:lower} recovers the earlier order
$LD^2/(T+1)^2$; for $\alpha D\le1/2$ the first term in the minimum can in
fact be improved to order $D^2/(T+1)$ (\cref{cor:small-curvature}). If instead $\alpha$ and $D$ are fixed, we obtain the
following consequence.

\begin{restatable}{corollary}[Matching oracle complexity~\leanverified]{cor:main}
For fixed parameters with $0<\mu\le L$ and $0<\alpha D<2$,
\claimequation{eq:minimax}{ c_{\rm lo}\,\frac{L}{\alpha^2(T+1)^4}\ \le\
 V_T\ \le\ c_{\rm up}\,\frac{L}{\alpha^2(T+1)^4},
}
where $c_{\rm lo}=c_0\min\{(\alpha D)^2,(1-\alpha D/2)^3\}$ with $c_0$ from
\cref{thm:lower} and $c_{\rm up}=C(1+128/(\alpha D)^3)^4\kappa^{5}$ with an
absolute constant $C$; the lower bound holds for every $T\ge0$ and the upper
bound for every $T\ge2$. In particular,
\[
 V_T(L,\mu,\alpha,D)=
 \Theta_{\kappa,\alpha D}\!\left(\frac{L}{\alpha^2(T+1)^4}\right)
 \qquad(T\to\infty).
\]
Likewise, the minimum number $N_\eps$ of oracle calls that guarantees
expected error at most $\eps$ satisfies, for every $\eps>0$,
\claimequation{eq:calls}{ \left(\frac{c_{\rm lo}L}{\alpha^2\eps}\right)^{1/4}-1\ \le\ N_\eps\ \le\
 \max\left\{2,\left\lceil\left(\frac{c_{\rm up}L}{\alpha^2\eps}\right)^{1/4}\right\rceil\right\},
}
and in particular, refining \eqref{eq:intro-rate},
\[
 N_\eps=\Theta_{\kappa,\alpha D}\!\left(\Bigl(\frac{L}{\alpha^2\eps}\Bigr)^{1/4}\right)
 \qquad(\eps\to0).
\]
Both \eqref{eq:minimax} and \eqref{eq:calls} remain valid if the supremum
in \eqref{eq:complexity} is restricted to instances that attain the
prescribed constants $L,\mu,\alpha,D$ exactly, and if the infimum is taken
over deterministic methods only. With the accelerated outer loop of
\cref{sec:accelerated}, the factor $\kappa^5$ in $c_{\rm up}$ improves to
$\kappa^{3/2}$, with another absolute constant $C$, albeit only for
$T\ge T_0$, where $T_0$ depends only on $\kappa$ and $\alpha D$;
correspondingly, $T_0$ replaces $2$ in \eqref{eq:calls}.
\end{restatable}
\begin{paperproof}{cor:main}
For the lower bound, $D^2/(T+1)^2\ge(\alpha D)^2/(\alpha^2(T+1)^4)$
shows that the minimum in \eqref{eq:lower} is at least
$\min\{(\alpha D)^2,(1-\alpha D/2)^3\}/(\alpha^2(T+1)^4)$ for every $T$,
and the fixed permutation in \cref{thm:lower} gives this bound also for
deterministic methods, on instances that attain the constants exactly.
For the upper bound, the explicit form of \cref{thm:upper} in
\cref{sec:verification} shows that \cref{alg:outer} with accuracy
$\eps_T=2080^4(1+128/(\alpha D)^3)^4\kappa^5L/(\alpha^2(T-5)^4)$ uses at most
$T$ calls for every $T\ge6$, and $(T+1)^4\le16(T-5)^4$ for $T\ge11$. For
$2\le T\le10$, two calls suffice: evaluate $g=\nabla f(x_{\rm in})$ and
return the atom $s=\LMO_S(g)$. By $L$-smoothness, the choice of $s$ and
convexity, for every $z\in S$,
\[
 f(s)\le f(x_{\rm in})+\ip g{s-x_{\rm in}}+\tfrac L2\norm{s-x_{\rm in}}^2
     \le f(x_{\rm in})+\ip g{z-x_{\rm in}}+\tfrac L2D^2\le f(z)+\tfrac L2D^2 ,
\]
and $LD^2/2\le2L/\alpha^2\le2\cdot11^4L/(\alpha^2(T+1)^4)$. Together this
gives the upper bound with $C=16\cdot2080^4$, for deterministic methods on all
admissible instances. For the accelerated form we use the accelerated outer loop of
\cref{sec:accelerated}, with the explicit constants of
\cref{prop:accelerated} given in \cref{sec:verification}. For the accuracy
$\eps_T=18200^4(1+128/(\alpha D)^3)^4\kappa^{3/2}L/(\alpha^2T^4)$, its term
proportional to $\kappa^{3/8}(L/(\alpha^2\eps_T))^{1/4}$ accounts for at most
$T/2$ calls, and its logarithmic term for at most $T/2$ calls once
$T\ge T_0=\lceil(72000(1+128/(\alpha D)^3)\sqrt{\kappa/(\alpha D)}+3)^2\rceil$, since
$LD^2/\eps_T\le T^4$ and $\log T\le2\sqrt T$. As $(T+1)^4\le16T^4$, this gives
the accelerated bound with $C=16\cdot18200^4$, for a deterministic method on all
admissible instances. Finally, for
$T=\max\{2,\lceil(c_{\rm up}L/(\alpha^2\eps))^{1/4}\rceil\}$ the upper bound gives $V_T\le\eps$, while $V_T\le\eps$ implies
$(T+1)^4\ge c_{\rm lo}L/(\alpha^2\eps)$ by the lower bound; this proves
\eqref{eq:calls}, and the same argument with $T_0$ and the accelerated
constant proves its accelerated form.
\end{paperproof}

\Cref{thm:upper} holds for every $\alpha D\le2$. At the endpoint
$\alpha D=2$ the set is a ball that is determined exactly by two linear
minimizations. Projections onto it are then explicit and need no further oracle
calls, so the rate in the number of calls is linear, as for projected
gradient descent with exact projections (\cref{prop:ball}). For $\alpha D<2$,
in contrast, no
finite number of linear minimizations determines $S$, and the fourth-power
rate is tight exactly in this case.

We complement these results by two others that complete the picture.
First, the distribution in \cref{thm:lower} depends on $T$. Mixing these
distributions over dyadic horizons gives one distribution, fixed before
$T$, on which every randomized method still satisfies \eqref{eq:lower} up
to a factor $3/(8\pi^2(2+\log_2T)^2)$, for every $T$ (\cref{prop:horizon}
in \cref{app:horizon}). Second, the rate $T^{-4}$ is not attained by
standard Frank--Wolfe updates: even exact Fully-corrective Frank--Wolfe,
with free corrections, can leave error $\Omega(T^{-2})$ after $T$ atom
additions on bodies with fixed $\alpha$ and $D$ (\cref{thm:fcfw}).

\paragraph{Uniformly convex sets.}
Both bounds carry over from strongly convex sets to sets that are
$(\alpha,q)$-uniformly convex in the sense of \eqref{eq:uc}, with $q\ge2$. On
such a set the support map is in general only Hölder continuous, so the dual
of the projection problem is no longer smooth. It is, however, smooth up to an
additive error, and \cref{alg:inner} still applies with longer stages; the
lower bound uses a variant of the family of \cref{sec:lower}.

\begin{restatable}{theorem}[Uniformly convex sets~\leanverified]{thm:uc}
Let $q\ge2$, let $0<\mu\le L$ and $\kappa=L/\mu$, and let $\alpha,D>0$.
\begin{enumerate}
\item[(i)] Let $S$ be compact, convex and $(\alpha,q)$-uniformly convex with
diameter $D$, and let $f$ be $L$-smooth and $\mu$-strongly convex. Given
$\eps>0$, \cref{alg:outer} with the radius and the stage constants of
\cref{app:uc-upper} returns $x\in S$ with $f(x)-f^\star\le\eps$ after at most
\claimequation{eq:uc-upper}{ 7+4\kappa\log\Bigl(2+\frac{LD^2}{\eps}\Bigr)
  +C\kappa\Bigl(\frac{\kappa LD^2}{\eps}\Bigr)^{(q-1)/(q+2)}
}
oracle calls, where $C$ depends only on $q$ and $\alpha D^{q-1}$, and at most
$3+2\kappa\log(2+LD^2/\eps)$ of the calls are gradient evaluations.
\item[(ii)] Suppose that $2^q\alpha D^{q-1}\le1$. For every $T\ge0$ there are a
distribution over convex $(\alpha,q)$-uniformly convex sets of diameter
exactly $D$ in dimension $d+2$, where $d=128(T+1)$, and a single quadratic
$f$ that is $L$-smooth and $\mu$-strongly convex, such that every randomized
method that makes at most $T$ calls satisfies
\claimequation{eq:uc-lower}{ \E[f(\widehat x_T)-f^\star]\ \ge\ \frac{L}{36864}
  \min\Bigl\{\frac{D^2}{768\,d},\
  \bigl(2^{2q+4}\,192^{q-2}\,\alpha^2\,d^{\,q+2}\bigr)^{-1/(q-1)}\Bigr\},
}
and some fixed member of the family satisfies the same bound in expectation
over the seed alone.
\end{enumerate}
\end{restatable}
\proofin{app:uniform}

For fixed parameters, both parts have the exponent $(q+2)/(q-1)$ in $T$. As
for strongly convex sets, this determines the oracle complexity. Let
$V_T^{(q)}(L,\mu,\alpha,D)$ denote the horizon-dependent complexity
\eqref{eq:complexity} with the supremum taken over all compact convex
$(\alpha,q)$-uniformly convex sets $S$ of diameter $D$ in place of the
$\alpha$-strongly convex ones; again $L$, $\mu$ and $\alpha$ are bounds and $D$
is the diameter.

\begin{restatable}{corollary}[Oracle complexity on uniformly convex sets~\leanverified]{cor:uc}
Let $q\ge2$ and $p=(q+2)/(q-1)$. For fixed parameters with $0<\mu\le L$ and
$2^q\alpha D^{q-1}\le1$,
\claimequation{eq:uc-minimax}{ c_{\rm lo}\,\frac{L}{\alpha^{2/(q-1)}(T+1)^{p}}\ \le\
 V_T^{(q)}\ \le\ c_{\rm up}\,\frac{L}{\alpha^{2/(q-1)}(T+1)^{p}},
}
where $c_{\rm lo}>0$ depends only on $q$ and $\alpha D^{q-1}$, and
$c_{\rm up}$ only on $q$, $\kappa$ and $\alpha D^{q-1}$; the lower bound holds
for every $T\ge0$ and the upper bound for every $T\ge2$. In particular,
\[
 V_T^{(q)}(L,\mu,\alpha,D)=
 \Theta_{q,\kappa,\alpha D^{q-1}}\!\left(\frac{L}{\alpha^{2/(q-1)}\,T^{(q+2)/(q-1)}}\right)
 \qquad(T\to\infty).
\]
Likewise, the minimum number $N_\eps$ of oracle calls that guarantees expected
error at most $\eps$ on this class satisfies, for every $\eps>0$,
\claimequation{eq:uc-calls}{ \left(\frac{c_{\rm lo}L}{\alpha^{2/(q-1)}\eps}\right)^{1/p}-1\ \le\ N_\eps\ \le\
 \max\left\{2,\left\lceil\left(\frac{c_{\rm up}L}{\alpha^{2/(q-1)}\eps}\right)^{1/p}\right\rceil\right\}.
}
Both \eqref{eq:uc-minimax} and \eqref{eq:uc-calls} remain valid if the
infimum is taken over deterministic methods only.
\end{restatable}
\proofin{app:uc-complexity}

For $q=2$ the exponent is $4$ and \eqref{eq:uc-minimax} is \eqref{eq:minimax}
for $2\alpha$-strongly convex sets with different constants; as $q\to\infty$
the exponent decreases to $1$, the exponent of the Frank--Wolfe rate on
arbitrary compact convex sets \citep[Theorem~2.2]{braun2025conditional}. Unlike \cref{cor:main}, the corollary requires $2^q\alpha D^{q-1}\le1$,
whereas $(\alpha,q)$-uniformly convex sets of diameter $D$ can only exist if
$\alpha D^{q-1}\le2$ (\cref{lem:uc-support}). The upper bound holds for all
$\alpha$ and $D$, but for $2^q\alpha D^{q-1}>1$ we have a matching lower bound
only if $q=2$ (\cref{cor:main}). We also do not claim that the instances of
the lower bound attain the constant $\alpha$ exactly. On $(\alpha,q)$-uniformly
convex sets, Frank--Wolfe with short steps or exact line search has error
$O(T^{-q/(q-1)})$ for strongly convex objectives
\citep[Theorem~2.9]{kerdreux2021projection}, and on planar $\ell_q$-balls this
order is attained on suitable trajectories \citep[Theorem~5]{pokutta2026sharp}. The
optimal rate therefore improves on Frank--Wolfe by the factor $T^{-2/(q-1)}$.

\section{Projected gradient with approximate projections}\label{sec:algorithm}
Our algorithm is projected gradient descent in which every projection is
computed approximately from linear minimizations by means of an
accelerated algorithm in the dual. \Cref{sec:outer-step}
describes the outer loop (\cref{alg:outer}), \cref{sec:dual} computes the
approximate projection in the dual (\cref{alg:inner}), and \cref{sec:upper}
proves \cref{thm:upper}. \Cref{sec:accelerated} accelerates the outer loop,
and \cref{sec:implementation-notes} points to implementation variants.

\subsection{The outer loop}\label{sec:outer-step}
At $x_k$ we use
the quadratic upper bound of $f$ that follows from $L$-smoothness. Up to an
additive constant it is given by $Lq_y$, where
\begin{equation}\label{eq:model}
 y=x_k-\nabla f(x_k)/L\quad\text{and}\quad q_y(z)=\tfrac12\norm{z-y}^2 .
\end{equation}
The \emph{outer} method is projected gradient descent on $f$. Its ideal next iterate is
$z^\star=\proj_S(y)=\argmin_{z\in S}q_y(z)$. However, as we do not have a
projection oracle available, we cannot compute this projection. Instead we
keep $y$, the \emph{unprojected point}, fixed and compute a feasible point whose
\emph{projection objective} is optimal within $\eps_k^2/2$. This approximate
projection uses no values or gradients of $f$ and is in the spirit of the
gradient-reuse principle of \emph{conditional gradient sliding}
\citep{lan2016sliding}.

In \citet[Algorithm~1 and eqs.~(2.4)--(2.8)]{lan2016sliding}, the outer
accelerated method fixes a gradient $g$ and approximately minimizes
$\langle g,z\rangle+\beta\norm{z-u_0}^2/2$ on $S$ using primal FW steps; up
to a constant, this objective is $\beta q_{u_0-g/\beta}$, and the inner loop
stops once the Frank--Wolfe gap of the model is small. For
strongly convex $f$, the variant with restarts in \citet{lan2016sliding} needs
$O(\sqrt\kappa\log\frac1\eps)$ gradients and
$O(LD^2/\eps+\sqrt\kappa\log\frac1\eps)$ linear minimizations on any compact
convex set \citep[Algorithm~2 and eqs.~(2.43)--(2.44)]{lan2016sliding}.
Accelerating the outer loop lowers the number of gradients, but not the cost
of an approximate projection; for $f=L\norm{x-a}^2/2$, for instance, the
whole problem is a single approximate projection (see the end of
\cref{sec:upper}). Our algorithm works
differently: we use an ordinary projected-gradient outer step, accelerate the
\emph{dual} of the projection, and return a feasible point with a bound on its
\emph{model value}. The key for us is to recover a primal feasible point. We
consider an accelerated outer loop in \cref{sec:accelerated}
to improve the parameter dependence.

\begin{widealgorithm}
\caption{Projected gradient with approximate projections}\label{alg:outer}
\begin{algorithmic}[1]
\Require starting point $x_{\rm in}\in S$, accuracy $\eps>0$
\Ensure $x\in S$ with $f(x)-f^\star\le\eps$
\State $g\gets\nabla f(x_{\rm in})$
\ReturnIf{$g=0$}{$x_{\rm in}$}
\State $s_+\gets\LMO_S(g)$,\quad $s_-\gets\LMO_S(-g)$ \Comment{compute a ball $B(c,r)\subseteq S$, \cref{lem:inball}}
\State $c\gets(s_++s_-)/2$,\quad $r\gets\alpha\norm{s_+-s_-}^2/8$
\State $g\gets\nabla f(c)$
\ReturnIf{$g=0$}{$c$}
\State $s\gets\LMO_S(g)$,\quad $x_0\gets\proj_{[c,s]}(c-g/L)$ \Comment{Frank--Wolfe step from $c$}
\State $\tau\gets1-1/(2\kappa)$,\quad $k\gets0$ \Comment{contraction factor of the primal gap}
\While{$LD^2\tau^k/2>\eps$} \Comment{invariant: $H_k\le LD^2\tau^k/2$}
  \State $g\gets\nabla f(x_k)$
  \ReturnIf{$g=0$}{$x_k$}
  \State $y\gets x_k-g/L$,\quad $\eps_k\gets D\tau^{k/2}/\sqrt{2\kappa}$ \Comment{unprojected point; tolerance}
  \State $s\gets\LMO_S(g)$,\quad $\widetilde x_k\gets\proj_{[x_k,s]}(y)$ \Comment{Frank--Wolfe step on $q_y$}
  \State $x'\gets\modelcall(y,\eps_k,\widetilde x_k,c,r)$ \Comment{approximate projection, \cref{alg:inner}}
  \State $x_{k+1}\gets\proj_{[\widetilde x_k,x']}(y)$,\quad $k\gets k+1$ \Comment{best point of the segment for $q_y$}
\EndWhile
\State \Return $x_k$
\end{algorithmic}
\end{widealgorithm}

\Cref{alg:outer} first computes the ball $B(c,r)$ of \cref{lem:inball}
from the two atoms $\LMO_S(\pm\nabla f(x_{\rm in}))$; the starting point enters
only through the direction of these two queries. In the textbook variant
with predetermined halving phases, each outer iteration takes one gradient
$g=\nabla f(x_k)$, forms the unprojected point $y=x_k-g/L$, and first makes a
Frank--Wolfe step on $q_y$: with the atom $s=\LMO_S(g)$, the point
$\widetilde x_k$ minimizes $q_y$ on the segment $[x_k,s]$. Holding $y$ fixed,
\cref{alg:inner} then computes an approximate projection $x'$ starting from
$\widetilde x_k$, and the next iterate minimizes $q_y$ on the segment
$[\widetilde x_k,x']$. The Frank--Wolfe step ensures $f(x_{k+1})\le f(x_k)$,
and the approximate projection provides the accuracy. \Cref{prop:model}
accepts any ball in $S$; the ball of \cref{lem:inball} has
$r\ge\alpha^3D^4/128$, which is the source of the factor
$1+128/(\alpha D)^3$ in \eqref{eq:upper}.

\subsection{Approximate projections in the dual}\label{sec:dual}
Written as a
minimization, the dual of the projection problem is
\begin{equation}\label{eq:dual}
 \min_{p\in\R^n}G_y(p)\quad\text{with}\quad
 G_y(p)=\tfrac12\norm p^2+\sigma_S(p)-\ip y p .
\end{equation}
Its minimum value is $-q_y(z^\star)$: since $\sigma_S(p)\ge\ip p{z^\star}$,
\[
\begin{aligned}
 G_y(p)&\ge\tfrac12\norm p^2-\ip{y-z^\star}p\\
       &=\tfrac12\norm{p-(y-z^\star)}^2-q_y(z^\star)\ge-q_y(z^\star),
\end{aligned}
\]
and equality holds at $p=y-z^\star$, since $z^\star$ maximizes
$\ip{y-z^\star}\cdot$ over $S$ by optimality of the projection. For $p\ne0$ the support function is differentiable with
gradient $\LMO_S(-p)$ (\cref{lem:support}), so a single atom
$s=\LMO_S(-p)$ gives the dual gradient $\nabla G_y(p)=p+s-y$, and each dual
gradient step costs one LMO call. The smoothness of $G_y$, however, degrades
as $p$ approaches $0$, where $\sigma_S$ need not be differentiable, and the
dual optimizer $y-z^\star$ can be arbitrarily close to $0$, or even $0$ itself
when $y\in S$. We therefore need to take care of $p$ near $0$: we
restrict the dual to halfspaces bounded away from the origin and move them
closer to the origin over time. Two opposite LMO queries return points
whose midpoint $c$ is the center of a ball $B(c,r)\subseteq S$
(\cref{lem:inball}). For $y\ne c$ we fix the direction $u=(y-c)/\norm{y-c}$
and, for a \emph{height} $h>0$, restrict the dual to the halfspace
\begin{equation}\label{eq:halfspace}
 Q_h=\{p:\ip p u\ge h\},
\end{equation}
and we let $\proj_{Q_h}(p)=p+[h-\ip p u]_+u$ denote the projection onto
it. On $Q_h$ the dual objective is $1$-strongly convex and
$(1+1/(\alpha h))$-smooth (\cref{lem:support}). This is the smooth
subproblem to which we apply Nesterov-style acceleration, and the
accelerated steps only need projections onto the explicit halfspace
$Q_h$, which does not require a projection oracle for $S$. The weighted dual model follows
\citet[Section~3]{nesterov2005smooth}; see also \citet{bach2015duality} for
the dual view of conditional gradients.

\paragraph{Recovering a feasible point.} Each dual step returns one atom,
and the atoms are averaged with the weights of the accelerated method into a
point $\bar s\in S$ (line~10 of \cref{alg:inner}). The returned point is the
point of the segment $[c,\bar s]$ closest to $y$, which is feasible since
$c,\bar s\in S$; see \cref{fig:step-geometry}.

\begin{widefigure}\centering
\resizebox{\linewidth}{!}{%
\definecolor{stepBlue}{HTML}{173F69}\definecolor{stepTeal}{HTML}{176B65}\definecolor{stepOrange}{HTML}{AC5128}
\begin{tikzpicture}[x=1cm,y=1cm,>=Stealth,font=\small,
 body/.style={draw=stepBlue,fill=stepBlue!5,line width=.7pt},
 point/.style={circle,fill=stepBlue,inner sep=1.6pt},
 note/.style={align=center,font=\footnotesize},
 head/.style={font=\small\bfseries,text=stepBlue,align=center}]
\path[use as bounding box] (-1.95,-2.03) rectangle (11.95,1.95);
\draw[black!20] (2.35,-1.88)--(2.35,1.83) (7.26,-1.88)--(7.26,1.83);
\node[head] at (0.1,1.62) {1. Take a gradient step};
\draw[body] (0,0) ellipse (1.45 and .92);
\node[text=stepBlue] at (-1.06,-.35) {$S$};
\coordinate (X) at (-.66,.32); \coordinate (Y) at (1.65,-.50);
\draw[->,stepOrange,line width=1.1pt] (X)--(Y) node[midway,above,sloped,text=stepOrange] {$-g_k/L$};
\node[point,label=below left:$x_k$] at (X) {};
\fill[stepOrange] (Y) circle (1.9pt) node[below right] {$y$};
\node[note] at (.10,-1.60) {One objective gradient.\\Keep $y$ fixed.};
\begin{scope}[xshift=3.05cm]
\node[head] at (1.64,1.62) {2. Solve in dual space};
\fill[stepTeal!7] (1.15,-.77) rectangle (3.4,.98);
\draw[->,black!55] (-.20,0)--(3.55,0) node[below] {$u$};
\draw[->,black!45] (0,-.78)--(0,1.05);\node[below left] at (0,0) {$0$};
\draw[densely dashed,stepTeal] (1.15,-.78)--(1.15,1.03);
\draw[densely dotted,stepTeal] (.575,-.78)--(.575,1.03);
\node[below,font=\footnotesize] at (1.15,-.78) {$h$};\node[below,font=\footnotesize] at (.575,-.78) {$h/2$};
\node[stepTeal] at (2.83,.71) {$Q_h$};
\coordinate (P) at (2,.40);\draw[->,stepTeal,thick] (0,0)--(P);
\fill[stepTeal] (P) circle (1.8pt) node[above] {$p_i$};
\node[note] at (1.64,-1.60) {One LMO per dual step:\\$s_i=\mathrm{LMO}_S(-p_i)$.};
\end{scope}
\begin{scope}[xshift=9.52cm]
\node[head] at (0,1.62) {3. Recover $x'\in S$};
\draw[body] (0,0) ellipse (1.45 and .92);
\coordinate (c) at (0,0);\coordinate (sa) at ({1.45*cos(50)},{.92*sin(50)});\coordinate (sb) at ({1.45*cos(70)},{.92*sin(70)});
\coordinate (avg) at ($(sa)!.5!(sb)$);\coordinate (y) at (1.65,-.50);
\coordinate (z) at ($(c)!(y)!(avg)$);
\draw[stepTeal,thick] (sa)--(sb);\fill[stepTeal] (sa) circle (1.7pt) (sb) circle (1.7pt);
\draw[stepBlue,thick] (c)--(avg);\draw[dashed,stepOrange] (y)--(z);
\fill[black!80] (c) circle (1.6pt) node[below left] {$c$};
\fill[stepTeal] (avg) circle (1.6pt) node[above right] {$\bar s$};
\node[point,label=left:$x'$] at (z) {};\fill[stepOrange] (y) circle (1.9pt) node[below right] {$y$};
\node[note] at (.03,-1.60) {Average the atoms, then return\\$x'$$=\operatorname{proj}_{[c,\bar s]}(y)$.};
\end{scope}
\end{tikzpicture}%
}
\caption{One approximate projection, with $g_k=\nabla f(x_k)$. The outer
panels show the same set $S$ and the unprojected point $y$; the middle panel
is in dual coordinates, with horizontal axis $u$, and lowering the height
$h$ enlarges the shaded halfspace $Q_h$. The last panel shows the
recovery: the atoms are averaged to $\bar s$, and the returned point $x'$ is
the point of the segment $[c,\bar s]$ closest to $y$.}
\label{fig:step-geometry}
\end{widefigure}

\paragraph{Why the fourth power.} This is where the fourth power enters. At height $h$ the dual gradients
are $(1+1/(\alpha h))$-Lipschitz, so after $O(\sqrt{1+1/(\alpha h)})$
accelerated steps at that height the averaged atom $\bar s$ provides one of two
guarantees. If $y-\bar s\in Q_h$, the accelerated steps bound the duality
gap $q_y(\bar s)+G_y(w)$ of $\bar s$ and the last dual iterate $w$ by $O(h^2)$,
and this gap bounds the projection error since $-G_y(w)\le\min_Sq_y$.
Otherwise $p=\proj_{Q_h}(y-\bar s)$ lies on the boundary of $Q_h$; it is within
$O(h)$ of the dual optimizer on $Q_h$, whose norm is at most $D/r$ times its
component along $u$, so $\norm p=O(h)$. Since $y-c$ is parallel to $u$, the
segment $[c,\bar s]$ contains the point $y-\theta p$ for some
$\theta\in(0,1)$, and its squared-distance objective is at most
$\norm p^2/2=O(h^2)$. The
constants here depend only on $\alpha$, $D$ and $r$. Since $h$ is halved from
stage to stage, the last stage dominates the total work: a projection
error $\eps^2/2$ needs a final height of order $\eps$ and hence $O(\eps^{-1/2})$
LMOs (\cref{prop:model}). The outer loop decreases these errors
geometrically, so the same exponent persists for the whole method, which
yields the $T^{-4}$ rate of \cref{thm:upper}.

\Cref{alg:inner} runs one stage of accelerated steps at each height
$h=D,D/2,D/4,\ldots$ and stops once $h$ is small enough for the required
accuracy.

\begin{widealgorithm}
\caption{\modelcall: approximate projection of $y$ onto $S$ by accelerated steps on the dual}\label{alg:inner}
\begin{algorithmic}[1]
\Require point $y$ to be projected, tolerance $0<\eps\le D$, starting point $\widetilde x\in S$, ball $B(c,r)\subseteq S$
\Ensure $x'\in S$ with $q_y(x')\le\min_{z\in S}q_y(z)+\eps^2/2$
\ReturnIf{$y=c$}{$c$}
\State $u\gets(y-c)/\norm{y-c}$,\quad $p_0\gets\proj_{Q_D}(y-\widetilde x)$ \Comment{direction $u$; first dual point}
\For{$h=D,D/2,D/4,\ldots$} \Comment{one stage per height $h$}
  \State $B\gets1+1/(\alpha h)$,\quad $N\gets\lceil16\sqrt B\rceil$ \Comment{smoothness of $G_y$ on $Q_h$; stage length}
  \State $w_0\gets p_0$,\quad $z_0\gets p_0$,\quad $\bar s_0\gets c$
  \For{$i=1,\ldots,N$} \Comment{accelerated projected gradient on $\min_{p\in Q_h}G_y(p)$}
    \State $\gamma_i\gets 2/(i+1)$,\quad $A_i\gets i(i+1)/(4B)$
    \State $p_i\gets(1-\gamma_i)w_{i-1}+\gamma_i z_{i-1}$
    \State $s_i\gets\LMO_S(-p_i)$ \Comment{one atom gives $\nabla G_y(p_i)=p_i+s_i-y$}
    \State $\bar s_i\gets(1-\gamma_i)\bar s_{i-1}+\gamma_i s_i$ \Comment{weighted average of the atoms}
    \State $w_i\gets\proj_{Q_h}\big((1-1/B)p_i+(y-s_i)/B\big)$ \Comment{gradient step $p_i-\nabla G_y(p_i)/B$}
    \State $z_i\gets\proj_{Q_h}\big((p_0+A_i(y-\bar s_i))/(1+A_i)\big)$ \Comment{minimizer of the weighted dual model}
  \EndFor
  \If{$h\le r^2\eps/(D(D+2r))$} \Comment{accuracy guaranteed, \cref{prop:model}}
    \State \Return $\proj_{[c,\bar s_N]}(y)$ \Comment{recover a feasible point}
  \EndIf
  \State $p_0\gets w_N$ \Comment{warm start at the next height}
\EndFor
\end{algorithmic}
\end{widealgorithm}

\begin{restatable}{proposition}[Projection accuracy and LMO cost~\leanverified]{prop:model}
Suppose $B(c,r)\subseteq S$ and let $0<\eps\le D$. For every $y$ and every $\widetilde x\in S$, \cref{alg:inner}
returns $x'\in S$ such that
\claimequation{eq:project}{q_y(x')-\min_{z\in S}q_y(z)\le \eps^2/2}
using at most $C(1+D/r)/\sqrt{\alpha\eps}$ linear minimizations, where $C$
is an absolute constant.
\end{restatable}
\proofin{app:model-proof}

The dual loop computes the approximate projection and returns the feasible
primal point $x'$. In this textbook variant the accuracy is guaranteed by
the analysis, i.e., \cref{alg:inner} runs a prescribed number of stages.
Below we describe a variant that stops once the duality gap, which can be computed from
the oracle answers, is small enough. If the objective gradient vanishes, no
projection is needed.

\paragraph{Stopping by the duality gap.} Let $v(p)=\LMO_S(-p)$.
For a feasible candidate $z$ and a known support point $v(p)$ we define the
duality gap
\begin{equation}\label{eq:compact-cert}
 C_y(z,p)=\min\!\left\{q_y(z),\ \tfrac12\norm{z-y+p}^2+\ip{v(p)-z}p\right\},
\end{equation}
which can be computed from $z$, $p$ and the oracle answer $v(p)$ alone. It
bounds the projection error $q_y(z)-\min_Sq_y$, since the second term equals
$q_y(z)+G_y(p)$ and both $0$ and $-G_y(p)$ are lower bounds on $\min_Sq_y$. The
routine returns $c$ immediately if $y=c$. Otherwise it sets
$u=(y-c)/\norm{y-c}$, $h=D$, $p=\proj_{Q_D}(y-c)$ and $z=c$, and repeats the
following two steps:
\begin{enumerate}
\item Query $v(p)$. If $C_y(z,p)\le \eps^2/2$, return $z$.
\item Run the stage of \cref{alg:inner} at height $h$ from $p_0=p$,
reusing $v(p)$ as its first atom ($p_1=p_0$). Set
$(z,p,h)\gets(\proj_{[c,\bar s_N]}(y),w_N,h/2)$ and repeat.
\end{enumerate}
When the routine returns $z$, let $\hat p=0$ if the first term attains
the minimum in \eqref{eq:compact-cert} at its last test, and let $\hat p$ be
the dual point $p$ of that test otherwise. Since $G_y(0)=0$, then
$q_y(z)+G_y(\hat p)\le\eps^2/2$. We call $(z,\hat p)$ with $z\in S$ and
$q_y(z)+G_y(\hat p)\le\delta$ a \emph{primal--dual pair with gap at most
$\delta$}; since $-G_y(\hat p)\le\min_Sq_y$, the gap bounds the projection
error of $z$. This routine computes no radius $r$, and its test passes no later than the
probe after the last stage that \cref{alg:inner} would run, so the bound of
\cref{prop:model} holds for it with one additional linear minimization
(\cref{prop:compact}).

\subsection{Proof of the upper bound}\label{sec:upper}

We recall the guarantee of projected gradient descent with inexact
projections. Let $P_\delta(y)$ return some $z\in S$ with
$q_y(z)\le\min_{v\in S}q_y(v)+\delta$; that is, $\delta$ is an additive error in
the model value, as in, e.g., the analysis of inexact proximal-gradient methods by
\citet{schmidt2011convergence}.

\begin{restatable}{proposition}[Inexact projected gradient~\leanverified]{prop:proj-oracle}
Let $S$ be compact and convex, let $f$ be $L$-smooth and $\mu$-strongly
convex with $0<\mu\le L$, set $y_k=x_k-\nabla f(x_k)/L$, and let $x_{k+1}=P_{\delta_k}(y_k)$, or any feasible
point with no larger model value. Then, with $\rho=1-\mu/L$, for every
$K\ge0$,
\claimequation{eq:proj-oracle-rate}{ H_K\le \rho^K H_0+L\sum_{j=0}^{K-1}\rho^{K-1-j}\delta_j.
}
\end{restatable}
This bound is folklore; for completeness we include a proof in
\cref{app:proj-oracle-proof}. With this we can now prove \cref{thm:upper}.

\begin{paperproof}{thm:upper}
At a point $x$ let
\[
 M_x(z)=f(x)+\ip{\nabla f(x)}{z-x}+\tfrac L2\norm{z-x}^2 .
\]
By $L$-smoothness this is an upper bound for $f(z)$, and it differs from $Lq_y(z)$ in
\eqref{eq:model} by a constant depending only on $x$: expanding the square in
$Lq_y(z)=\tfrac L2\norm{z-x+\nabla f(x)/L}^2$ gives
$M_x(z)=Lq_y(z)+f(x)-\norm{\nabla f(x)}^2/(2L)$. Fix an optimizer
$x^\star$ of $f$ on $S$. At the initialization from $c$, the atom
$s=\LMO_S(\nabla f(c))$ satisfies
\[
 M_c(s)\le f(c)+\ip{\nabla f(c)}{x^\star-c}+\tfrac L2D^2
          \le f^\star+\tfrac L2D^2 .
\]
Minimizing the model on $[c,s]$ therefore gives $H_0\le LD^2/2$; an early return at a zero gradient
is optimal anyway. The algorithm continues while $LD^2\tau^k/2>\eps$, where
$\tau=1-1/(2\kappa)$ and $\eps_k=D\tau^{k/2}/\sqrt{2\kappa}$.

At the end of iteration $k$, the segment update in \cref{alg:outer} is
at least as good for $M_{x_k}$ as either endpoint. Comparing it with
$\widetilde x_k$ gives $f(x_{k+1})\le f(x_k)$, and comparing it with $x'$
and using \cref{prop:model} gives
\[
 f(x_{k+1})\le\min_{z\in S}M_{x_k}(z)+\tfrac L2 \eps_k^2 .
\]
This is precisely the oracle interface in \cref{prop:proj-oracle} with
$\delta_k=\eps_k^2/2$. Its one-step bound is
\begin{equation}\label{eq:outer-contract}
 H_{k+1}\le(1-1/\kappa)H_k+\tfrac L2 \eps_k^2\quad\text{with}\quad
                  \tfrac L2 \eps_k^2=\frac{LD^2\tau^k}{4\kappa}.
\end{equation}
Induction gives $H_k\le LD^2\tau^k/2$, as required by the stopping test.

It remains to count the calls. If $\eps\ge LD^2/2$, the initialization
suffices. Otherwise let $K$ be the first integer with $LD^2\tau^K/2\le\eps$.
The initialization uses at most two gradients and three linear
minimizations, and each outer iteration uses one gradient, one
Frank--Wolfe atom, and the atoms in \eqref{eq:innercost}. Since
$1/(\alpha D)\ge1/2$, the extra gradient and atom can both be absorbed into a
constant multiple of the inner bound, so the number of calls after
initialization is at most
\[
 C_3\frac{1+D/r}{\sqrt{\alpha D}}\,(2\kappa)^{1/4}
                  \sum_{k=0}^{K-1}\tau^{-k/4}.
\]
Minimality of $K$ gives $\tau^{-(K-1)/4}<(LD^2/(2\eps))^{1/4}$. Summing the
series backwards and using $1-\tau^{1/4}\ge(1-\tau)/4=1/(8\kappa)$
bounds the total, including initialization, by
\begin{equation}\label{eq:upper-chi}
 C_4\left[1+(1+D/r)\kappa^{5/4}
               \left(\frac{L}{\alpha^2\eps}\right)^{1/4}\right].
\end{equation}
The number of gradients is at most $2+K$, where
$K\le1+2\kappa\log\frac{LD^2}{2\eps}$. Finally, \cref{lem:inball} gives
$D/r\le128/(\alpha D)^3$, which proves \eqref{eq:upper} for the sum of the
two counts and hence also for oracle calls.
\end{paperproof}

\paragraph{A quadratic objective.}
Let $f(x)=L\norm{x-a}^2/2$. Since $\nabla f(x)=L(x-a)$, the unprojected
point $y=x_k-\nabla f(x_k)/L$ equals $a$ at every outer iteration, and
$f=Lq_a$. Once the ball $B(c,r)$ is available, a single run of
\cref{alg:inner} from $c$ with $y=a$ and tolerance
$\eps'=\min\{D,\sqrt{2\eps/L}\}$ therefore gives
$f(x')-f^\star\le L\eps'^2/2\le\eps$ by \cref{prop:model}. The hard
distribution of \cref{thm:lower} with $\mu=L$ has exactly this form, with a
public unprojected point. With $\mu=L$, \cref{thm:lower} is therefore a lower
bound on the number of linear minimizations needed to approximately project
a known point onto $S$, and \cref{prop:model} shows that this number is
attained up to factors depending on $\alpha D$.

\subsection{An accelerated outer loop}\label{sec:accelerated}
Conditional gradient sliding accelerates the outer loop and restarts it for
strongly convex objectives \citep[Algorithms~1--2]{lan2016sliding}, and its
subproblems are again approximate projections. If we compute them as
primal--dual pairs with small gap, the fourth power is preserved, the number
of gradients drops from order $\kappa\log\frac1\eps$ to order
$\sqrt\kappa\log\frac1\eps$, and the power of $\kappa$ in the leading term of
\eqref{eq:upper} drops from $5/4$ to $3/8$.

With tolerance $\sqrt{2\delta}$, the duality-gap routine of \cref{sec:dual}
returns a primal--dual pair $(z,\hat p)$ with gap at most $\delta$. For
$x\in S$, the bound $\sigma_S(\hat p)\ge\ip{\hat p}x$ gives, with
$w=y-\hat p$,
\[
\begin{aligned}
 G_y(\hat p)&\ge\tfrac12\norm{\hat p}^2-\ip{y-x}{\hat p}
   =\tfrac12\norm{\hat p-(y-x)}^2-\tfrac12\norm{y-x}^2\\
   &=\tfrac12\norm{x-w}^2-q_y(x),
\end{aligned}
\]
and adding $q_y(z)$ and using $q_y(z)+G_y(\hat p)\le\delta$ gives
\begin{equation}\label{eq:three-point}
 q_y(z)+\tfrac12\norm{x-w}^2\le q_y(x)+q_y(z)+G_y(\hat p)
                              \le q_y(x)+\delta .
\end{equation}
For the exact projection and the dual optimum we have $w=z$, and
\eqref{eq:three-point} is the three-point property of the projection; in
general, however, $w$ need not lie in $S$.

The \emph{accelerated outer loop} uses these pairs as follows; \cref{alg:accelerated} in
\cref{app:accelerated} lists it. We initialize as in \cref{sec:compact}, which gives
$p_0\in S$ with $f(p_0)-f^\star\le LD^2/2$, and put
$N=\lceil4\sqrt\kappa\,\rceil$. The method runs in phases: while
$\Delta_s=2^{-s}LD^2/2>\eps$, phase $s$ starts from $y_0=v_0=p_s$ and uses the gap
tolerance $\delta_s=\min\{D^2/2,(N+1)\Delta_s/(16L)\}$. For $k=1,\ldots,N$,
with $\gamma_k=2/(k+1)$ and $\beta_k=2L/k$, it sets
\[
 z_k=(1-\gamma_k)y_{k-1}+\gamma_kv_{k-1}\quad\text{and}\quad
 t_k=v_{k-1}-\nabla f(z_k)/\beta_k ,
\]
computes a primal--dual pair $(x_k,\hat p_k)$ for the unprojected point
$t_k$ with gap at most $\delta_s$, and sets $v_k=t_k-\hat p_k$ and
$y_k=(1-\gamma_k)y_{k-1}+\gamma_kx_k$. The phase returns $p_{s+1}=y_N$. Up to
the choice of $N$ and of the tolerances, this is
\citet[Algorithm~2]{lan2016sliding}, with its conditional gradient
subproblem solver replaced by such a primal--dual pair and with $w$ as the
next prox center. Only the points $y_k$, which are convex combinations of
feasible points, are returned; the points $z_k$ and $v_k$ may be infeasible,
which the oracle model allows.

\begin{restatable}{proposition}[Accelerated outer loop~\leanverified]{prop:accelerated}
Under the hypotheses of \cref{thm:upper}, the accelerated outer loop
(\cref{alg:accelerated}) returns a point $x\in S$ with
$f(x)-f^\star\le\eps$ after at most
$1+\lceil4\sqrt\kappa\,\rceil\max\{0,\lceil\log_2\frac{LD^2}{2\eps}\rceil\}$
gradients, and for an absolute constant $C$ the total number of gradients and
linear minimizations is at most
\[
 C\left[1+\left(1+\frac{128}{(\alpha D)^3}\right)
  \left(\sqrt{\frac{\kappa}{\alpha D}}\,\log\Bigl(2+\frac{LD^2}{\eps}\Bigr)
        +\kappa^{3/8}\Bigl(\frac{L}{\alpha^2\eps}\Bigr)^{1/4}\right)\right].
\]
\end{restatable}
\begin{paperproof}{prop:accelerated}
\emph{One phase.} We first analyze a single phase. Let $E_k=f(y_k)-f^\star$, $d_k=\norm{x^\star-v_k}^2$,
$g_k=\nabla f(z_k)$ and $\delta=\delta_s$. The function
$\psi_k(x)=\ip{g_k}x+\tfrac{\beta_k}{2}\norm{x-v_{k-1}}^2$ equals
$\beta_kq_{t_k}(x)$ up to a constant. Since $y_k-z_k=\gamma_k(x_k-v_{k-1})$
and $\beta_k\ge L\gamma_k$, $L$-smoothness and convexity between $z_k$ and
$y_{k-1}$ give
\[
 f(y_k)\le(1-\gamma_k)f(y_{k-1})
          +\gamma_k\bigl[f(z_k)-\ip{g_k}{z_k}+\psi_k(x_k)\bigr].
\]
Applying \eqref{eq:three-point} at $x=x^\star$ and multiplying by $\beta_k$
gives $\psi_k(x_k)\le\psi_k(x^\star)-\tfrac{\beta_k}{2}d_k+\beta_k\delta$.
Convexity at $z_k$ now gives
\[
 E_k\le(1-\gamma_k)E_{k-1}+\tfrac{\gamma_k\beta_k}{2}(d_{k-1}-d_k)
       +\gamma_k\beta_k\delta .
\]
With $\Gamma_k=2/(k(k+1))$ we have $\gamma_1=1$, $(1-\gamma_k)/\Gamma_k
=1/\Gamma_{k-1}$ for $k\ge2$, and $\gamma_k\beta_k=2L\Gamma_k$, so dividing by
$\Gamma_k$ and summing over $k\le N$ gives
\[
 E_N\le\frac{2L}{N(N+1)}\bigl(d_0+2N\delta\bigr).
\]

\emph{Restarts.} Suppose that $f(p_s)-f^\star\le\Delta_s$. Then strong
convexity and the optimality of $x^\star$ give $d_0\le2\Delta_s/\mu$, and
since $N(N+1)\ge16\kappa$ and $4L\delta/(N+1)\le\Delta_s/4$, the phase ends
with $f(p_{s+1})-f^\star\le\Delta_s/2=\Delta_{s+1}$. Induction from $p_0$
proves the accuracy. There are $\max\{0,\lceil\log_2\frac{LD^2}{2\eps}\rceil\}$
phases, each of which uses $N$ gradients, and the initialization uses one
more.

\emph{Counting.} By the proof of \cref{prop:compact}, an approximate
projection with gap at most $\delta\le D^2/2$ uses at most
$1+256(1+D/r)(2\alpha^2\delta)^{-1/4}$ linear minimizations. Here
$(2\alpha^2\delta_s)^{-1/4}\le1/\sqrt{\alpha D}+(8L/(\alpha^2(N+1)\Delta_s))^{1/4}$. The first
part, together with the gradient and the additive $1$, contributes
$O((1+D/r)/\sqrt{\alpha D})$ per approximate projection, and there are at most
$(4\sqrt\kappa+1)\max\{0,\lceil\log_2\frac{LD^2}{2\eps}\rceil\}$ of them. For the second
part, the values $\Delta_s>\eps$ halve from phase to phase, so
$\sum_s\Delta_s^{-1/4}<\eps^{-1/4}/(1-2^{-1/4})$. Finally,
$N(N+1)^{-1/4}\le N^{3/4}\le5^{3/4}\kappa^{3/8}$, the initialization uses
two linear minimizations, and $D/r\le128/(\alpha D)^3$ by
\cref{lem:inball}.
\end{paperproof}

As $\eps\to0$ the term $\kappa^{3/8}(L/(\alpha^2\eps))^{1/4}$ dominates the
logarithmic one. The gain comes from the
tolerances: at error level $\Delta_s$, an approximate projection may have gap
of order $\sqrt\kappa\,\Delta_s/L$, whereas \cref{thm:upper} needs order
$\Delta_s/(\kappa L)$, and only $O(\sqrt\kappa)$ approximate projections are
computed per halving of the error instead of $O(\kappa)$. As in the proof of \cref{cor:main}, inverting the
bound shows that $T$ oracle calls give
$f(x_T)-f^\star\le C(1+128/(\alpha D)^3)^4\kappa^{3/2}L/(\alpha^2T^4)$ for an
absolute constant $C$ and all $T\ge T_0$, where $T_0$ depends only on
$\kappa$ and $\alpha D$; the corresponding coefficient from \cref{thm:upper}
is $C(1+128/(\alpha D)^3)^4\kappa^5$.

For illustration, \cref{fig:accelerated} compares the standard outer loop
with the accelerated variant on a fixed $20$-dimensional ellipsoid with
semi-axes from $0.6$ to $1$ ($\alpha=0.6$, $D=2$) and on quadratics with
spectrum $[1/\kappa,1]$ whose unconstrained minimizer lies on the boundary.
Since the gradient vanishes at the optimum, the curvature of $S$ does not
help either loop.

\begin{widefigure}
\centering
\includegraphics[width=\linewidth]{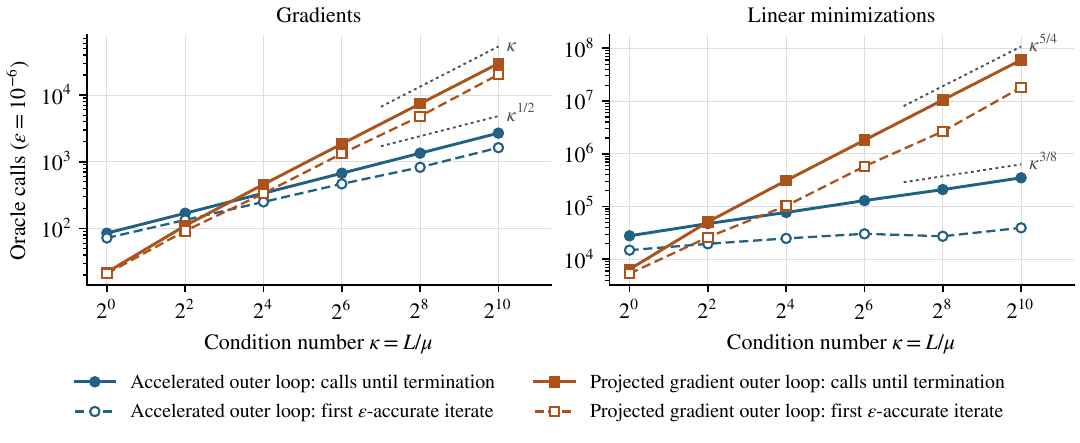}
\caption{Oracle calls versus $\kappa$ for the two outer loops (log scales),
both computing approximate projections with the routine of
\cref{sec:compact}. Solid: calls until termination, which guarantees error at
most $\eps=10^{-6}$. Dashed: calls until the first $\eps$-accurate iterate.
Dotted lines are slope references, not fits.}
\label{fig:accelerated}
\end{widefigure}

\subsection{Implementation}\label{sec:implementation-notes}
One can improve the implementation slightly by reusing the first
Frank--Wolfe atom for the initialization, taking one approximate projection
per gradient, and keeping whichever of its output and the current iterate is
closer to $y$; we provide details in \cref{sec:compact}.
\Cref{sec:backtracking} shows how to dispense with $L$, and
\cref{sec:proj-oracle} counts projections and linear minimizations
separately.

\section{The distributional lower bound with prescribed parameters}\label{sec:lower}
The proof applies the information bound of \citet{pokutta2026randomized}
to an enlargement of the family of \citet{grimmer2026lower}. Simply taking the
product of an original set with an interval would introduce line segments on
the boundary and destroy strong convexity, so we instead combine two
intersections of balls: one carries the hidden coordinate weights, and the
other supplies the prescribed diameter. The objective keeps curvature $L$ in
the coordinates that carry those weights and has curvature $\mu$ in the added
coordinates.

Two points require care when we transfer the lower bound. First, an exact
LMO answer in the larger space could reveal more about the hidden
permutation than an answer in the original space; we show that each such
answer can be computed from a single original query. Second, the
coordinates of a feasible output that correspond to the original space,
after rescaling, may lie outside the original set. We therefore use the earlier bound on the squared error of estimating
the optimizer, and feasibility only enters when we convert this estimate
into a loss on the new set.

\subsection{The permutation family}
Fix $T\ge0$ and $d=64(T+1)$, and draw a uniform permutation $\Pi$ of
$\{1,\ldots,d\}$. For a realization $\pi$, let $w_i^\pi=w_{\pi(i)}$,
where
\begin{equation}\label{eq:base}
 C=(d^2+d+2)^{-1/2},\qquad w_j=C\sqrt{2j}\quad\text{and}\quad
 S_\pi=\left\{x\in\R^d:\tfrac12\norm x^2+
                      \sum_{i=1}^d w_i^\pi|x_i|\le C^2\right\}.
\end{equation}
The permutation determines which coordinates are expensive in the weighted
sum, so two permutations can give different optimizers even though the
objective is the same. To describe these optimizers, let $\rho\in(0,1)$ solve
\[
 \tfrac{\rho^2}{2}\sum_{j=1}^d(w_d-w_j)^2+
         \rho\sum_{j=1}^dw_j(w_d-w_j)=C^2 .
\]
The left side is strictly increasing from zero and equals $C^2d(d-1)/2$
at $1$, so $\rho$ is well defined and independent of $\pi$. Define
\begin{equation}\label{eq:base-opt}
 u_{\pi,i}=\rho(w_d-w_i^\pi),\quad q_\pi=w^\pi+u_\pi,\quad
 \lambda=\rho/(1-\rho)\quad\text{and}\quad M=\lambda w_d .
\end{equation}
The defining equations give $u_\pi\in\partial S_\pi$,
$\norm{q_\pi}=1$, and $M\one-u_\pi=\lambda q_\pi$, where we used
$\sum_jw_j^2+2C^2=1$, and the optimizer of $\norm{x-M\one}^2/2$ on
$S_\pi$ is $u_\pi$ \citep[Lemma~3.1]{grimmer2026lower}.

The following lemma is the estimation form of
\citet[Theorem~2.7]{pokutta2026randomized}: that theorem bounds the objective
error of feasible outputs, whereas the conditional-variance step of its proof
applies to every estimate computed from the transcript, feasible or not.

\begin{restatable}{lemma}[Estimation after $T$ original queries~\leanverified]{lem:variance}
Use the original oracle selection $\LMO_{S_\pi}(0)=0$, as in
\citet[Section~2.1]{pokutta2026randomized}. Let $V\in\R^d$ be any
estimator that is measurable with respect to the transcript of a procedure
using at most $T$ linear minimizations on $S_\Pi$ and an independent seed.
Then
\claimequation{eq:variance}{ \E_{\Pi,U}\norm{V-u_\Pi}^2\ \ge\ \frac{C^2}{384d^2}
                      \ \ge\ \frac{1}{768d^4}.
}
The estimator may take values anywhere in $\R^d$.
\end{restatable}
\begin{paperproof}{lem:variance}
We spell out the implication of \citet[Theorem~2.7, Lemma~4.1 and
Corollary~5.4]{pokutta2026randomized}, because we shall apply it to a
rescaled block of an output. Condition on the seed, pad the transcript to
$T$ calls if necessary, and let $\Delta_t$ be the number of pairs of
weights, not yet determined by the transcript at time $t$, whose exchange
gives another compatible permutation, counted from any one
compatible permutation; it is zero when the transcript determines all
weights, and
initially $\Delta_0=\binom d2$. By the one-query bound
\citep[Corollary~5.4]{pokutta2026randomized} the
expected decrease per call is at most $6d$, so in particular
$\E\Delta_T\ge d^2/8$. The rank variance estimate
\citep[Lemma~4.1]{pokutta2026randomized}, applied as in the proof of
\citet[Corollary~4.2]{pokutta2026randomized}, together with the fact that at most $d$
weights are undetermined, gives
\[
 \tfrac12\operatorname{tr}\operatorname{Cov}(u_\Pi\mid\Tr_T)
       \ge\frac{\rho^2 C^2\Delta_T^2}{48d^2}.
\]
Jensen's inequality and $\rho\ge2/d^2$
\citep[Lemma~2.3]{pokutta2026randomized} then give an expected half-trace of
at least $C^2/(768d^2)$. Since the conditional mean minimizes the mean
squared error among all transcript-measurable estimates, with minimum equal
to the trace, averaging over the seed proves the first inequality. The
second follows from $d^2+d+2\le2d^2$.
\end{paperproof}

\subsection{A family with the prescribed diameter and curvature}
We add two coordinates, $t$ and $z$, and write points of $\R^{d+2}$ as
$y=(x,t,z)$. The new set is a weighted Minkowski sum of a \emph{hidden
summand} $H_\pi$, which contains a scaled copy of $S_\pi$, and a \emph{public
summand} $P_a$; data that do not depend on $\pi$ are called \emph{public}.
The $z$-coordinate sets the diameter: both summands attain their diameter
along the $z$-axis. The $t$-coordinate makes the hidden optimizer compatible
with the public summand: the point $(0,b,0)$ of $P_a$ is a support point in
the direction $n_\pi=(aq_\pi,b,0)$ for every $\pi$, so the public part of the
optimizer does not depend on $\pi$ (\cref{lem:hard-geometry}). Fix the
desired $L,\mu,\alpha,D$ with $0<\alpha D<2$. The weight $\eta$ of the hidden
summand and the parameters $a$ and $b$ of the public summand are chosen so
that the diameter is $D$:
\begin{equation}\label{eq:shape}
 \eta=\tfrac12\min\Bigl\{1-\frac{\alpha D}2,\frac{\alpha D}{2\sqrt2\,C}\Bigr\},\qquad
 \sqrt2\,C\eta\sqrt{1-b^2}+(1-\eta)b=\frac{\alpha D}2\quad\text{and}\quad a=\sqrt{1-b^2}.
\end{equation}
with $b\in(0,1)$ the smallest root; such a root exists because at zero the
left side of the middle equation is at most $\alpha D/4$ and at one it exceeds
$\alpha D/2$. All these scalars are public. For $y=(x,t,z)\in\R^{d+2}$ we set
\begin{align}
 H_\pi&=\left\{y:\norm y^2+2a\sum_iw_i^\pi|x_i|+2b|t|
                                                \le 2a^2 C^2\right\},\notag\\
 P_a&=\left\{y:(\norm x+a)^2+t^2+z^2\le1\right\},\notag\\
 K_\pi&=\tfrac1\alpha\big(\eta H_\pi+(1-\eta)P_a\big).
 \label{eq:body}
\end{align}
where the sum is a Minkowski sum. The section of $H_\pi$ at $t=z=0$ is
$aS_\pi$; together with the two properties above, this allows us to
adjust the diameter while retaining the part of the optimizer that depends
on $\pi$.

Let $s=\eta a/\alpha$, $t_0=(1-\eta)b/\alpha$ and
$t_c=t_0+L\eta\lambda b/(\alpha\mu)$; the optimizer will be
$(su_\pi,t_0,0)$, and $t_c$ is the $t$-coordinate of the unconstrained
minimizer of the objective. The common objective is
\begin{equation}\label{eq:hard-objective}
       f(x,t,z)=\tfrac L2\norm{x-sM\one}^2
                         +\tfrac\mu2\big((t-t_c)^2+z^2\big).
\end{equation}
Its Hessian is $\operatorname{diag}(LI_d,\mu,\mu)$, and the point
$(0,t_0,0)$ is a feasible initialization shared by all instances, which we give
to the method as its starting point $x_{\rm in}$.

\begin{restatable}{lemma}[Optimizer and diameter~\leanverified]{lem:hard-geometry}
The optimizer on $K_\pi$ is $y_\pi^\star=(s u_\pi,t_0,0)$, and for
every feasible $y=(x,t,z)$,
\claimequation{eq:loss}{             f(y)-f(y_\pi^\star)\ge\tfrac L2\norm{x-su_\pi}^2 .
}
The set $K_\pi$ has diameter $D$ and is $\alpha$-strongly convex.
\end{restatable}
\begin{paperproof}{lem:hard-geometry}
For signs $\sigma_i\in\{-1,1\}$ let $v_\sigma=(\sigma_iw_i^\pi)_i$. For
all signs $\sigma_i,\omega\in\{-1,1\}$,
\[
 \norm{y+(av_\sigma,\omega b,0)}^2
   =\norm y^2+2a\ip{v_\sigma}x+2\omega bt+a^2\textstyle\sum_iw_i^2+b^2 ,
\]
and $a^2\sum_iw_i^2+b^2=1-2a^2C^2$ since $\sum_iw_i^2+2C^2=1$ and
$a^2+b^2=1$. The maximum over the signs replaces the middle terms by
$2a\sum_iw_i^\pi|x_i|+2b|t|$, so $H_\pi$ is the intersection of the unit balls
centered at $(-av_\sigma,-\omega b,0)$. Similarly, the maximum of
$\norm{y+(av,0,0)}^2=\norm x^2+2a\ip vx+a^2+t^2+z^2$ over unit vectors $v$ is
$(\norm x+a)^2+t^2+z^2$, so $P_a$ is the intersection of the unit balls
centered at $(-av,0,0)$ with $\norm v=1$. The unit vector $n_\pi=(aq_\pi,b,0)$
supports $H_\pi$ at $(au_\pi,0,0)$ and $P_a$ at $(0,b,0)$: in the first
intersection we use the ball centered at $(-aw^\pi,-b,0)$, in the second the
one centered at $(-aq_\pi,0,0)$, and the two indicated feasible points have
outward normal $n_\pi$ on the respective spheres. Their weighted sum,
multiplied by $1/\alpha$, is $y_\pi^\star$ and has the same supporting normal. By
\eqref{eq:base-opt} and \eqref{eq:hard-objective},
$-\nabla f(y_\pi^\star)=(L\eta\lambda/\alpha)n_\pi$, so first-order optimality and an
expansion of the quadratic prove the optimizer formula and \eqref{eq:loss}.

The maximal norms on $H_\pi$ and $P_a$ are $\sqrt2\,Ca$ and $b$, respectively:
the defining inequalities bound the norms by these values, and equality is
attained at the positive and negative points on the $z$-axis. Central
symmetry and \eqref{eq:shape} therefore give
$\diam(K_\pi)=2(\sqrt2\,C\eta a+(1-\eta)b)/\alpha=D$. Finally, intersections of unit
balls are $1$-strongly convex, weighted Minkowski averages preserve this
constant (\cref{lem:averages}), and scaling by $1/\alpha$ gives the claimed strong
convexity.
\end{paperproof}

\subsection{\texorpdfstring{Simulating the LMO of $K_\pi$}{Simulating the LMO of K\_pi}}
We now show that a linear minimization over $K_\pi$ can be simulated by
one linear minimization over $S_\pi$.
\begin{restatable}{lemma}[One query suffices~\leanverified]{lem:simulate}
For the oracle selection $\LMO_{K_\pi}(0)=0$, one linear minimization
over $K_\pi$ can be computed from at most one linear minimization over
$S_\pi$ and public data.
\end{restatable}
\begin{paperproof}{lem:simulate}
We work with maximization in the direction $(p,q,v)$, which amounts to
negating the LMO direction. The support point of $K_\pi$ is $1/\alpha$ times the
weighted sum of the support points of its two summands. For the public
summand $P_a$, put $\zeta=(q,v)$ and $\nu=\norm{(p,\zeta)}>0$; its support
point is
\begin{equation}\label{eq:public-support}
 \begin{cases}
   \big((\norm p/\nu-a)p/\norm p,\ \zeta/\nu\big),&\norm p>a\nu,\\
   \big(0,\ b\zeta/\norm\zeta\big),&\norm p\le a\nu .
 \end{cases}
\end{equation}
Indeed, among the points of $P_a$ with $\norm x=\xi$, the best inner product is
$\norm p\,\xi+\norm\zeta\sqrt{1-(\xi+a)^2}$, and its maximum over
$0\le \xi\le1-a$ is attained at $\xi=(\norm p/\nu-a)_+$. In the second case
of \eqref{eq:public-support} we have $\zeta\ne0$, since $a<1$.

For the hidden summand $H_\pi$, the support point in a nonzero direction
has coordinates
\begin{equation}\label{eq:soft}
 x_i=\sgn(p_i)(|p_i|/\ell-a w_i^\pi)_+,\quad
 t=\sgn(q)(|q|/\ell-b)_+\quad\text{and}\quad z=v/\ell
\end{equation}
for the unique $\ell>0$ satisfying
\begin{equation}\label{eq:threshold}
 \sum_i(p_i^2/\ell^2-a^2(w_i^\pi)^2)_+
           +(q^2/\ell^2-b^2)_++v^2/\ell^2=2a^2C^2 .
\end{equation}
Indeed, the origin is strictly feasible for the support maximization,
and its multiplier for the half-scaled defining inequality in
\eqref{eq:body} is positive for a nonzero direction. Maximizing the
Lagrangian coordinatewise gives \eqref{eq:soft}, and substituting into the
boundary equation gives \eqref{eq:threshold}, whose left side, as a
function of $1/\ell^2$, is continuous and strictly increasing once
positive.

If $p\ne0$, we query $u=\LMO_{S_\pi}(-p)$. For the direction $(p,0,0)$,
which has no $t$- and $z$-components, the support point of $H_\pi$ is
$(au,0,0)$, and the observed vector $u$ determines the weights
$w_i^\pi$ of all coordinates with $u_i\ne0$: the multiplier for the
original set is
\[
 \ell_{\rm old}=
 \frac{\sum_i|p_i u_i|}{C^2+\norm u^2/2}\quad\text{and}\quad
 w_i^\pi=|p_i|/\ell_{\rm old}-|u_i|\quad(u_i\ne0),
\]
as in \citet[Lemma~3.1]{pokutta2026randomized}. The multiplier in
\eqref{eq:threshold} with $q=v=0$ is $\ell_{\rm old}/a$, and restoring $q,v$
adds nonnegative terms, so the new multiplier is at least $\ell_{\rm old}/a$.
Consequently $|p_i|/\ell>aw_i^\pi$ implies $|p_i|/\ell_{\rm old}>w_i^\pi$;
that is, every coordinate $x_i$ that is nonzero in the new answer
satisfies $u_i\ne0$. We may therefore omit all other indices in
\eqref{eq:threshold} and solve the resulting known scalar equation exactly,
since it is piecewise linear in $1/\ell^2$ with explicit breakpoints, and
\eqref{eq:soft} then returns all coordinates. If $p=0$, the sum over $i$ in \eqref{eq:threshold} vanishes and the
entire answer is public; at the zero direction the selection
$\LMO_{K_\pi}(0)=0$ applies.
\end{paperproof}

\Cref{lem:hard-geometry} shows that $K_\pi$ is $\alpha$-strongly convex;
the next lemma shows that no larger constant is possible.

\begin{restatable}{lemma}[The largest strong convexity constant~\leanverified]{lem:sharp}
The largest strong convexity constant of $K_\pi$ is $\alpha$.
\end{restatable}
\begin{paperproof}{lem:sharp}
Let $v_A(p)$ denote the support point of a strongly convex set $A$ in
direction $p\ne0$, and perturb the unit normal $n_\pi$ from
\cref{lem:hard-geometry} to $p_\delta=n_\pi+\delta e_z$, where $e_z$ is the
last coordinate vector. For $H_\pi$, the $z$-coordinate of the support point
is $\delta/\ell_\delta$ by \eqref{eq:soft}. At $\delta=0$ the choice
$\ell_0=1$ in \eqref{eq:soft} gives the boundary point $(au_\pi,0,0)$, so it
solves \eqref{eq:threshold}; since the scalar equation is continuous and
strictly monotone at its positive right side, bracketing its root on either
side of $1$ shows $\ell_\delta\to1$. For $P_a$, the $x$-component $aq_\pi$ of
$p_\delta$ has norm $a$ and $\norm{p_\delta}=\sqrt{1+\delta^2}$, so the second
case of \eqref{eq:public-support} gives the $z$-coordinate
$b\delta/\sqrt{b^2+\delta^2}$. Thus
\[
 \ip{e_z}{v_{K_\pi}(p_\delta)-v_{K_\pi}(n_\pi)}
       =\frac1\alpha\left(\eta\,\delta/\ell_\delta+
           (1-\eta)b\delta/\sqrt{b^2+\delta^2}\right)
       =\frac\delta\alpha+o(|\delta|).
\]
while the corresponding unit directions differ by $|\delta|+o(|\delta|)$ in
norm. If $K_\pi$ is $\beta$-strongly convex, its support map on the unit
sphere is $1/\beta$-Lipschitz by \cref{lem:support}, and letting
$\delta\to0$ gives $\beta\le\alpha$. The reverse inequality is
\cref{lem:hard-geometry}.
\end{paperproof}

\subsection{Proof of the lower bound}\label{sec:lower-proof}
We are now ready to prove \cref{thm:lower}.
\begin{paperproof}{thm:lower}
Let $\mathcal A$ be a randomized method that makes at most $T$ calls, as
in \cref{thm:lower}. We run $\mathcal A$ on $K_\Pi$ and answer each of its linear
minimizations by \cref{lem:simulate}; the first-order information is
obtained by evaluating the common quadratic \eqref{eq:hard-objective}. By
induction on the transcript, this reproduces exactly the answers that
$\mathcal A$ would receive on $K_\Pi$, using at most $T$ original queries. In
particular, if the output is $(\widehat x,\widehat t,\widehat z)$, then
$\widehat x/s$ is an estimator to which \cref{lem:variance} applies, and
since the full output is feasible for each instance and seed, we may use
\eqref{eq:loss} pointwise. Hence
\begin{equation}\label{eq:scaled-lower}
 \E_{\Pi,U}[f(\widehat x,\widehat t,\widehat z)-f^\star]
     \ge \tfrac{Ls^2}{2}\E_{\Pi,U}\norm{\widehat x/s-u_\Pi}^2
     \ge \frac{Ls^2}{1536d^4}.
\end{equation}

It remains to bound the scale $s$. From \eqref{eq:shape},
$b\le\frac{\alpha D/2}{1-\eta}\le\frac{2\alpha D}{2+\alpha D}$, so $b^2\le\alpha D/2$ and
$a^2\ge1-\alpha D/2$. If $\alpha D/(2\sqrt2\,C)\ge1-\alpha D/2$, then
$\eta=(1-\alpha D/2)/2$ and $s^2\ge(1-\alpha D/2)^3/(4\alpha^2)$; otherwise
$\sqrt2\,C\le1$ gives $\alpha D<1$, and $s^2\ge D^2/(64C^2)$. Using
$d=64(T+1)$ in the two cases proves \eqref{eq:lower}. The distribution is the same uniform permutation for all
methods, and some fixed permutation has an expected loss over $U$ at least
as large as the finite average. Finally, the Hessian calculation,
\cref{lem:hard-geometry} and \cref{lem:sharp} verify the four prescribed
constants.
\end{paperproof}

\paragraph{What can zero calls achieve on this family?}
On the original permutation family, \citet[Appendix~B.2]{pokutta2026randomized}
compares the lower bound with the error of returning the origin without any
oracle calls. Here the corresponding feasible point is $y_0=(0,t_0,0)$,
which is not the optimizer: its error is $Ls^2$ times the original unscaled
zero-call error, hence asymptotic to $9Ls^2/(2d^4)$ for every permutation
(\cref{app:zero-calls}). By \eqref{eq:scaled-lower}, $T$ calls can therefore
improve the expected error over returning $y_0$ by at most a constant factor
on this hard distribution. This is, of course, not a zero-call guarantee for
the class of all instances with parameters $L$, $\mu$, $\alpha$ and $D$.

\section{An \texorpdfstring{$\Omega(T^{-2})$}{Omega(T\textasciicircum-2)} lower bound for Fully-corrective Frank--Wolfe}
\label{sec:fcfw}

The Fully-corrective Frank--Wolfe (FCFW) algorithm of \citet{holloway1974extension} can change \emph{all} the weights after each LMO call, usually by minimizing the objective over the convex hull of the current active set, i.e., of the atoms collected so far.
We consider the exact, all-atoms specialization of
\citet[Algorithms~3--4]{lacoste2015global}: starting from one given atom,
$A_0=\{x_0\}$, it repeats
\[
 s_t=\LMO_S(\nabla f(x_t)),\qquad A_{t+1}=A_t\cup\{s_t\}\quad\text{and}\quad
 x_{t+1}=\argmin_{x\in\operatorname{conv}A_{t+1}} f(x).
\]
We even grant the restricted minimization for free, although in the
actual oracle model such a solve for an unknown $f$ is in general neither
free nor exact.

\begin{restatable}{theorem}[A slow trajectory for exact full correction~\leanverified]{thm:fcfw}
For every integer $T\ge1$ there is a compact convex body in $\R^{T+1}$
with diameter $32$ and largest strong convexity constant $1/128$,
and an exposed starting atom, such that exact FCFW on $f(x)=\norm{x}^2/2$
satisfies
\[
 f(x_k)-f^\star=\frac{2T-k}{2T^3}\quad(0\le k\le T).
\]
In particular, $T$ atom additions only halve the initial error, leaving
$1/(2T^2)$, so exact FCFW does not have a dimension-independent $O(T^{-4})$
guarantee on the class of $1/128$-strongly convex sets of diameter $32$,
even when only global LMOs are counted.
\end{restatable}
\proofin{app:fcfw}

Why does optimizing all weights not help here? In the construction of
\cref{app:fcfw}, all atoms up to step $T$ have the same coordinate $1/T$
along a fixed unit vector $v$, and the optimizer is the origin. The
successive corrections remove the other coordinates one at a time, but every
convex combination of these atoms still has coordinate $1/T$ along $v$ and
hence error at least $1/(2T^2)$. \Cref{app:fcfw}
proves that the actual gradients expose precisely these atoms; note that the
instance and the initialization vary with $T$. For the upper bound, each
correction contains the whole Frank--Wolfe segment and therefore achieves at
least the decrease of a short step \emph{from its own iterate}, so the
one-step inequality and induction of \citet[Lemma~1 and proof of
Theorem~2]{garber2015faster} give $O(T^{-2})$ for exact FCFW in atom
additions. Combining the two bounds gives a dimension-independent worst-case
rate of $\Theta(T^{-2})$ in atom additions for exact FCFW at the parameters
of \cref{thm:fcfw}.

For illustration, \cref{fig:ordered} shows an instance in dimension
$10{,}000$ with objective $f(x)=\norm{x}^2/2$ on which, over the plotted range
of oracle calls, the errors of FCFW and of Frank--Wolfe with line search
decay like $T^{-2}$, while the error of \cref{alg:outer} decays like
$T^{-4}$; the construction is described in \cref{app:ordered}. This is a
finite-horizon example on one fixed body, not an asymptotic rate. For
illustration we also plot the Frank--Wolfe gaps, which decay roughly like
$T^{-2}$ for all three methods; in this measure \cref{alg:outer} lags behind
FCFW and Frank--Wolfe with line search, because most of its calls are
linear minimizations inside the approximate projections.

\begin{widefigure}\centering
\includegraphics[width=\linewidth]{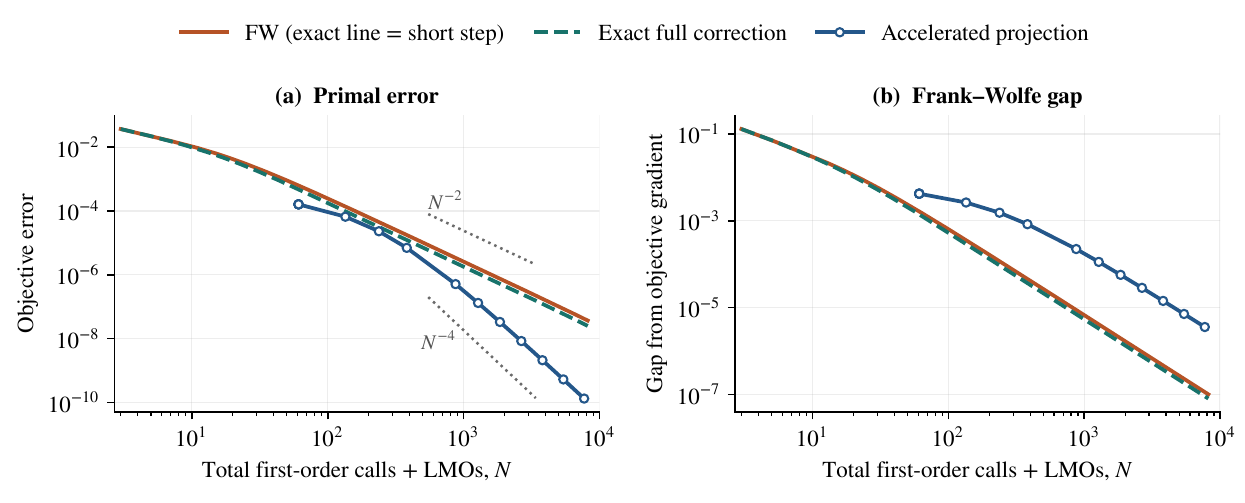}
\caption{One fixed problem and a common number $N$ of oracle calls, counting first-order
calls and linear minimizations separately. Left: objective error. Right:
the FW gap computed with the objective gradient. Blue circles are the
outputs of independent runs with prescribed accuracies; the cost of each
includes its initialization and final gap check. Dotted powers are guides,
not fits. All call counts stay below the dimension.}\label{fig:ordered}
\end{widefigure}

\section{Final remarks}
When $L,\mu,\alpha,D$ are prescribed and $0<\alpha D<2$, the optimal
worst-case expected error after $T$ oracle calls is of order $T^{-4}$.
The upper bound counts all linear minimizations used to solve the quadratic
subproblems, and the lower bound uses a fixed distribution at each horizon,
realizes the prescribed parameters on every member, and applies to methods
with arbitrary adaptive queries.

The exponent is sharp for each prescribed tuple, but the optimal dependence
of the coefficient on $L/\mu$ and $\alpha D$ remains open. For example, the
lower coefficient in \eqref{eq:lower} tends to zero as $\alpha D$ approaches
$2$, whereas the coefficient from \eqref{eq:upper-chi} need not, and an
accelerated outer loop lowers the power of $\kappa$ in the upper coefficient
from $5/4$ to $3/8$ (\cref{prop:accelerated}). At $\alpha D=2$ the ball is
determined by two support points, so projections are explicit and projected
gradient descent converges linearly in the number of calls. Exact full
correction over the current atoms cannot by itself attain the same uniform
rate (\cref{thm:fcfw}); whether an alternative step rule, in particular
standard Blended Pairwise Conditional Gradients (BPCG)
\citep{tsuji2022pairwise} or away-step Frank--Wolfe (AFW)
\citep{lacoste2015global}, attains it remains open.

For $(\alpha,q)$-uniformly convex sets with $q\ge2$ the optimal rate is
$T^{-(q+2)/(q-1)}$ (\cref{cor:uc}). Here too the exponent cannot be improved,
whereas the optimal dependence of the constants on $\kappa$, $q$ and
$\alpha D^{q-1}$ remains open, as does a lower bound for $q>2$ and
$2^q\alpha D^{q-1}>1$.

\section*{AI use statement}
Generative AI tools assisted throughout the research process with formulation and revision of mathematical arguments, implementation of verification and plotting scripts, formalization, and manuscript editing. The results emerged through sustained back-and-forth discussion, including failed attempts, counterexamples, audits, and repairs. The associated checks include symbolic calculations, numerical and adversarial tests, and machine-checked proofs for the results covered by the formalization. All claims have been independently verified by the authors. We take responsibility for the final content of this work, including text, claims or artifacts produced with the aid of generative AI.

\section*{Acknowledgements}
This research was conducted in the context of the Agentic AI in Mathematics
(EF-LiOpt-3) project at the Berlin Mathematics Research Center
MATH\textsuperscript{+} (EXC-2046/2, project ID~390685689), funded by the
Deutsche Forschungsgemeinschaft (DFG, German Research Foundation) under
Germany's Excellence Strategy. This work has been partially supported by
OpenAI's Academic Researchers program.

\bibliographystyle{plainnat}

\clearpage

\appendix
\PrintDeferredProofs
\section{Supporting balls and the endpoint}\label{app:geometry}
This appendix proves \cref{lem:support,lem:inball} and collects further
geometric facts used in the proofs of the upper and the lower bound. The diameter restriction and the characterization of the
endpoint also appear in \citet[Section~1]{grimmer2026lower}. Some of
these results are folklore, but we include proofs for completeness. Support
points and outward normals are defined in \cref{sec:model}.

\restateclaim{lem:support}
\begin{proof}[Proof of \cref{lem:support}]
For $0<\theta<1$, consider the point of the ball in \cref{def:set} that lies
in direction $\nu$ from $(1-\theta)x+\theta z$. Taking its inner product with
$\nu$, subtracting $\ip\nu x$, and dividing by $\theta$ gives
$\ip{\nu}{x-z}\ge\alpha(1-\theta)\norm{x-z}^2/2$, and letting
$\theta\downarrow0$ gives the inequality in \eqref{eq:support-ball}; the
inclusion follows from
$\norm{z-x+\nu/\alpha}^2=\norm{z-x}^2-\tfrac2\alpha\ip\nu{x-z}+\alpha^{-2}\le\alpha^{-2}$.
In particular, two maximizers for the same normal must coincide. Adding the
two inequalities for the normals $p/\norm p$ and $q/\norm q$ gives
\[
 \alpha\norm{v(p)-v(q)}^2
 \le\ip{p/\norm p-q/\norm q}{v(p)-v(q)},
\]
which proves \eqref{eq:support-lip}. Uniqueness of the maximizer gives
$\nabla\sigma_S(p)=v(p)$ for $p\ne0$. Finally,
\[
 \norm{p-q}^2=(\norm p-\norm q)^2+
     \norm p\,\norm q\left\lVert p/\norm p-q/\norm q\right\rVert^2 ,
\]
and points $p,q$ of a halfspace $\{p:\ip pu\ge h\}$ with $\norm u=1$ have norms at least $h$, which together with
\eqref{eq:support-lip} gives the Lipschitz bound on such halfspaces.
\end{proof}

\restateclaim{lem:inball}
\begin{proof}[Proof of \cref{lem:inball}]
Let $x,z$ attain the diameter. By \cref{def:set}, their midpoint is the
center of a ball of radius $\alpha D^2/8$ in $S$, so $S$ has width at least
$\alpha D^2/4$ in every unit direction. In direction $g/\norm g$ this width
is at most $\norm{s_+-s_-}$. Applying \cref{def:set} once more, now to $s_+$
and $s_-$, gives the ball of radius $r$ and its lower bound, and the
diameter of this ball is at most $D$.
\end{proof}

\begin{lemma}[Intersections and Minkowski averages~\leanverified]\label{lem:averages}
Intersections of $1$-strongly convex sets are $1$-strongly convex.
So is $\eta A+(1-\eta)B$ when $A,B$ are $1$-strongly convex and
$0\le\eta\le1$. In particular these statements apply to unit balls.
\end{lemma}
\begin{proof}
For a unit ball with center $o$, the squared norm of
$(1-\theta)x+\theta z-o$ is at most $1-\theta(1-\theta)\norm{x-z}^2$, and the
inequality $\sqrt{1-v}\le1-v/2$ for $0\le v\le1$ verifies \cref{def:set}.
Under intersection, the required ball is contained in each of the sets and
hence in their intersection. For the average, we write the two endpoints as
weighted sums of points in $A$ and $B$ and let $d_A,d_B$ be the
corresponding differences of endpoints. The weighted sum of the two balls
from \cref{def:set} is a ball around the required center, and by convexity
of the squared norm its radius is at least
$\theta(1-\theta)\norm{\eta d_A+(1-\eta)d_B}^2/2$.
\end{proof}

\begin{proposition}[The endpoint $\alpha D=2$]\label{prop:ball}
Every compact $\alpha$-strongly convex set of positive diameter satisfies
$\alpha D\le2$. If equality holds, $S$ is determined exactly by two
linear minimizations, after which the problem can be solved to accuracy $\eps$
with $O(1+\kappa\log(2+LD^2/\eps))$ first-order evaluations.
\end{proposition}
\begin{proof}
The balls in \eqref{eq:support-ball} have intersection
$S$: if $z\notin S$, its nearest point $x$ in $S$ has outward normal
$(z-x)/\norm{z-x}$, and the associated ball excludes $z$. In particular
$D\le2/\alpha$. At equality, every such ball contains a diametral pair at
distance $2/\alpha$ and therefore has the midpoint of that pair as its center, so
the intersection is that ball.

Two opposite nonzero LMO directions then give antipodal points and their
midpoint $c$, and the projection onto this known ball is
$c+(y-c)/(\alpha\norm{y-c})$ if $\norm{y-c}>1/\alpha$ and $y$ otherwise. We minimize the
first quadratic upper model at $c$ by this projection; by comparison with
the atom $\LMO_S(\nabla f(c))$ as in the proof of \cref{thm:upper}, its gap is at most
$LD^2/2$. Each subsequent projected gradient step satisfies
\eqref{eq:outer-contract} with zero model error and hence contracts by the
factor $1-1/\kappa$. If $\mu=L$, the first exact model minimization already
solves the problem, by the same comparison with $\theta=1$.
\end{proof}

\section{Parameter comparisons and the Frank--Wolfe example}\label{app:comparisons}
\subsection{What the earlier lower bounds establish}\label{sec:earlier}
Two choices must be kept track of in a lower bound: who chooses the hard
instance relative to the algorithm's random seed, and who chooses its
diameter relative to the number of oracle calls?

For the first choice, \citet[Theorem~1.1]{grimmer2026lower} fix $T,L,\alpha$
and, for each deterministic method, exhibit an instance on which its
output is infeasible or has error at least $L\diam(S)^2/[528(T+1)^2]$.
In their model the method may choose the LMO direction after observing the
current gradient, whereas in our model both arguments of a call are fixed
beforehand (\cref{sec:model}); their separate result for span methods holds
on a fixed ordered instance. For unrestricted randomized methods, choosing a
hard instance separately for each realization of the seed need not give a
single instance with large expected loss.
\citet[Theorem~2.7]{pokutta2026randomized} resolves this issue with one
distribution of permuted sets for each $T,L,\alpha$: every randomized method
incurs the stated expected loss under this distribution, even if the
distribution is known to the method. The probability and stopping-time
results \citep[Theorem~2.9 and Corollary~2.10]{pokutta2026randomized} use the
same sets.

For the second choice, the two constructions give the same relation:
at dimension $d$, scaling the normalized set by $s>0$ gives
\begin{equation}\label{eq:old-geometry}
 \alpha=\frac1s,\qquad
 D=s\,\frac{2(2-\sqrt2)}{\sqrt{d^2+d+2}},\qquad
 \alpha D=\frac{2(2-\sqrt2)}{\sqrt{d^2+d+2}}\quad\text{and}\quad\mu=L .
\end{equation}
where $d=2(T+1)$ in the unrestricted deterministic result and
$d=64(T+1)$ in the distributional result. The scaling cancels in the product
$\alpha D$. Consequently, if we prescribe $\alpha$, the constructed diameter
$D_T$ tends to zero, and substituting it into the earlier lower bound gives
\[
 \frac{L D_T^2}{(T+1)^2}
       =\Theta\!\left(\frac{L}{\alpha^2(T+1)^4}\right).
\]
If instead we prescribe $D$ by scaling in the other direction, the resulting
strong convexity constant tends to zero. In particular, taking
$L=\mu=\alpha=D=1$ for every $T$ already puts the problem outside
\eqref{eq:old-geometry}. The remaining subsections compute the largest
strong convexity constant under rescaling and examine the span-method
extension that adds a ball. Both papers identify this coupling explicitly,
in \citet[Section~1]{grimmer2026lower} and
\citet[Appendix~B]{pokutta2026randomized}.

This distinction depends on what $D$ denotes. If one only imposes
$\diam(S)\le D$, the shrinking sets belong to that larger class for all
sufficiently large $T$ and already give a fourth-power lower bound there;
likewise, a quadratic with Hessian $LI$ satisfies any lower bound
$\mu\le L$ on the strong convexity of the objective. Requiring the
\emph{actual} diameter to equal $D$ and the extremal Hessian eigenvalues to
equal $\mu$ and $L$ asks for more. To summarize the quantifiers, fix
$T,L,\alpha$ and let $\mathcal D$ denote a distribution over problem
instances; the order in which a method and a hard instance may be chosen is
then
\[
\begin{array}{@{}lll@{}}
 \text{Grimmer--Liu} &
    \forall\,\mathcal A_{\rm det}\ \exists\, S_\pi &
       \mu=L,\quad \diam(S_\pi)=D_T,\\
 \text{Pokutta} &
    \exists\,\mathcal D\ \forall\,\mathcal A_{\rm rand} &
       \mu=L,\quad \diam(S_\pi)=D_T,\\
 \text{\Cref{thm:lower}} &
    \forall\,\mu,D\ \exists\,\mathcal D\ \forall\,\mathcal A_{\rm rand}
      &\diam(S)=D .
\end{array}
\]
The last line ranges over admissible $\mu,D$ prescribed independently of
$T$, while the dimension and the distribution may vary with $T$, and each
member of the distribution has the original four parameters. To determine
the oracle complexity we also need a method attaining the fourth-power
rate; the upper estimate for classical Frank--Wolfe has order
$L(D^2+\kappa/\alpha^2)/(T+1)^2$ \citep{garber2015faster}. A construction at
prescribed parameters and an upper bound with the same exponent are thus
two distinct requirements.
\subsection{Scaling the original hard family}
For $S_\pi$ in \eqref{eq:base}, every vector of norm $r$ satisfies
$\sum_iw_i^\pi|x_i|\ge w_1r$, with equality on a coordinate of weight $w_1$.
Hence the maximal norm is the positive root of $r^2/2+w_1r=C^2$, namely
$C(2-\sqrt2)$, and by symmetry the diameter is twice this value. The set is
an intersection of unit balls with centers $(-\sigma_iw_i^\pi)_i$. To see that
$1$ is its largest strong convexity constant, take a boundary point with all
coordinates strictly positive; nearby points on the unit sphere centered at
$-w^\pi$ remain in the same orthant and belong to the boundary. For two
normals from this patch, the distance between the support points equals the
distance between the unit normals, so \eqref{eq:support-lip} forces every
strong convexity constant to be at most one. Scaling the set by $s$ and the
objective as $x\mapsto Ls^2\norm{x/s-M\one}^2/2$ proves
\eqref{eq:old-geometry}.

As a concrete comparison, take $L=\mu=\alpha=D=1$ in the new family.
Then $\alpha D/2=1/2$ and $\eta=1/4$ for every $d$, while $b\to2/3$, $a\to\sqrt5/3$
and $s\to\sqrt5/12$, and the geometric constants equal one at each horizon.

\subsection{Adding a Euclidean ball}
\citet[Theorem~4.2]{grimmer2026lower} also give a construction that enlarges
the set by its Minkowski sum with a ball of radius $r_b=1/\beta$, and it is
natural to ask whether this extra parameter could already prescribe the
diameter. In their normalization, let $D_d=2C(2-\sqrt2)$ be the original
diameter. The enlarged diameter is $D_d+2r_b$, and the stated strong
convexity constant $1/(1+r_b)$ is the largest one, since adding $r_bp$ to
the support point for each unit normal $p$ in the spherical patch above
changes its radius to $1+r_b$.
Their lower bound for span methods at $d=2(T+1)$ is
\[
 \left[\frac{D_d}{\sqrt{20}(T+2)}-\frac{r_b}{\sqrt2}\right]_+^2 .
\]
This is positive only if $r_b<D_d/(\sqrt{10}(T+2))=O((T+1)^{-2})$. In that
range the enlarged set still has a curvature--diameter product of order
$1/(T+1)$, and a ball of fixed positive radius gives a zero right-hand side
for all sufficiently large $T$. In \eqref{eq:body}, by contrast, the public
summand can have diameter bounded away from zero because all the optimal
normals select the same point on it.

\subsection{A feasible point before any oracle calls}\label{app:zero-calls}
On the hard distribution, the common initialization $y_0=(0,t_0,0)$ also
gives an upper estimate for the error scale in \eqref{eq:scaled-lower}.
Using $M\one-u_\pi=\lambda q_\pi$ and $\norm{q_\pi}=1$, its exact gap is
\[
 f(y_0)-f(y_\pi^\star)=\tfrac{Ls^2}{2}
      \big(dM^2-\lambda^2\big)
   =\tfrac{Ls^2\lambda^2}{2}(dw_d^2-1).
\]
Here $dw_d^2\to2$ and $\rho\sim3/d^2$, as follows by substituting
$\sum_{j=1}^d\sqrt j\sim(2/3)d^{3/2}$ into the boundary equation for $\rho$
\citep[Appendix~B.2]{pokutta2026randomized}, so the gap is asymptotic to
$9Ls^2/(2d^4)$. This calculation concerns the particular distribution,
whereas the upper bound in \cref{thm:upper} applies to every admissible
instance.

\Needspace{17\baselineskip}
\subsection{The \texorpdfstring{$\ell_2$}{ℓ2}-ball example of Halbey et al.}
Consider $S=B(0,1)\subseteq\R^2$ and $f(x)=\norm{x-p}^2$ with $\norm p=1$.
For each horizon $T$, \citet[Theorem~6 in the arXiv version]{halbey2026lower}
construct an initialization from which exact-line-search and short-step
Frank--Wolfe have error bounded below by a constant times $1/t^2$ for every
$1\le t\le T$; both the initialization and the update rule are part of this
statement. \citet[Theorem~1]{pokutta2026sharp} removes the dependence
on the horizon: on the $\ell_p$-ball for every $2\le p<3$, and in particular
in this example, a single initialization gives a run on which exact line
search and short steps agree and $t^{p/(p-1)}(f(x_t)-f^\star)$ converges to a
positive constant, $9/16$ for $p=2$; this result is checked in Lean. With $d_0=\norm{x_{\rm in}-p}>0$, the first ordinary atom is
$v_0=(p-x_{\rm in})/d_0$, and the step of \citet[Proposition~2]{halbey2026lower} gives
\[
 x_1=x_{\rm in}+\tfrac{d_0}{1+d_0}(v_0-x_{\rm in})
     =\frac{p}{1+d_0}.
\]
Its next atom is $p$, and a full step reaches the optimum. Our
initialization also behaves explicitly on this example: the first two atoms
are antipodal, so $c=0$, and with $L=2$ both the unprojected point of the
model at $c$ and the atom from $c$ equal $p$. The initial short step
therefore returns the optimum from every starting point. For a general
strongly convex set, the same initialization supplies a ball inside $S$.

\citet[Corollary~17]{halbey2026lower} also transport their exact-line-search
example to an ellipsoid with an aligned quadratic. Since a nonspherical
ellipsoid has $\alpha D<2$ by \cref{prop:ball}, the distinction between the
two results also matters inside the parameter range of \cref{cor:main}. On
such a set, \cref{alg:outer} still chooses additional atoms by linearizing
the current quadratic model at feasible trial points.

\section{A horizon-independent lower bound}\label{app:horizon}
The distribution of \cref{thm:lower} is rebuilt for every horizon. Mixing
these distributions over dyadic horizons gives a single distribution, fixed
before $T$, that forces order $T^{-4}$ for every $T$ up to a logarithmic
factor. Let $\mathcal D_T$ denote the distribution of \cref{thm:lower} at
horizon $T$, including its common feasible starting point, and let $c_0$ be
the constant there.

\begin{proposition}[One distribution for all horizons~\leanverified]\label{prop:horizon}
Let $0<\mu\le L$ and $\alpha,D>0$ with $\alpha D<2$, and put
\[
 P=\sum_{j\ge0}p_j\,\mathcal D_{2^j}\quad\text{with}\quad p_j=\frac{6}{\pi^2(j+1)^2}.
\]
Every instance in the support of $P$ attains the constants of
\cref{thm:lower} exactly. For every randomized method and every $T\ge1$, the
output after $T$ calls satisfies
\begin{equation}\label{eq:horizon}
 \E_{P,U}[f(\widehat x_T)-f^\star]\ \ge\
 \frac{3c_0}{8\pi^2(2+\log_2T)^2}\,
 L\min\left\{\frac{D^2}{(T+1)^2},\frac{(1-\alpha D/2)^3}{\alpha^2(T+1)^4}\right\}.
\end{equation}
\end{proposition}
\begin{proof}
Let $j=\lceil\log_2T\rceil$, so that $T\le2^j<2T$ and $2^j+1\le2(T+1)$.
Conditionally on the $j$th component, the instance has law
$\mathcal D_{2^j}$ and is independent of the seed, and the method uses at most
$T\le2^j$ calls. \Cref{thm:lower} at horizon $2^j$ therefore bounds the
conditional expectation below by
\[
 c_0L\min\left\{\frac{D^2}{(2^j+1)^2},\frac{(1-\alpha D/2)^3}{\alpha^2(2^j+1)^4}\right\}
 \ge\frac{c_0}{16}\,L\min\left\{\frac{D^2}{(T+1)^2},\frac{(1-\alpha D/2)^3}{\alpha^2(T+1)^4}\right\}.
\]
The other components contribute nonnegative errors, and
$p_j\ge6/(\pi^2(2+\log_2T)^2)$ since $j+1\le2+\log_2T$.
\end{proof}

The components of $P$ live in different dimensions. To work in a fixed
dimension $n$, we keep only the components with $64(2^j+1)+2\le n$ and
renormalize their weights; since $2^{\lceil\log_2T\rceil}<2T$,
\eqref{eq:horizon} then holds for all $T\le((n-2)/64-1)/2$. A component
embeds into $\R^n$ by letting the last coordinate $z$ in \eqref{eq:body}
range over $\R^{n-64(2^j+1)-1}$. The two summands and the objective
\eqref{eq:hard-objective} depend on $z$ only through $\norm z$, so the
construction is invariant under rotations of the $z$-block. By uniqueness,
every support point and the optimizer lie in the subspace in which the
$z$-part is a multiple of that of the direction, and the corresponding
section is the scalar construction. The maximal norm and the largest strong
convexity constant can be read off from the same sections, since a section
of a $\beta$-strongly convex set is $\beta$-strongly convex. Hence
\cref{lem:hard-geometry,lem:simulate,lem:sharp} and \cref{thm:lower} hold in
dimension $n$.

The bound concerns the distribution, not individual instances. In the
families of \cref{thm:lower} and of \citet{grimmer2026lower}, the negative
gradient at the optimizer is a positive multiple of the outward normal
(\cref{lem:hard-geometry} and \eqref{eq:base-opt}). The unconstrained
minimizer therefore lies outside the set, $\norm{\nabla f}\ge c>0$ on the
set, and short-step Frank--Wolfe converges linearly on each fixed instance
\citep[Section~2.2.3]{braun2025conditional}. A per-instance analogue of the
fixed-objective rates of \citet{pokutta2026nesterov} would thus need
instances whose unconstrained minimizer lies on the boundary of the set. The
factor $(2+\log_2T)^{-2}$ comes from the summable weights, and any summable
weights give the same argument with $p_{\lceil\log_2T\rceil}$; whether the
logarithm can be removed is open.

\section{Proofs for the algorithm}\label{app:scheduled}
This appendix proves \cref{prop:proj-oracle,prop:model}, shows that
every linear minimization of \cref{alg:inner} is a Frank--Wolfe query at a
computable feasible point, and lists the accelerated outer loop of
\cref{sec:accelerated}.

\subsection{Inexact projected gradient}\label{app:proj-oracle-proof}
\restateclaim{prop:proj-oracle}
\begin{proof}[Proof of \cref{prop:proj-oracle}]
The smooth upper model $M_x(z)=f(x)+\ip{\nabla f(x)}{z-x}+L\norm{z-x}^2/2$
differs from $Lq_y(z)$ only by the constant $f(x)-\norm{\nabla f(x)}^2/(2L)$. For $x=x_k$, we compare its
minimum with its value at $(1-\theta)x+\theta x^\star$, where
$\theta=\mu/L$. Strong convexity gives $M_x((1-\theta)x+\theta x^\star)\le
(1-\theta)f(x)+\theta f^\star$, since the coefficient of the squared distance
is $(L\theta^2-\mu\theta)/2=0$. Hence $H_{k+1}\le\rho H_k+L\delta_k$, and
iterating this inequality gives \eqref{eq:proj-oracle-rate}.
\end{proof}

\subsection{The points at which the model is linearized}
\begin{proposition}[Frank--Wolfe directions]\label{prop:fw}
Each atom $s_i$ in \cref{alg:inner} minimizes the linearization of $q_y$
at a feasible point $\xi_i$, which belongs to the convex hull of
$c$, $\widetilde x$ and atoms already returned. In particular, every model
query is a Frank--Wolfe query at a point that the method can compute.
\end{proposition}
\begin{proof}
We represent each auxiliary vector as $p=m(y-\xi)$ with $m>0$ and
$\xi\in S$; the residuals $y-\widetilde x$ and $y-s_i$ have such
representations with $m=1$. If $p_1,p_2$ are represented in this way, their
convex combination with coefficients $1-\gamma,\gamma$ is represented by
\[
 m=(1-\gamma)m_1+\gamma m_2\quad\text{and}\quad
 \xi=\big((1-\gamma)m_1\xi_1+\gamma m_2\xi_2\big)/m .
\]
For $\ell=\norm{y-c}>0$, the correction in \eqref{eq:halfspace} adds a
vector $\delta u=(\delta/\ell)(y-c)$ with $\delta\ge0$, which replaces $m$ by
$m+\delta/\ell$ and $\xi$ by $(m\xi+(\delta/\ell)c)/(m+\delta/\ell)$. These two
rules cover the updates of $p_i$, $w_i$ and $z_i$ and the initialization at
the next value of $h$. In particular, $-p_i=m_i(\xi_i-y)=m_i\nabla q_y(\xi_i)$,
so positive homogeneity of the LMO gives the claimed linear minimizer. The
update of $w_i$ even contains an ordinary Frank--Wolfe segment step: before
the halfspace correction, its represented point is
$(1-\theta_i)\xi_i+\theta_is_i$ with $\theta_i=1/(1+(B-1)m_i)$, and the
correction moves it along a segment toward $c$.
\end{proof}

For the quadratic objective $f(x)=L\norm{x-a}^2/2$ at the end of
\cref{sec:upper}, every atom of \cref{alg:inner} is therefore also a
Frank--Wolfe atom for $f$ itself: since $\nabla f=L\nabla q_a$, it minimizes
the linearization of $f$ at a feasible point that is a convex combination of
$c$, $\widetilde x$ and atoms already returned. Ordinary Frank--Wolfe, in
contrast, linearizes $f$ only at its current iterate and moves along a single
segment.

Given a feasible starting point and separate oracles, the queries also
satisfy the span condition of \citet[eqs.~(2.1)--(2.3)]{grimmer2026lower}:
the two initial directions are opposite multiples of an observed gradient,
$y-\xi_i=x_k-\xi_i-\nabla f(x_k)/L$, and all primal points lie in the convex
hull of the starting point and previously returned atoms.

\subsection{Proof of the projection work bound}\label{app:model-proof}
\restateclaim{prop:model}
Fix $y\ne c$ and a height $h$. We abbreviate the dual objective in
\eqref{eq:dual} by $G=G_y$ and put $v(p)=\LMO_S(-p)$. With
$g(p,s)=\norm p^2/2+\ip{s-y}p$ we have $G(p)=\max_{s\in S}g(p,s)$ and, since
$g(p,s)=\tfrac12\norm{p-(y-s)}^2-q_y(s)$, $\min_{p\in\R^n}g(p,s)=-q_y(s)$. On $Q_h$ the function
$G$ is $1$-strongly convex and $B$-smooth with $B=1+1/(\alpha h)$, since
$\nabla G(p)=p+v(p)-y$ and the support estimate in \cref{lem:support} gives
$\norm{v(p)-v(q)}\le\norm{p-q}/(\alpha h)$ there. Let
$p_h^\star=\argmin_{p\in Q_h}G(p)$.

\begin{lemma}[Estimate for the averaged atom~\leanverified]\label{lem:estimate}
In one stage of \cref{alg:inner}, set $d_0=\norm{p_0-p_h^\star}$ and
abbreviate $A=A_N$, $w=w_N$, $s=\bar s_N$. Put
$p_s=\proj_{Q_h}(y-s)$ and $E=G(w)-g(p_s,s)$. Then
\begin{equation}\label{eq:cert}
 \norm{w-p_h^\star}\le\frac{d_0}{\sqrt A},\qquad
 \norm{p_s-p_h^\star}\le\sqrt{2E}\le\frac{d_0}{\sqrt A-1}\quad\text{and}\quad
 \sqrt A\ge8 .
\end{equation}
\end{lemma}
\begin{proof}
Set $A_0=0$ and $a_i=A_i-A_{i-1}=i/(2B)$, so that $\gamma_i=a_i/A_i$. Let
\[
 \Psi_i(p)=\tfrac12\norm{p-p_0}^2+\sum_{j=1}^i a_jg(p,s_j).
\]
Since $A_i\bar s_i=\sum_{j=1}^ia_js_j$, the minimizer of $\Psi_i$ on
$Q_h$ is $z_i$ in the algorithm. We first prove by induction that
\begin{equation}\label{eq:estimate}
            A_iG(w_i)\le\min_{p\in Q_h}\Psi_i(p).
\end{equation}
Both sides vanish at $i=0$. For the induction step, abbreviate
$A'=A_{i-1}$, $a=a_i$ and $G'_i=\nabla G(p_i)$. For every $t\in Q_h$,
strong convexity of $\Psi_{i-1}$ at its constrained minimizer gives
\[
 \Psi_{i-1}(t)\ge A'G(w_{i-1})+\tfrac{1+A'}2\norm{t-z_{i-1}}^2 .
\]
Also $g(t,s_i)=G(p_i)+\ip{G'_i}{t-p_i}+\norm{t-p_i}^2/2$. We use the affine
lower bound for $G(w_{i-1})$ at $p_i$ and set $v=(A'w_{i-1}+at)/A_i$; since
$v-p_i=(a/A_i)(t-z_{i-1})$ and $Ba^2\le(1+A')A_i$, adding the last two bounds
yields
\[
 \Psi_i(t)\ge A_i\left(G(p_i)+\ip{G'_i}{v-p_i}
                              +\tfrac B2\norm{v-p_i}^2\right).
\]
The quadratic on the right is minimized over $v\in Q_h$ at
$w_i=\proj_{Q_h}(p_i-G'_i/B)$, and smoothness bounds $G(w_i)$ by its value
there, which proves \eqref{eq:estimate}. The weight inequality used above
follows from $A_i=i(i+1)/(4B)$, which also gives $\sqrt{A_N}\ge8$.

Evaluating \eqref{eq:estimate} at $p_h^\star$ and using
$g(p_h^\star,s)\le G(p_h^\star)$, we obtain $G(w)-G(p_h^\star)\le d_0^2/(2A)$,
which proves the first estimate. Evaluating it instead at $p_s$ gives
$E\le\norm{p_s-p_0}^2/(2A)$. Since $p_s$ minimizes $g(\cdot,s)$ on $Q_h$,
\[
 \tfrac12\norm{p_s-p_h^\star}^2
 \le g(p_h^\star,s)-g(p_s,s)\le G(w)-g(p_s,s)=E .
\]
and consequently $\sqrt{2E}\le(d_0+\sqrt{2E})/\sqrt A$, which proves
\eqref{eq:cert}.
\end{proof}

\begin{lemma}[Changing the halfspace~\leanverified]\label{lem:move}
For $h>0$,
\begin{equation}\label{eq:movement}
 \norm{p_h^\star}\le\frac Dr\ip{p_h^\star}u\quad\text{and}\quad
 \norm{p_{2h}^\star-p_h^\star}\le\frac{4Dh}r .
\end{equation}
Every stage of \cref{alg:inner} ends with
\begin{equation}\label{eq:stage}
 \norm{w_N-p_h^\star}\le\frac{Dh}r\quad\text{and}\quad
 \norm{p_s-p_h^\star}\le\sqrt{2E}\le\frac{Dh}r .
\end{equation}
\end{lemma}
\begin{proof}
Let $p=p_h^\star$, $v=v(p)$, $b=\ip p u$ and $\ell=\norm{y-c}$. Optimality
over $Q_h$ gives $p+v-y=\lambda u$ for some $\lambda\ge0$ with
$\lambda(b-h)=0$. Since $c+rp/\norm p\in S$ and $v$ maximizes $\ip p{\cdot}$,
\[
 r\norm p\le\ip p{v-c}=(\ell+\lambda)b-\norm p^2\quad\text{and}\quad
 \ell+\lambda=b+\ip{v-c}u\le b+D.
\]
and $\norm p^2\ge b^2$ now gives the first inequality in
\eqref{eq:movement}. If $p_h^\star\in Q_{2h}$, the two minimizers agree.
Otherwise $\ip{p_h^\star}u<2h$ and $\ip{p_{2h}^\star}u=2h$, because an interior
minimizer on $Q_{2h}$ would have zero gradient and would then also minimize
$G$ on $Q_h$; both norms are then at most $2Dh/r$, which proves the second
inequality.

At $h=D$ the optimality condition also gives
$p_D^\star=\proj_{Q_D}(y-v(p_D^\star))$, and nonexpansiveness of this
projection gives $d_0\le\norm{\widetilde x-v(p_D^\star)}\le D$. Since
$D/r\ge2$, \cref{lem:estimate} implies \eqref{eq:stage} at $D$. At the next
level $h$, the previous estimate for $w_N$ is $2Dh/r$ and
\eqref{eq:movement} adds at most $4Dh/r$, so $d_0\le6Dh/r$, and applying
\eqref{eq:cert} with $\sqrt A\ge8$ completes the induction.
\end{proof}

\begin{proof}[Proof of \cref{prop:model}]
The case $y=c$ is immediate. Otherwise consider the last stage and let
$s=\bar s_N$. If $p_s=y-s$, then $g(p_s,s)=-q_y(s)$, and for an optimizer
$x^\star_y$ of $q_y$ on $S$, the same identity gives
$G(w_N)\ge g(w_N,x^\star_y)\ge-q_y(x^\star_y)$; hence
$q_y(s)-q_y(x^\star_y)\le E\le(Dh/r)^2/2$.

In the remaining case, $p_s=y-s+\delta u$ for some $\delta>0$ and
$\ip{p_s}u=h$. By \eqref{eq:stage}, $\ip{p_h^\star}u\le(1+D/r)h$, and using
\eqref{eq:movement} and then \eqref{eq:stage} gives
$\norm{p_s}\le D(D+2r)h/r^2$. The returned segment contains a point with an
equally small residual: for $\ell=\norm{y-c}$ and $\theta=\ell/(\ell+\delta)$,
\[
       y-\bigl(c+\theta(s-c)\bigr)=\theta p_s .
\]
The model value of this point is at most $[D(D+2r)h/r^2]^2/2$, and the
model is nonnegative. In both cases, therefore, the best point on $[c,s]$
has error at most $[D(D+2r)h/r^2]^2/2$, and the stopping test gives
\eqref{eq:project}.

It remains to count the linear minimizations. The values of $h$ are
$h_j=D2^{-j}$ for $0\le j\le J$, and since $D/r\ge2$ and $\eps\le D$, the
last value satisfies $h_J>r^2\eps/(2D(D+2r))$. Moreover $D\le2/\alpha$, so
$1+1/(\alpha h_j)\le3/(\alpha h_j)$. Each pass through the inner loop uses one LMO call, and
summing over all stages gives, for absolute constants $C_1,C_2$,
\begin{equation}\label{eq:innercost}
 \sum_{j=0}^{J}\left\lceil16\sqrt{1+1/(\alpha h_j)}\right\rceil
 \le \frac{C_1}{\sqrt{\alpha h_J}}\sum_{i=0}^{J}2^{-i/2}
 \le C_2\frac{1+D/r}{\sqrt{\alpha\eps}}.
\end{equation}
This includes the work up to each change of halfspace.
\end{proof}

\subsection{The accelerated outer loop}\label{app:accelerated}
\Cref{alg:accelerated} lists the accelerated outer loop of
\cref{sec:accelerated}, the method of \cref{prop:accelerated}. It uses the
initialization of \cref{sec:compact} and the duality-gap routine of
\cref{sec:dual}.

\begin{widealgorithm}
\caption{Accelerated outer loop with approximate projections}\label{alg:accelerated}
\begin{algorithmic}[1]
\Require starting point $x_{\rm in}\in S$, accuracy $\eps>0$
\Ensure $x\in S$ with $f(x)-f^\star\le\eps$
\State $g\gets\nabla f(x_{\rm in})$
\ReturnIf{$g=0$}{$x_{\rm in}$}
\State $a\gets\LMO_S(g)$,\quad $b\gets\LMO_S(-g)$,\quad $c\gets(a+b)/2$ \Comment{center for the duality-gap routine}
\State $p_0\gets\proj_{[x_{\rm in},a]}(x_{\rm in}-g/L)$,\quad $N\gets\lceil4\sqrt\kappa\,\rceil$,\quad $s\gets0$ \Comment{$f(p_0)-f^\star\le LD^2/2$}
\While{$\Delta_s=2^{-s}LD^2/2>\eps$} \Comment{phase $s$}
  \State $\delta_s\gets\min\{D^2/2,(N+1)\Delta_s/(16L)\}$,\quad $y_0\gets p_s$,\quad $v_0\gets p_s$
  \For{$k=1,\ldots,N$}
    \State $\gamma_k\gets2/(k+1)$,\quad $\beta_k\gets2L/k$
    \State $z_k\gets(1-\gamma_k)y_{k-1}+\gamma_kv_{k-1}$,\quad $t_k\gets v_{k-1}-\nabla f(z_k)/\beta_k$ \Comment{unprojected point $t_k$}
    \State $(x_k,\hat p_k)\gets$ primal--dual pair for $t_k$ with gap at most $\delta_s$ \Comment{duality-gap routine}
    \State $v_k\gets t_k-\hat p_k$,\quad $y_k\gets(1-\gamma_k)y_{k-1}+\gamma_kx_k$
  \EndFor
  \State $p_{s+1}\gets y_N$,\quad $s\gets s+1$
\EndWhile
\State \Return $p_s$
\end{algorithmic}
\end{widealgorithm}
\section{Proof of the lower bound for Fully-corrective Frank--Wolfe}\label{app:fcfw}
\restateclaim{thm:fcfw}
\begin{proof}
All atoms chosen through step $T$ will have the same coordinate
$1/T$ along a fixed unit vector $v$, while the optimizer is the origin. To make this a trajectory of full correction, not just a set
of poorly placed atoms, we must enforce two facts: the next gradient
actually selects the prescribed atom, and the exact minimizer over the
enlarged hull has that next gradient. We verify both below.

Fix $T\ge1$ and an orthonormal basis $e_0,\ldots,e_{T-1},v$; for the
formulas only, put $e_{-1}=0$. Use the scales
\[
 b=1/T,\qquad d=T^{-3/2},\qquad A=4/\sqrt T\quad\text{and}\quad B=2/\sqrt T.
\]
Prescribe the desired corrected points and atoms by
\begin{equation}\label{eq:fcfw-atoms}
 x_i=bv+d\sum_{j=i}^{T-1}e_j\quad(0\le i\le T)\quad\text{and}\quad
 s_i=x_{i+1}-A e_i+B e_{i-1}\quad(0\le i<T).
\end{equation}
We first prove that these are genuine LMO answers on a single body, and
then that exact correction produces the claimed next gradient.

\emph{Exposing the atoms.} Let $p_{-1}=x_0$, $p_i=s_i$ for $i\ge0$,
$n_i=x_i/\norm{x_i}$ for $i\ge0$, and
$n_{-1}=(v-2\sum_{j=0}^{T-1}e_j/\sqrt T)/\sqrt5$, and define
\[
 S=B(16v,16)\;\cap\!\bigcap_{i=-1}^{T-1} B(p_i+128 n_i,128).
\]
We call $B(16v,16)$ the outer ball and $B(p_i+128n_i,128)$ the ball of
$p_i$; the ball of $p_i$ uniquely exposes $p_i$ in the minimizing direction
$n_i$. We show that all $p_i$, as well as $0$ and $32v$, belong to $S$, and
that each $p_i$ lies strictly inside all balls other than its own. For
the outer ball the test is $\norm{z}^2\le32\ip vz$: the points $0$
and $32v$ satisfy it with equality, and each $p_i$ satisfies
$\ip v{p_i}=b$ and
$\norm{p_i}^2\le 2/T^2+20/T<32/T$.

For the ball of $p_i$, the strict test at $z\ne p_i$ is
$\norm{z-p_i}^2<256\ip{n_i}{z-p_i}$. For $0\le i<T$ we have
$\norm{x_i}\le\sqrt2/T$ and $\ip{x_i}{s_i}=\norm{x_{i+1}}^2-Ad$, and the margins
against the other atoms before normalization are
\[
 \ip{x_i}{z-s_i}=\begin{cases}
 Ad+d^2,&z=x_0\text{ or }z=s_j,\ j<i,\\
 Bd-(j-i)d^2,&z=s_j,\ j>i.
 \end{cases}
\]
Both are at least $1/T^2$, as is $\ip{x_i}{-s_i}\ge Ad-2/T^2$. For the
ball of $p_{-1}=x_0$, $\ip{n_{-1}}{-x_0}=1/(\sqrt5 T)$, and since the sum of the
coordinates of $x_0$ along $e_0,\ldots,e_{T-1}$ exceeds that of any $s_j$ by at least $A-B$,
we get $\ip{n_{-1}}{s_j-x_0}\ge4/(\sqrt5 T)$. Thus, for every $p_i$ and
every $z\in\{p_{-1},\ldots,p_{T-1},0\}$ with $z\ne p_i$, the
normalized margin $\ip{n_i}{z-p_i}$ is at least $1/(\sqrt5 T)$, whereas $\norm{z-p_i}^2\le100/T$
because each of these points has norm less than $5/\sqrt T$. For $z=32v$, we use
$\ip{n_i}v\ge1/\sqrt5$ and the positive margin at zero: the margin exceeds
$32/\sqrt5$, and the squared distance is at most $37^2$. All these
inequalities are strict in the ball test, as claimed.

In particular, $\diam(S)=32$ and $0$ is the optimizer. A ball of radius $r$
is $1/r$-strongly convex, and intersections preserve a common constant by
\cref{def:set}, so $S$ is $1/128$-strongly convex. Moreover, a neighborhood
of each $p_i$ on the boundary sphere of its ball lies inside all other balls,
and along that patch $2\ip{n_i}{z-p_i}/\norm{z-p_i}^2=1/128$ for $z\ne p_i$;
hence the necessary supporting inequality \eqref{eq:support-ball} excludes
any larger constant. The strict inequalities at the points $p_i$ also give a
nonempty interior. In particular, the starting point is itself an exposed
atom rather than an arbitrary interior point.

\emph{Correcting the entire hull.} Suppose the current point is
$x_i$. By the exposure just proved, its atom is $s_i$. For every
$z\in\{x_0,s_0,\ldots,s_i\}$, the difference $z-x_{i+1}$ lies in the span of
$e_0,\ldots,e_i$ and is therefore orthogonal to $x_{i+1}$. It remains to prove
that $x_{i+1}$ is a \emph{convex}, not just an affine, combination of these
points. Let $\lambda_j$ be the weight of $s_j$, set $\lambda_{i+1}=0$, and
solve backwards for $j=i,i-1,\ldots,0$:
\[
 (A+d)\lambda_j=d\Big(1-\sum_{m=j+1}^i\lambda_m\Big)+B\lambda_{j+1}.
\]
These are exactly the equations that set the coordinates $e_j$ to zero,
with weight $1-\sum_{j=0}^i\lambda_j$ on $x_0$. Backwards induction gives
$0<\lambda_j\le d/(A+d-B)=1/(2T+1)$: the already assigned tail has at most
$T$ terms and sum less than one, and the upper bound follows by inserting it
for $\lambda_{j+1}$. The remaining weight on $x_0$ therefore exceeds $1/2$,
and the coordinates along $e_{i+1},\ldots,e_{T-1}$ and $v$ agree automatically. Orthogonality
now shows that $x_{i+1}$ uniquely minimizes the norm on the hull, and
induction from $x_0$ yields \eqref{eq:fcfw-atoms} throughout. Finally,
$\norm{x_k}^2=b^2+(T-k)d^2$, as asserted.
\end{proof}
\section{Reproducing the common finite-horizon comparison}\label{app:ordered}
This appendix describes the instance behind \cref{fig:ordered}. Its
purpose is to show the separation between the rates $T^{-2}$ and $T^{-4}$ on
one fixed problem, rather than on a family that changes with the horizon as
in \cref{thm:fcfw}. We construct a single strongly convex body in dimension
$10{,}000$ on which Frank--Wolfe with exact line search and exact FCFW,
started from the same atom, select the same atoms $p_1,p_2,\ldots$ in this
order. After $k$ atom additions, every point in the convex hull of these
atoms still has error of order $k^{-2}$, since the hull cannot change the
coordinates along $e_{k+1},\ldots,e_m$; this is the last paragraph below.
\Cref{alg:outer} also queries atoms in other directions, is not confined to
this hull, and its error decays like $T^{-4}$ over the plotted range. The
construction has three parts: prescribed atoms with a common tail, a body
obtained by adding balls around their weighted sums, and an explicit LMO for
this body.

\paragraph{Atoms with a common tail.} In dimension $m+1$ with $m=9{,}999$,
let $e_1,\ldots,e_m,v$ be the coordinate basis and $e_0=0$, and set
\[
 t_j=j+2,\quad d_j=.9/t_j^{3/2},\quad a_j=1/\sqrt{t_j},\quad
 b_j=.3/\sqrt{t_j}\quad\text{and}\quad h_j=.33/t_j\qquad(1\le j\le m).
\]
The columns of $V$ are the points
\[
 p_0=h_1v+\sum_{i=1}^m d_i e_i,\qquad
 p_j=h_jv-a_j e_j+b_j e_{j-1}+\sum_{i>j}d_i e_i\quad(1\le j\le m)\quad\text{and}\quad
 p_{m+1}=2v .
\]
A polytope with these vertices would not be strongly convex, so we instead
put a ball around each feasible weighted sum, with radius zero at each
individual column. Let $\Lambda=\{\lambda\ge0:\sum_j\lambda_j\le1\}$ and
$\beta_j=.09\norm{p_j}^2$, and define
\[
 r(\lambda)=\sum_j\beta_j\lambda_j(1-\lambda_j)\quad\text{and}\quad
 S=\{V\lambda+w:\lambda\in\Lambda,\ \norm w\le r(\lambda)\}.
\]
Concavity of $r$ gives convexity. Taking $\lambda=0$ gives the optimizer of
$f(x)=\norm{x}^2/2$, and taking a single weight strictly between zero and one
gives a ball of positive radius. The additional column $2v$ changes the
opposite support point used in the projection setup.

\paragraph{An LMO in every direction.} For a unit minimizing direction
$n$, the best offset at fixed $\lambda$ is $-r(\lambda)n$, and the remaining
problem is a strictly convex diagonal quadratic. With
$B_j=\beta_j-\ip n{p_j}$, its solution and the returned atom are
\[
 \lambda_j=\frac{(B_j-\theta)_+}{2\beta_j}\quad\text{and}\quad s=V\lambda-r(\lambda)n.
\]
where $\theta=0$ if these weights sum to at most one and otherwise $\theta>0$
is chosen so that they sum to one. Every nonzero query is normalized before
this calculation, and a zero query returns $0$. In particular, the oracle
does not look up a list of directions visited by FW.

\paragraph{Geometry used by the solver.} The run uses $5$ as an upper
bound on the diameter and $1/50$ as a lower bound on the strong convexity
constant; neither is asserted to be attained. Each column has norm at most
$2$ and $r\le\max_j\beta_j=.36$, which gives the diameter bound. To check the
curvature, let $s$ be the minimizer for $n$ with weights $\lambda_*$, and let
$z=V\lambda+w\in S$; first-order optimality for the diagonal quadratic gives
\[
 \ip n{z-s}\ge b^2+a\quad\text{with}\quad
 b^2=\sum_j\beta_j(\lambda_j-\lambda_{*,j})^2\quad\text{and}\quad a=r(\lambda)+\ip n w\ge0.
\]
With $C=\|V\operatorname{diag}(\beta)^{-1/2}\|_{\rm op}$, the centers differ
by at most $Cb$, the radii by at most $(\sum_j\beta_j)^{1/2}b$, and
$\norm{w+r(\lambda)n}^2\le2r(\lambda)a$, so the triangle and Cauchy--Schwarz
inequalities give
\[
 \norm{z-s}^2\le
 \big[(C+\sqrt{\textstyle\sum_j\beta_j})^2+2\max_j\beta_j\big]\ip n{z-s}.
\]
For these columns $C^2<60$ and $\sum_j\beta_j<1.2$. We check the first
inequality numerically, by bounding the nonnegative matrix $A^\top A$, where
$A=|V|\operatorname{diag}(\beta)^{-1/2}$ and $|V|$ is the entrywise absolute
value: for a positive vector $u$, every eigenvalue is bounded in absolute
value by $\max_i(A^\top Au)_i/u_i$. Both estimates are checked with outward
rounding, so the bracket is less than $100$. Hence $S$ lies in the supporting
ball of radius $50$ in each direction, and since each such ball lies in the
corresponding supporting halfspace, the intersection of these balls is $S$.
This proves the claimed strong convexity constant.

\paragraph{What full correction cannot change in this run.} All methods
start with the atom returned for the direction $-\sum_jd_je_j+.1v$, which is
$p_0$. In the run, we check that exact line search and exact correction both
select $p_1,p_2,\ldots$ in this order in every addition, so every point in the hull
after $k$ additions has objective error at least
\[
 \frac12\sum_{j=k+1}^m d_j^2\ \ge\ \frac{.9^2}{4}
 \big[(k+3)^{-2}-(m+3)^{-2}\big].
\]
The second inequality integrates the decreasing function $(x+2)^{-3}$ from
$k+1$ to $m+1$. This explains the observed obstruction while $k$ is below
half the dimension; it does not assert an infinite slow trajectory. The
restricted solve uses only the collected atoms. Consecutive differences have
at most three nonzero coordinates along $e_1,\ldots,e_m$, so their Gram matrix is banded
plus a rank-one term from the coordinate along $v$. We solve for the
affine-minimizing weights, check their nonnegativity, and test the
optimality inequalities against \emph{every} previously collected atom,
including those with zero weight. For the accelerated method, the
independent runs use $\eps_j=2^{-j}$ in the duality-gap test of
\cref{sec:compact}, starting at $j=1$, and coincident outputs and costs are
drawn only once. The unprojected point is formed from the first gradient,
and the knowledge that it belongs to $S$ is used neither to return it nor to
stop a run.

\section{Implementation variants}\label{sec:implementation}
A single gradient of $f$ fixes the unprojected point of a projection, but
many LMOs may be needed to compute that approximate projection. We first
count the two kinds of work separately, and then show which oracle answers
can be reused and how to choose the outer step when the smoothness constant
is unknown.
\subsection{Counting projections separately from linear minimizations}\label{sec:proj-oracle}
\paragraph{Counting projection calls.} With exact projections,
$H_K\le\rho^K H_0$ (a single step suffices if $\mu=L$). A fixed error $\delta$
instead gives $H_K\le\rho^K H_0+\kappa L\delta(1-\rho^K)$, so convergence to
zero cannot be promised from a fixed positive tolerance alone: for
$f(x)=Lx^2/2$ on $[-1,1]$, for instance, every unprojected point is zero, and
for $0<\delta\le1/2$ the oracle may return $\sqrt{2\delta}$ forever. For a
single prescribed accuracy, it suffices to take $\delta=\eps/(2\kappa L)$ and
make $\rho^K H_0\le\eps/2$. For the decreasing schedule of this paper we
use $H_0\le LD^2/2$ after initialization, $\tau=1-1/(2\kappa)$ and
$\delta_k=\eps_k^2/2=D^2\tau^k/(4\kappa)$; the recurrence then gives
$H_k\le LD^2\tau^k/2$ by induction. Thus, when $\eps<LD^2/2$, at most
$\lceil\log\frac{LD^2}{2\eps}\big/\log\frac1\tau\rceil$ gradient calls and as many approximate
projections suffice \emph{after initialization}, and none are needed if
$\eps\ge LD^2/2$. This is geometric convergence in outer iterations, not a
fourth-power rate in projection calls.

\paragraph{Charging for each projection.} If a projection at tolerance
$\delta$ costs $O(1+\delta^{-p})$ LMOs uniformly in $y$, for some $p>0$, then
the same outer schedule costs $O(\eps^{-p})$ calls in total at fixed
parameters. Indeed, $\delta_{K-1}>\eps/(2\kappa L)$ for the last required
step, and summing $\delta_j^{-p}$ backwards from it costs a factor of at most
$1/(1-\tau^p)$, not $K$. For example, ordinary short-step FW on $q_y$ gives
$p=1/2$ by \citet[Theorem~2]{garber2015faster}, since the model itself has
smoothness and strong convexity constants equal to one; this guarantees an
outer objective error of $O(T^{-2})$ after $T$ calls in total. Our
accelerated projection gives $p=1/4$ by \cref{prop:model}, hence
$O(T^{-4})$. These are upper guarantees for two implementations of the
\emph{same} outer method, not lower bounds on their trajectories.

\subsection{A compact update that reuses oracle answers}\label{sec:compact}
The outer method can be written with one approximate projection per
gradient, and neither the inradius nor the worst-case number of stages needs
to be computed. We keep the accelerated updates within a stage of
\cref{alg:inner}; replacing them by ordinary short-step Frank--Wolfe is not
justified by this argument.

\paragraph{Outer update.} We query $g=\nabla f(x_{\rm in})$ and return
$x_{\rm in}$ if $g=0$. Otherwise we obtain $a=\LMO_S(g)$ and $b=\LMO_S(-g)$
once and set
\[
 c=(a+b)/2\quad\text{and}\quad x_0=\proj_{[x_{\rm in},a]}(x_{\rm in}-g/L).
\]
We use the same $\tau$, $\eps_k$ and outer stopping rule as
\cref{alg:outer}. At each iteration we return $x_k$ if its gradient is zero;
otherwise we set $y=x_k-\nabla f(x_k)/L$ from that gradient, call the
duality-gap routine of \cref{sec:dual} with $(y,\eps_k)$, and keep whichever of its output
and $x_k$ is closer to $y$ (keeping $x_k$ on a tie). There is no separate FW
atom or segment search in an outer iteration, and the comparison costs no
oracle calls.

The duality-gap routine is described in \cref{sec:dual}; the stage weights in \cref{alg:inner} are explicit, so no weight recursion
or line search is required.

\begin{restatable}{proposition}[Compact variant~\leanverified]{prop:compact}
Under the hypotheses of \cref{thm:upper}, this variant returns a feasible
$\eps$-accurate point with the same total-call and gradient orders. In the
explicit bounds of \cref{sec:verification} the additive constants $5$ and
$3$ can be replaced by $3$ and $2$, respectively.
\end{restatable}
\begin{paperproof}{prop:compact}
Expanding \eqref{eq:dual} shows that the second term of
\eqref{eq:compact-cert} is $q_y(z)+G(p)$. Since both $0$ and $-G(p)$ are lower
bounds on the minimum model value, either term bounds the model error
without access to an optimizer. To bound the time of the first passing
test, we use the radius $r$ from \cref{lem:inball} \emph{in the proof only}. After a stage, let $s=\bar s_N$, $z=\proj_{[c,s]}(y)$ and
$p=w_N$. If $y-s\in Q_h$, then $q_y(z)+G(p)\le q_y(s)+G(p)=E$ in the notation
of \cref{lem:estimate}; if $y-s\notin Q_h$, the segment bound in the proof of
\cref{prop:model} gives $q_y(z)\le[D(D+2r)h/r^2]^2/2$. By \eqref{eq:stage},
the test therefore passes no later than the probe immediately after the
original last stage. Every failed probe supplies the first atom of its
stage, and only the successful probe adds a query, so the cost per model is
at most $1+256(1+D/r)/\sqrt{\alpha\eps_k}$.

By the initialization argument of \cref{thm:upper}, now applied at
$x_{\rm in}$ rather than at $c$, the initial short step has gap at most $LD^2/2$.
Keeping the nearer feasible point preserves the model accuracy and makes the
objective nonincreasing, so \eqref{eq:outer-contract} is unchanged. The
extra successful probe is paid for by the ordinary FW atom removed from each
outer iteration, and the setup needs two atoms and one gradient. The same
geometric sum as before proves the stated bounds.\end{paperproof}
\subsection{Backtracking without a smoothness estimate}\label{sec:backtracking}
Only the outer model uses the smoothness of $f$. For a trial curvature
$M\ge\mu$, let
\[
 m_M(z)=f(x)+\ip{g}{z-x}+\tfrac M2\norm{z-x}^2\quad\text{with}\quad
 g=\nabla f(x)\quad\text{and}\quad y=x-g/M.
\]
We need $m_M$ to predict the objective at the \emph{returned point}; it
need not be an upper bound everywhere. The following backtracking
rule still takes $\mu,\alpha,D$ as inputs, and it uses values and gradients from
our first-order oracle rather than an exact line search on $f$.

\paragraph{Setup.} We start at $x=x_{\rm in}$ with $M=\mu$, obtain
$(f(x),g)$, and return $x$ if $g=0$. The two atoms $a=\LMO_S(g)$ and
$b=\LMO_S(-g)$ are reused for all setup trials, and $c=(a+b)/2$. We try
$z=\proj_{[x,a]}(x-g/M)$; if $f(z)>m_M(z)$, we double $M$ and retry, and on
acceptance we set $x=z$ and $U=MD^2/2$. Indeed,
$m_M(z)\le m_M(a)\le f^\star+MD^2/2$ by the same comparison with the atom $a$ as in the proof of \cref{thm:upper}, so
$f(x)-f^\star\le U$ even if the initial objective gradient is arbitrarily
large.

\paragraph{Subsequent trials.} We stop if $U\le\eps$ or $g=0$, using the
cached first-order answer at the current $x$. Otherwise we compute an
approximate projection of the unprojected point $y=x-g/M$ with additive
$q_y$ error $\delta=\mu U/(4M^2)$, using \cref{sec:compact} with tolerance
$\sqrt{2\delta}$, keep the nearer of its output and $x$ as $z$, and accept
if
\begin{equation}\label{eq:adaptive-test}
 f(z)\le m_M(z)+\frac{\mu U}{4M}.
\end{equation}
On failure we double $M$ and recompute the unprojected point and the
approximate projection from the same $x$ and $U$; on success we replace $x$
by $z$ and $U$ by $(1-\mu/(2M))U$. The value of $M$ is never decreased. The
additive allowance in \eqref{eq:adaptive-test} is part of the error
accounting, not an unaccounted numerical tolerance. Each new trial point
costs one first-order evaluation; the accepted answer is cached for the next
step, and if $z=x$ its answer is reused without a call.

\begin{restatable}{proposition}[Backtracking with inexact projections]{prop:backtracking}
Under the hypotheses of \cref{thm:upper}, this rule needs no input $L$
and returns an $\eps$-accurate feasible point. At fixed parameters it uses
$O(1+\log\frac1\eps)$ first-order calls and $O(1+\eps^{-1/4})$ calls in
total as $\eps\downarrow0$, including every rejected trial.
\end{restatable}
\begin{paperproof}{prop:backtracking}
Suppose the current error is at most $U$, and compare $m_M$ with its value
at $(1-\mu/M)x+(\mu/M)x^\star$ as in \cref{prop:proj-oracle}. An accepted
point then has error at most
\[
 (1-\mu/M)U+\underbrace{M\delta}_{\text{projection error}}
            +\underbrace{\mu U/(4M)}_{\text{test allowance}}
       =(1-\mu/(2M))U.
\]
which proves the invariant without assuming $M\ge L$. If $M\ge L$, the
descent lemma ensures acceptance even without the allowance. Over \emph{the
entire run} there are therefore at most $J=\lceil\log_2\kappa\rceil$
failures, and $M\le\bar M=2^J\mu<2L$. With
$\bar\tau=1-\mu/(2\bar M)$, there are at most
$K=\lceil\max\{0,\log\frac{\bar MD^2}{2\eps}\}\big/\log\frac1{\bar\tau}\rceil$
accepted outer projections and at most $2+K+J$ first-order evaluations.

Since $U\le M D^2/2$ and $M\ge\mu$, we have $\sqrt{2\delta}\le D$
throughout. By \cref{sec:compact}, one trial projection costs at most
$1+C U^{-1/4}$ atoms, with $C=256(1+D/r)\sqrt{\bar M/\alpha}\,(2/\mu)^{1/4}$
and $r$ from \cref{lem:inball}. Every rejected projection has $U>\eps$, and
accepted updates satisfy $U_{k+1}\le\bar\tau U_k$, so summing backwards from
the last pre-update bound $U_k>\eps$ gives the atom count
\[
 2+K+J+C\eps^{-1/4}\left(J+\frac{1}{1-\bar\tau^{1/4}}\right).
\]
This count includes the setup atoms, all failed probes within a projection,
and all projections discarded by the outer test.
\end{paperproof}

\paragraph{What about a method without backtracking?}
\citet[Algorithm~3]{malitsky2024proximal} choose each new proximal step
from the previous step and the observed secant slope
$\norm{\nabla f(x_k)-\nabla f(x_{k-1})}/\norm{x_k-x_{k-1}}$.
Taking their nonsmooth term to be the indicator of $S$ makes their prox an
\emph{exact} projection. \citet[Theorem~3]{malitsky2024proximal} gives convergence and a best-iterate
bound for that interface, and \citet[Remark~6]{malitsky2024proximal} discusses, but does not derive,
the strongly convex rate. A secant, however, is not a majorant in other
directions: for the Hessian $\operatorname{diag}(1,16)$, a secant along
the first coordinate axis sees $1$ while a step along the second sees $16$. This is not a counterexample to
their algorithm, but it explains why simply substituting the secant for $L$
in our error schedule has no such proof. \Cref{prop:backtracking} gives a
guarantee without $L$ for our inexact prox; a line-search-free version with
the same oracle counts would need a separate analysis.

\section{Uniformly convex sets}\label{app:uniform}
This appendix proves \cref{thm:uc,cor:uc} and a consequence for strongly
convex sets with small $\alpha D$ (\cref{cor:small-curvature}). The proofs
follow those for strongly convex sets, and we give only the steps that change.
For the upper bound, the dual of the projection problem is smooth only up to
an additive error; accelerated steps accumulate this error, which forces
longer stages and leads to the exponent $(q+2)/(q-1)$. For the lower bound,
uniform convexity limits the scale of the hidden summand through its diameter,
which the lift of \cref{sec:lower} does not keep small; a hidden summand of
smaller diameter gives the same exponent. Throughout, $q\ge2$, and uniform
convexity is in the sense of \eqref{eq:uc}. All statements of this appendix
are formally verified; the formalization is published as Lemmata entry
2612.00028 \citep{pokutta2026optimal}.

\restateclaim{thm:uc}

\subsection{The upper bound}\label{app:uc-upper}
Let $S$ be compact, convex and $(\alpha,q)$-uniformly convex with diameter
$D>0$, and put $\vartheta=(q-1)/(q+2)$. The method of \cref{thm:uc}\,(i) is \cref{alg:outer} with two changes:
the ball in its line~4 has the radius $r=\alpha\norm{s_+-s_-}^q/4$, and at
height $h$ \cref{alg:inner} uses, in place of $B=1+1/(\alpha h)$ and
$N=\lceil16\sqrt B\rceil$,
\begin{equation}\label{eq:uc-stage}
 B_h=1+\frac{1}{2\alpha h\rho_h^{q-2}}\quad\text{and}\quad
 N_h=\bigl\lceil32\sqrt{B_h}\,\bigr\rceil\quad\text{with}\quad
 \rho_h=\min\Bigl\{\Bigl(\frac{h}{132\alpha}\Bigr)^{1/q},
   \Bigl(\frac{\sqrt2\,h^{3/2}}{132\sqrt\alpha}\Bigr)^{2/(q+2)}\Bigr\}.
\end{equation}
The following lemma replaces \cref{lem:support,lem:inball}.

\begin{lemma}[Support points and a ball~\leanverified]\label{lem:uc-support}
If $\nu$ is a unit outward normal at $x\in S$, then
\begin{equation}\label{eq:uc-scaling}
 \ip\nu{x-z}\ge\alpha\norm{x-z}^q\qquad(z\in S),
\end{equation}
so the support point $v(p)$ in each direction $p\ne0$ is unique. Moreover,
$\alpha D^{q-1}\le2$, and for any nonzero $g$ the points $s_\pm=\LMO_S(\pm g)$
and $c=(s_++s_-)/2$ and the radius $r=\alpha\norm{s_+-s_-}^q/4$ satisfy
\[
 B(c,r)\subseteq S\quad\text{and}\quad
 \frac\alpha4\Bigl(\frac{\alpha D^q}2\Bigr)^q\le r\le\frac D2 .
\]
\end{lemma}
\begin{proof}
For $\theta\in(0,1)$ the point
$(1-\theta)x+\theta z+\theta(1-\theta)\alpha\norm{x-z}^q\nu$ lies in $S$ by
\eqref{eq:uc}, and $x$ maximizes $\ip\nu\cdot$ over $S$. Hence
$\theta(1-\theta)\alpha\norm{x-z}^q\le\theta\ip\nu{x-z}$; dividing by $\theta$
and letting $\theta\to0$ gives \eqref{eq:uc-scaling}. Two support points $x,z$
in the same direction have $\ip\nu{x-z}=0$ and therefore coincide. For the
second part, \eqref{eq:uc} with $\theta=1/2$ and convexity give
$B((x+z)/2,\alpha\norm{x-z}^q/4)\subseteq S$ for all $x,z\in S$. A ball in $S$
has radius at most $D/2$, so a diametral pair gives $\alpha D^{q-1}\le2$, and
its ball shows that $S$ has width at least $\alpha D^q/2$ in every direction.
In particular $\norm{s_+-s_-}\ge\alpha D^q/2$, which gives the lower bound on
$r$.
\end{proof}

We keep the notation of \cref{app:model-proof}: $G=G_y$,
$g(p,s)=\norm p^2/2+\ip{s-y}p$ and $v(p)=\LMO_S(-p)$. Since
$\sigma_S(t)\ge\ip t{v(p)}$, for all $p$ and $t$,
\begin{equation}\label{eq:uc-lower-model}
 G(t)\ge G(p)+\ip{p+v(p)-y}{t-p}+\tfrac12\norm{t-p}^2 ,
\end{equation}
so $G$ is $1$-strongly convex, the vector $p+v(p)-y$ takes the role of
$\nabla G(p)$, and the minimizer $p_h^\star$ of $G$ on $Q_h$ satisfies
$p_h^\star=\proj_{Q_h}(y-v(p_h^\star))$, as before. The upper bound that
matches \eqref{eq:uc-lower-model} now has an additive error.

\begin{lemma}[The dual is smooth up to an additive error~\leanverified]\label{lem:uc-model}
Let $h>0$, $p\in Q_h$ and $t\in\R^n$. For every $\rho>0$,
\begin{equation}\label{eq:uc-model}
 G(t)\le G(p)+\ip{p+v(p)-y}{t-p}
   +\frac12\Bigl(1+\frac1{2\alpha h\rho^{q-2}}\Bigr)\norm{t-p}^2+\alpha h\rho^q .
\end{equation}
\end{lemma}
\begin{proof}
Since $\sigma_S(t)=\ip t{v(t)}$ and $\sigma_S(p)=\ip p{v(p)}$,
\[
 G(t)-G(p)-\ip{p+v(p)-y}{t-p}-\tfrac12\norm{t-p}^2
   =\ip{t-p}{v(t)-v(p)}-\ip p{v(p)-v(t)} .
\]
Let $\xi=\norm{v(t)-v(p)}$. Since $\norm p\ge h$, \eqref{eq:uc-scaling} at the
support point $v(p)$ gives $\ip p{v(p)-v(t)}\ge\alpha h\xi^q$, so the right
side is at most $\norm{t-p}\xi-\alpha h\xi^q$. If $\xi\ge\rho$, then
$\alpha h\xi^q\ge\alpha h\rho^{q-2}\xi^2$ and
$\norm{t-p}\xi-\alpha h\rho^{q-2}\xi^2\le\norm{t-p}^2/(4\alpha h\rho^{q-2})$. If
$\xi<\rho$, then
$\norm{t-p}\xi\le\norm{t-p}^2/(4\alpha h\rho^{q-2})+\alpha h\rho^{q-2}\xi^2$, and
the last term is at most $\alpha h\rho^q$.
\end{proof}

For $q=2$ and $\rho\to0$, \eqref{eq:uc-model} is the smoothness used in
\cref{sec:dual}. For $q>2$ a smaller $\rho$ lowers the additive error but
raises the quadratic coefficient, and the next lemma shows how the error
enters a stage of \cref{alg:inner}.

\begin{lemma}[A stage with an additive error~\leanverified]\label{lem:uc-stage}
Fix $h>0$ and suppose that, for some $B>0$ and $\delta\ge0$,
\[
 G(t)\le G(p)+\ip{p+v(p)-y}{t-p}+\tfrac B2\norm{t-p}^2+\delta
 \qquad(p\in Q_h,\ t\in\R^n).
\]
Run one stage of \cref{alg:inner} at height $h$ from a point $p_0\in Q_h$,
with this $B$ and a length $N$ such that $A_N\ge256$. If
$\norm{p_0-p_h^\star}\le7\beta$ and
$N\delta\le\beta^2/8$ for some $\beta\ge0$, then, in the notation of
\cref{lem:estimate},
\[
 \norm{w_N-p_h^\star}\le\beta\quad\text{and}\quad
 \norm{p_s-p_h^\star}\le\sqrt{2E}\le\beta .
\]
\end{lemma}
\begin{proof}
We follow the proof of \cref{lem:estimate} with $G'_i=p_i+s_i-y$. The identity
for $g(t,s_i)$, the affine lower bound for $G(w_{i-1})$ at $p_i$ and the
minimizing property of $w_i$ are unchanged. Smoothness was used once, to bound
$G(w_i)$ by the value of the quadratic at $w_i$; under the present hypothesis
this bound has the additional term $\delta$. The induction therefore gives
\[
 A_iG(w_i)\le\min_{p\in Q_h}\Psi_i(p)+(A_1+\cdots+A_i)\delta
          \le\min_{p\in Q_h}\Psi_i(p)+iA_i\delta .
\]
Evaluating at $p_h^\star$ and at $p_s$ as before, with $A=A_N$,
$d_0=\norm{p_0-p_h^\star}$ and $e=\sqrt{2E}$, we obtain
\[
 \tfrac12\norm{w_N-p_h^\star}^2\le\frac{d_0^2}{2A}+N\delta
 \quad\text{and}\quad
 \tfrac12\norm{p_s-p_h^\star}^2\le E\le\frac{(d_0+e)^2}{2A}+N\delta .
\]
With $d_0\le7\beta$, $A\ge256$ and $N\delta\le\beta^2/8$ the first bound gives
$\norm{w_N-p_h^\star}^2\le49\beta^2/256+\beta^2/4\le\beta^2$. If $e>\beta$,
the second would give $e^2\le(8e)^2/256+e^2/4=e^2/2$, which is impossible;
hence $e\le\beta$.
\end{proof}

The accumulated error $N\delta$ must therefore stay below a fixed fraction of
the squared radius $\beta^2$, which is of order $h^2$. The constants in
\eqref{eq:uc-stage} are chosen accordingly.

\begin{lemma}[Stage constants~\leanverified]\label{lem:uc-constants}
Let $h>0$ and $\delta_h=\alpha h\rho_h^q$, with $B_h$, $N_h$ and $\rho_h$ from
\eqref{eq:uc-stage}. Then
\[
 N_h\delta_h\le\frac{h^2}2\quad\text{and}\quad
 N_h\le33\bigl(1+c_1h^{-(q-1)/q}+c_2h^{-2\vartheta}\bigr),
\]
where $c_1$ and $c_2$ depend only on $q$ and $\alpha$.
\end{lemma}
\begin{proof}
Since $B_h\ge1$, we have
$N_h\le33\sqrt{B_h}\le33(1+(2\alpha h\rho_h^{q-2})^{-1/2})$, and therefore
\[
 N_h\delta_h\le33\,\alpha h\rho_h^q
      +\frac{33}{\sqrt2}\sqrt{\alpha h}\,\rho_h^{(q+2)/2}.
\]
The first term of the minimum in \eqref{eq:uc-stage} makes the first summand
at most $h^2/4$, and the second term does the same for the second summand. For
the bound on $N_h$, the quantity $(2\alpha h\rho^{q-2})^{-1/2}$ equals
$c_1h^{-(q-1)/q}$ if $\rho$ is the first term of the minimum and
$c_2h^{-2\vartheta}$ if it is the second, with constants that depend only on
$q$ and $\alpha$; and $\rho_h$ is one of the two.
\end{proof}

\begin{proposition}[Projection accuracy and LMO cost~\leanverified]\label{prop:uc-model}
Suppose $B(c,r)\subseteq S$ and let $0<\eps\le D$. For every $y$ and every
$\widetilde x\in S$, \cref{alg:inner} with the stage constants
\eqref{eq:uc-stage} returns $x'\in S$ with
$q_y(x')-\min_{z\in S}q_y(z)\le\eps^2/2$ using at most
\[
 K\Bigl(\frac D\eps\Bigr)^{2\vartheta}
\]
linear minimizations, where $K$ depends only on $q$, $\alpha$, $D$ and $D/r$.
\end{proposition}
\begin{proof}
The inequalities \eqref{eq:movement} use only $B(c,r)\subseteq S$, the diameter
and the optimality condition $p_h^\star=\proj_{Q_h}(y-v(p_h^\star))$, so they
hold here. We prove \eqref{eq:stage} at every height by the induction of
\cref{lem:move}, with \cref{lem:uc-stage} for $\beta=Dh/r$ in place of
\cref{lem:estimate}. Its hypothesis is \cref{lem:uc-model} with $\rho=\rho_h$,
$B=B_h$ and $\delta=\delta_h$; the length $N_h$ gives
$A_{N_h}=N_h(N_h+1)/(4B_h)\ge256$; the starting distance is at most
$D\le7D^2/r$ at $h=D$ and at most $2Dh/r+4Dh/r\le7Dh/r$ afterwards; and
$N_h\delta_h\le h^2/2\le(Dh/r)^2/8$ by \cref{lem:uc-constants} and $D/r\ge2$.
From \eqref{eq:stage} the accuracy follows as in the proof of
\cref{prop:model}. For the count, the heights are $h_j=D2^{-j}$,
$0\le j\le J$, and the stopping test of \cref{alg:inner} gives
$2^J<2D^2(D+2r)/(r^2\eps)$. By \cref{lem:uc-constants} and
$(q-1)/q\le2\vartheta$,
\[
 \sum_{j=0}^JN_{h_j}
 \le33\bigl(1+c_1D^{-(q-1)/q}+c_2D^{-2\vartheta}\bigr)\sum_{j=0}^J2^{2\vartheta j}
 \le K\Bigl(\frac D\eps\Bigr)^{2\vartheta},
\]
where
\[
 K=33\bigl(1+c_1D^{-(q-1)/q}+c_2D^{-2\vartheta}\bigr)\,
   \frac{4^{\vartheta}}{4^{\vartheta}-1}\Bigl(\frac{2D}{r}\Bigl(\frac Dr+2\Bigr)\Bigr)^{2\vartheta}.
\]
\end{proof}

\begin{proof}[Proof of \cref{thm:uc}\,(i)]
The outer loop is unchanged: \cref{prop:proj-oracle} does not use the geometry
of $S$, so the argument in the proof of \cref{thm:upper} gives
$H_k\le LD^2\tau^k/2$, at most $5+2K_0$ calls outside \cref{alg:inner} and at
most $2+K_0$ gradients, where $K_0\le1+2\kappa\log(2+LD^2/\eps)$ is the number of
outer iterations. By \cref{lem:uc-support},
$D/r\le4D/(\alpha(\alpha D^q/2)^q)$, and the constant $K$ of
\cref{prop:uc-model} is nondecreasing in $D/r$. With
$\eps_k=D\tau^{k/2}/\sqrt{2\kappa}$, iteration $k$ uses
at most $K(2\kappa)^\vartheta\tau^{-k\vartheta}$ linear minimizations in
\cref{alg:inner}. Summing backwards as in the proof of \cref{thm:upper}, with
$1-\tau^\vartheta\ge\vartheta(1-\tau)=\vartheta/(2\kappa)$ and
$\tau^{-(K_0-1)}<LD^2/(2\eps)$, bounds their total by
$(2K/\vartheta)\,\kappa\,(\kappa LD^2/\eps)^\vartheta$. This is \eqref{eq:uc-upper}
with $C=2K/\vartheta$, where $K$ is evaluated at
$D/r=4D/(\alpha(\alpha D^q/2)^q)$. The explicit forms of $K$, $c_1$ and $c_2$
show that $C$ depends on $\alpha$ and $D$ only through $\alpha D^{q-1}$.
\end{proof}

\subsection{The lower bound}\label{app:uc-lower}
A strongly convex set is uniformly convex with a constant that improves as its
diameter decreases, and uniform convexity is inherited by Minkowski sums.

\begin{lemma}[Strongly convex pieces and sums~\leanverified]\label{lem:uc-pieces}
If $A$ is $\alpha'$-strongly convex and $\norm{x-z}\le\Delta$ for all
$x,z\in A$ and some $\Delta>0$, then $A$ is
$(\alpha'/(2\Delta^{q-2}),q)$-uniformly convex. If $A$
and $A'$ are convex and $(2^{q-1}\alpha,q)$-uniformly convex, then $A+A'$ is
$(\alpha,q)$-uniformly convex.
\end{lemma}
\begin{proof}
For $x,z\in A$ we have
$\theta(1-\theta)\frac{\alpha'}{2\Delta^{q-2}}\norm{x-z}^q
 \le\frac{\alpha'}2\theta(1-\theta)\norm{x-z}^2$, so the point required by
\eqref{eq:uc} lies in the ball of \cref{def:set}. For the sum, let $x=a+a'$
and $z=e+e'$ with $a,e\in A$ and $a',e'\in A'$, and put $\xi=\norm{a-e}$ and
$\xi'=\norm{a'-e'}$. Then
$\norm{x-z}^q\le(\xi+\xi')^q\le2^{q-1}(\xi^q+\xi'^q)$, so for a unit vector $w$
we can write $\theta(1-\theta)\alpha\norm{x-z}^qw=\lambda w+\lambda'w$ with
$0\le\lambda\le\theta(1-\theta)2^{q-1}\alpha\xi^q$ and
$0\le\lambda'\le\theta(1-\theta)2^{q-1}\alpha\xi'^q$. By \eqref{eq:uc} and
convexity, $\theta a+(1-\theta)e+\lambda w\in A$ and
$\theta a'+(1-\theta)e'+\lambda'w\in A'$, and the sum of these two points is the
required one.
\end{proof}

By \cref{lem:uc-pieces}, a hidden summand with strong convexity constant
$1/R$ and diameter $\Delta$ is admissible as soon as $R\Delta^{q-2}$ is at most
a constant multiple of $1/\alpha$. In \eqref{eq:body} the hidden summand has
diameter $2\sqrt2\,aC$, of order $1/d$, because it is unconstrained in $z$ and
because of its smallest weights. We now remove both causes.

\emph{The modified family.} Fix $T\ge0$, let $d=128(T+1)$, the dimension of
the permutation family at horizon $2T+1$, with $C$, $w_j$ and $S_\pi$ as in
\eqref{eq:base} for this $d$, and let $m=T+2$. We replace the weights
$w_1,\ldots,w_{m-1}$ by $w_m$ and normalize:
\[
 \bar w_j=\frac{\max\{w_j,w_m\}}{\nu_0},\quad \bar C=\frac C{\nu_0}
 \quad\text{and}\quad \bar w_i^\pi=\bar w_{\pi(i)}
 \quad\text{with}\quad
 \nu_0^2=\sum_{j=1}^d\max\{w_j,w_m\}^2+2C^2 ,
\]
so that $\sum_j\bar w_j^2+2\bar C^2=1$ and $1\le\nu_0^2\le2$. With
$a=\sqrt3/2$, $b=1/2$ and $c=a\bar w_m$, the smallest of the weights
$a\bar w_j$, $b$ and $c$, let
\[
 \bar H_\pi=\Bigl\{y:\norm y^2+2a\sum_i\bar w_i^\pi|x_i|+2b|t|+2c|z|
                \le2a^2\bar C^2\Bigr\}
 \quad\text{and}\quad
 \bar K_\pi=R_H\bar H_\pi+R_PP_a ,
\]
with $P_a$ from \eqref{eq:body} and the scales
\[
 R_H=\min\Bigl\{\bigl(2^{q+1}\alpha(2\zeta)^{q-2}\bigr)^{-1/(q-1)},
   \frac D{4\zeta}\Bigr\}\quad\text{and}\quad R_P=D-2\zeta R_H
 \quad\text{with}\quad \zeta=\sqrt{c^2+2a^2\bar C^2}-c .
\]
The hidden part of the optimizer is
$\bar u_\pi=A\one-\rho'\bar w^\pi$ with $\rho'=1/(3d^2)$, where $A$ is the
positive root of
\begin{equation}\label{eq:uc-A}
 \tfrac d2A^2+(1-\rho')\Bigl(\sum_j\bar w_j\Bigr)A
   =\rho'\bigl(1-\tfrac{\rho'}2\bigr)\bigl(1-2\bar C^2\bigr)+\bar C^2 ,
\end{equation}
and we put $\lambda'=\rho'/(1-\rho')$ and $\bar M=A/(1-\rho')$. The objective
is \eqref{eq:hard-objective} with $\bar M$ in place of $M$ and with
$s=aR_H$, $t_0=bR_P$ and $t_c=t_0+LR_H\lambda'b/\mu$.

\begin{lemma}[Geometry of the modified family~\leanverified]\label{lem:uc-geometry}
Suppose $2^q\alpha D^{q-1}\le1$.
\begin{enumerate}
\item[(a)] $\bar H_\pi$ is an intersection of balls of radius $\sqrt{1+c^2}\le2$,
and the largest norm on it is $\zeta\le\sqrt{3/(8m)}\,\bar C$, attained at
$(0,0,\pm\zeta)$.
\item[(b)] $\bar u_\pi\ge0$, $\tfrac12\norm{\bar u_\pi}^2+\ip{\bar w^\pi}{\bar u_\pi}=\bar C^2$
and $\bar M\one-\bar u_\pi=\lambda'(\bar u_\pi+\bar w^\pi)$, and the unit
vector $n_\pi=(a(\bar u_\pi+\bar w^\pi),b,0)$ supports $\bar H_\pi$ at
$(a\bar u_\pi,0,0)$ and $P_a$ at $(0,b,0)$.
\item[(c)] $\bar K_\pi$ is convex and $(\alpha,q)$-uniformly convex with
diameter $D$, the minimizer of $f$ on it is $y_\pi^\star=(s\bar u_\pi,t_0,0)$,
and $f(y)-f(y_\pi^\star)\ge\tfrac L2\norm{x-s\bar u_\pi}^2$ for every
$y=(x,t,z)\in\bar K_\pi$.
\end{enumerate}
\end{lemma}
\begin{proof}
(a) As in the proof of \cref{lem:hard-geometry}, the defining inequality is
the maximum over all signs of
$\norm{y+(a\bar v_\sigma,\omega b,\omega'c)}^2\le1+c^2$, where
$\bar v_\sigma=(\sigma_i\bar w_i^\pi)_i$, because
$a^2\sum_j\bar w_j^2+b^2+c^2=1+c^2-2a^2\bar C^2$. Every weight in the
definition is at least $c$, and the Euclidean norm is at most the sum of the
absolute values of the coordinates, so $\norm y^2+2c\norm y\le2a^2\bar C^2$ on
$\bar H_\pi$, that is, $\norm y\le\zeta$, with equality at $(0,0,\pm\zeta)$.
Finally $\zeta^2+2c\zeta=2a^2\bar C^2$ gives
$\zeta\le a^2\bar C^2/c=a\bar C/\sqrt{2m}$, since $\bar w_m=\bar C\sqrt{2m}$.

(b) The left side of \eqref{eq:uc-A} at $A=\rho'\bar w_d$ is at most
$\tfrac32d\rho'\bar w_d^2=3\rho'd^2\bar C^2=\bar C^2$, so
$A\ge\rho'\bar w_d\ge\rho'\bar w_j$ and $\bar u_\pi\ge0$. Expanding
$\tfrac12\sum_j(A-\rho'\bar w_j)^2+\sum_j\bar w_j(A-\rho'\bar w_j)$ gives the
left side of \eqref{eq:uc-A} minus
$\rho'(1-\rho'/2)\sum_j\bar w_j^2$, which is $\bar C^2$, and the third identity
is $(1-\rho')\lambda'=\rho'$. Hence $n_\pi$ is a unit vector, and
$(a\bar u_\pi,0,0)$ satisfies the defining inequality of $\bar H_\pi$ with
equality. For
$y=(x,t,z)\in\bar H_\pi$, the inequality
$a\ip{\bar u_\pi}x\le\tfrac12(\norm y^2+a^2\norm{\bar u_\pi}^2)$ and the
defining inequality give
\[
 \ip{n_\pi}y\le\tfrac12\norm y^2+a\ip{\bar w^\pi}x+bt+\tfrac{a^2}2\norm{\bar u_\pi}^2
   \le a^2\bar C^2+\tfrac{a^2}2\norm{\bar u_\pi}^2=\ip{n_\pi}{(a\bar u_\pi,0,0)} .
\]
The statement for $P_a$ is that of \cref{lem:hard-geometry}.

(c) By (a), $R_H\bar H_\pi$ is $1/(2R_H)$-strongly convex with diameter at most
$2\zeta R_H$, and $R_PP_a$ is $1/R_P$-strongly convex with diameter
$R_P\le D$. The choice of $R_H$ gives
$2^{q+1}\alpha(2\zeta)^{q-2}R_H^{q-1}\le1$, and
$2^q\alpha R_P^{q-1}\le2^q\alpha D^{q-1}\le1$, so \cref{lem:uc-pieces} applies
to both summands and to their sum. Both summands attain their largest norms,
$\zeta R_H$ and $R_P/2$, on the $z$-axis, so
$\diam(\bar K_\pi)=2\zeta R_H+R_P=D$. The optimizer and the loss inequality
follow from (b) as in \cref{lem:hard-geometry}, since
$-\nabla f(y_\pi^\star)=LR_H\lambda'n_\pi$.
\end{proof}

The modified family depends on the positions of the replaced weights, and
these can be found with few original queries.

\begin{lemma}[Locating the replaced weights~\leanverified]\label{lem:uc-discovery}
Let $0\le k\le d-2$ and let $p$ be the indicator vector of
$\{i:\pi(i)>k\}$. Then $\LMO_{S_\pi}(p)$ has exactly one nonzero coordinate,
namely the one with $\pi(i)=k+1$. Consequently, for every $k'\le d-1$, the
$k'$ queries of this form with $k=0,\ldots,k'-1$, each formed from the
positions found before, determine $\pi^{-1}(1),\ldots,\pi^{-1}(k')$.
\end{lemma}
\begin{proof}
By \citet[Lemma~3.1]{pokutta2026randomized}, the coordinates of the answer in
direction $p$ are nonzero exactly where $\tau p_i^2>\pi(i)$, for the unique
$\tau>0$ with $\sum_i(\tau p_i^2-\pi(i))_+=1$. For the indicator vector the
left side at $\tau=k+2$ is $(k+2)-(k+1)=1$, since all other coordinates with
$p_i=1$ have $\pi(i)\ge k+2$. Hence $\tau=k+2$, and only the coordinate with
$\pi(i)=k+1$ satisfies $\tau p_i^2>\pi(i)$.
\end{proof}

\begin{lemma}[Simulation for the modified family~\leanverified]\label{lem:uc-simulate}
Let $F=\pi^{-1}(\{1,\ldots,T+1\})$ be the set of positions of the replaced
weights. For the oracle selection $\LMO_{\bar K_\pi}(0)=0$, one linear
minimization over $\bar K_\pi$ can be computed from $F$, public data and at
most one linear minimization over $S_\pi$.
\end{lemma}
\begin{proof}
We argue as in the proof of \cref{lem:simulate}. The support point of
$\bar H_\pi$ in a nonzero direction $(p,q',v)$ is given by \eqref{eq:soft}
with the weights $a\bar w_i^\pi$, $b$ and $c$, where now also
$z=\sgn(v)(|v|/\ell-c)_+$, and the multiplier $\ell$ solves
\[
 \sum_i\bigl(p_i^2/\ell^2-a^2(\bar w_i^\pi)^2\bigr)_+
   +(q'^2/\ell^2-b^2)_++(v^2/\ell^2-c^2)_+=2a^2\bar C^2 .
\]
For $i\in F$ the weight $a\bar w_m$ is public. Let $p'$ be $p$ with the
coordinates in $F$ set to zero. If $p'\ne0$, we query
$u=\LMO_{S_\pi}(-p')$, which determines $\ell_{\rm old}$ and the weights
$w_i^\pi$ of all coordinates with $u_i\ne0$ as before. Since
$\bar w_i^\pi=w_i^\pi/\nu_0$ for $i\notin F$ and $\bar C=C/\nu_0$, the
coordinates outside $F$ alone would give the multiplier
$\nu_0\ell_{\rm old}/a$, and the other terms are nonnegative; hence
$\ell\ge\nu_0\ell_{\rm old}/a$, and every coordinate $i\notin F$ that is
nonzero in the new answer has $u_i\ne0$. The scalar equation is therefore
known, and the answer follows as in \cref{lem:simulate}. If $p'=0$, all terms
of the equation are public and no query is needed.
\end{proof}

\begin{lemma}[Estimation of multiples~\leanverified]\label{lem:uc-variance}
In the setting of \cref{lem:variance}, for every real $\rho_1$,
\[
 \E_{\Pi,U}\norm{V-\rho_1(w_d\one-w^\Pi)}^2\ \ge\ \frac{\rho_1^2C^2d^2}{1536}.
\]
\end{lemma}
\begin{proof}
The proof of \cref{lem:variance} uses $\rho$ only through the factor $\rho^2$
of the conditional covariance, until the bound $\rho\ge2/d^2$ is inserted in
its last step.
\end{proof}

\begin{proof}[Proof of \cref{thm:uc}\,(ii)]
Let $\mathcal A$ be a randomized method that makes at most $T$ calls on
$\bar K_\Pi$. We first find $F$ with $T+1$ original queries
(\cref{lem:uc-discovery} with $k'=T+1$), and then run $\mathcal A$, answering
its linear minimizations by \cref{lem:uc-simulate} and its first-order queries
from the common quadratic. This reproduces the transcript of $\mathcal A$ on
$\bar K_\Pi$ with at most $2T+1$ original queries. If the output is
$(\widehat x,\widehat t,\widehat z)$, let
$V_i=\widehat x_i/s-(A-\rho'\bar w_d)$ for $i\notin F$ and
$V_i=\rho'(w_d-w_i^\pi)/\nu_0$ for $i\in F$, which is known. Since
$\bar u_{\pi,i}=A-\rho'w_i^\pi/\nu_0$ for $i\notin F$, the vector
$V-(\rho'/\nu_0)(w_d\one-w^\pi)$ vanishes on $F$ and agrees with
$\widehat x/s-\bar u_\pi$ elsewhere. \Cref{lem:uc-geometry}\,(c) and
\cref{lem:uc-variance} at horizon $2T+1$ with $\rho_1=\rho'/\nu_0$ therefore
give
\[
 \E_{\Pi,U}[f(\widehat x,\widehat t,\widehat z)-f^\star]
   \ge\frac{Ls^2}2\,\E_{\Pi,U}\norm{\widehat x/s-\bar u_\Pi}^2
   \ge\frac{Ls^2}2\cdot\frac{\rho'^2\bar C^2d^2}{1536}
   =\frac{LR_H^2\bar C^2}{36864\,d^2}.
\]
It remains to bound $R_H^2\bar C^2$. By \cref{lem:uc-geometry}\,(a) and
$m\ge d/128$ we have $(2\zeta)^2\le192\,\bar C^2/d$, and
$\bar C^2\ge1/(4d^2)$ because $C^2\ge1/(2d^2)$ and $\nu_0^2\le2$. If
$R_H=D/(4\zeta)$, then $R_H^2\bar C^2\ge D^2d/768$. Otherwise
\[
 R_H^2\bar C^2=(2^{q+1}\alpha)^{-2/(q-1)}(2\zeta)^{-2(q-2)/(q-1)}\bar C^2
   \ge(2^{q+1}\alpha)^{-2/(q-1)}\Bigl(\frac d{192}\Bigr)^{(q-2)/(q-1)}(4d^2)^{-1/(q-1)},
\]
which is $d^2$ times the second term in \eqref{eq:uc-lower}. The fixed member
is obtained as in the proof of \cref{thm:lower}.
\end{proof}

\emph{What makes the lower bound tight.} By \cref{lem:uc-pieces}, the scale of
the hidden summand is limited by $R\Delta^{q-2}\lesssim1/\alpha$, where $R$ is its
curvature radius and $\Delta$ its diameter, while the estimation error of the
permutation family at curvature radius $R$ is of order $R/d^2$. The bound is
therefore governed by how small $\Delta/R$ can be made without losing this
error. The lift of \cref{sec:lower}, used unchanged, has $\Delta/R$ of order
$1/d$ and yields only the rate $T^{-2q/(q-1)}$; the two modifications reduce
$\Delta/R$ to order $d^{-3/2}$, and the price is the $T+1$ queries of
\cref{lem:uc-discovery}. For $q=2$ the diameter does not enter the condition,
which is why \cref{sec:lower} did not need the modifications.

\subsection{The oracle complexity}\label{app:uc-complexity}
\restateclaim{cor:uc}

Throughout this subsection $p=(q+2)/(q-1)$ and $\vartheta=1/p$, as in
\cref{app:uc-upper}, and $\beta=\alpha D^{q-1}$.

\begin{proof}[Proof of \cref{cor:uc}]
\emph{Lower bound.} The family of \cref{thm:uc}\,(ii) consists of instances of
the class: its sets are convex and $(\alpha,q)$-uniformly convex with
diameter $D$ (\cref{lem:uc-geometry}) and compact, being sums of two compact
sets; its objective is $L$-smooth and $\mu$-strongly convex; and $(0,t_0,0)$
is a feasible starting point common to all members. The fixed member in \cref{thm:uc}\,(ii) therefore bounds
$V_T^{(q)}$ from below by the right side of \eqref{eq:uc-lower}, also for
deterministic methods. With $d=128(T+1)$ and $p\ge1$, the first term of the
minimum is
\[
 \frac{D^2}{768\cdot128\,(T+1)}\ \ge\ \frac{D^2}{768\cdot128\,(T+1)^p}
   =\frac{\beta^{2/(q-1)}}{768\cdot128}\cdot\frac1{\alpha^{2/(q-1)}(T+1)^p},
\]
since $D^2=\beta^{2/(q-1)}\alpha^{-2/(q-1)}$, and the second term equals
$128^{-p}\bigl(2^{2q+4}\,192^{q-2}\bigr)^{-1/(q-1)}\alpha^{-2/(q-1)}(T+1)^{-p}$.
This gives the lower bound in \eqref{eq:uc-minimax} with
\[
 c_{\rm lo}=\frac1{36864}\min\Bigl\{\frac{\beta^{2/(q-1)}}{768\cdot128},\
   128^{-p}\bigl(2^{2q+4}\,192^{q-2}\bigr)^{-1/(q-1)}\Bigr\}>0 .
\]

\emph{Upper bound for large $T$.} Let $C$ be the constant of
\cref{thm:uc}\,(i), put $A=\kappa(4p+C\kappa^\vartheta)$, and let
$T\ge15+16\kappa p$. We run the method of \cref{thm:uc}\,(i) with the accuracy
\[
 \eps_T=(2A)^p\,\frac{LD^2}{(T+1)^p},\quad\text{so that}\quad
 \Bigl(\frac{LD^2}{\eps_T}\Bigr)^{\vartheta}=\frac{T+1}{2A}=:W .
\]
Since $\log x\le p\,x^\vartheta$ for $x>0$ and
$(2+x)^\vartheta\le2^\vartheta+x^\vartheta\le2+x^\vartheta$, we have
$\log(2+LD^2/\eps_T)\le p(2+W)$. The number of calls in \eqref{eq:uc-upper} is
therefore at most
\[
 7+4\kappa p(2+W)+C\kappa^{1+\vartheta}W=7+8\kappa p+AW
   =7+8\kappa p+\frac{T+1}2\ \le\ T ,
\]
where the last step is the assumption on $T$. Hence
$V_T^{(q)}\le\eps_T$, for a deterministic method. Since $\kappa\ge1$, we have
$2A\le(8p+2C)\kappa^{1+\vartheta}$, and consequently
$(2A)^p\le(32p+2C)^p\kappa^{p+1}$.

\emph{Upper bound for small $T$.} Let $2\le T<15+16\kappa p$. As in the proof
of \cref{cor:main}, one gradient at $x_{\rm in}$ and the atom in its direction
give error at most $LD^2/2$; that argument uses only the diameter. Moreover
$T+1\le16+16\kappa p\le(32p+2C)\kappa$, so
$LD^2/2\le(32p+2C)^p\kappa^p\,LD^2/(T+1)^p$. In both cases, using
$D^2=\beta^{2/(q-1)}\alpha^{-2/(q-1)}$ once more, we obtain the upper bound in
\eqref{eq:uc-minimax} for every $T\ge2$ with
\[
 c_{\rm up}=\beta^{2/(q-1)}\,(32p+2C)^p\,\kappa^{p+1}.
\]
By \cref{thm:uc}\,(i), $C$ depends only on $q$ and $\beta$.

\emph{Number of calls.} For
$T=\max\{2,\lceil(c_{\rm up}L/(\alpha^{2/(q-1)}\eps))^{1/p}\rceil\}$ the upper
bound gives $V_T^{(q)}\le\eps$, while $V_T^{(q)}\le\eps$ implies
$(T+1)^p\ge c_{\rm lo}L/(\alpha^{2/(q-1)}\eps)$ by the lower bound. This proves
\eqref{eq:uc-calls}.
\end{proof}

The two ranges of $T$ are needed because the logarithmic term of
\eqref{eq:uc-upper}, which accounts for the outer iterations, alone exceeds
$T$ when $T$ is small compared to $\kappa$. The power $\kappa^{p+1}$ in
$c_{\rm up}$ equals $\kappa^5$ for $q=2$, as in \cref{cor:main}; we have not
attempted to accelerate the outer loop here.

\subsection{Strongly convex sets with small \texorpdfstring{$\alpha D$}{alpha D}}\label{app:uc-small}
For $q=2$ the modified family is strongly convex, and \cref{thm:uc}\,(ii)
gives a bound that \cref{thm:lower} does not contain.

\begin{corollary}[Strongly convex sets with small $\alpha D$~\leanverified]\label{cor:small-curvature}
Let $0<\mu\le L$ and let $\alpha,D>0$ satisfy $\alpha D\le1/2$. For every
$T\ge0$ there are a distribution over convex $\alpha$-strongly convex sets of
diameter exactly $D$ in dimension $d+2$, $d=128(T+1)$, and a single quadratic
$f$ that is $L$-smooth and $\mu$-strongly convex, such that every randomized
method that makes at most $T$ calls satisfies
\begin{equation}\label{eq:small-curvature}
 \E[f(\widehat x_T)-f^\star]\ \ge\ \frac{L}{36864}
   \min\Bigl\{\frac{D^2}{768\,d},\ \frac1{64\,\alpha^2d^4}\Bigr\},
\end{equation}
and so does some fixed member of the family. In particular, the right side of
\eqref{eq:small-curvature} is a lower bound for the complexity
$V_T(L,\mu,\alpha,D)$ in \eqref{eq:complexity}.
\end{corollary}
\begin{proof}
A convex set is $\alpha$-strongly convex if and only if it is
$(\alpha/2,2)$-uniformly convex. The first part is therefore
\cref{thm:uc}\,(ii) for $q=2$ with $\alpha/2$ in place of $\alpha$: the
hypothesis $2^q(\alpha/2)D^{q-1}\le1$ reads $\alpha D\le1/2$, and the second
term in \eqref{eq:uc-lower} becomes $(2^8(\alpha/2)^2d^4)^{-1}=1/(64\alpha^2d^4)$.
The second part follows as in the proof of \cref{cor:uc}, since the members
of the family are instances of the class in \eqref{eq:complexity}.
\end{proof}

For $\alpha D\le1/2$, \cref{cor:small-curvature} improves the first term
$D^2/(T+1)^2$ in \eqref{eq:lower} to order $D^2/(T+1)$, with two consequences.
If $\alpha D\le(T+1)^{-3/2}$, then
$1/(\alpha^2d^4)\ge D^2(T+1)^3/d^4=D^2/(128^4(T+1))$, so every method has
error at least of order $LD^2/(T+1)$ after $T$ calls. This is the order of the
Frank--Wolfe guarantee $2LD^2/(t+3)$ after $t$ iterations on arbitrary compact
convex sets \citep[Theorem~2.2]{braun2025conditional}; the curvature of $S$
can therefore not be exploited with fewer than about $(\alpha D)^{-2/3}$
calls. Conversely, if $T+1\ge(\alpha D)^{-2/3}$, then $(\alpha D)^2d^3\ge12$
and the second term is the smaller one, so
$V_T\ge c\,L/(\alpha^2(T+1)^4)$ with the absolute constant
$c=1/(36864\cdot64\cdot128^4)$. For such $T$, and $\alpha D\le1/2$, the factor
$(\alpha D)^2$ in the constant $c_{\rm lo}$ of \eqref{eq:minimax} is thus not
needed.

\section{Scope of the formal verification}\label{sec:verification}
This appendix records which results are formally verified, in which form, and
under which conventions of the oracle model. Formal verification guards
against gaps in the long case distinctions and the constant tracking that make
up much of our proofs, and it makes the exact hypotheses of every statement
explicit. All numbered results of the paper are verified in Lean, except
\cref{prop:ball,prop:fw,prop:backtracking}; the verified ones carry the badge
\leanverified\ in their title. The formalization is published as Lemmata
entry 2612.00028 \citep{pokutta2026optimal}.

\paragraph{How the statements are checked.}
The entry is written in Lean~4 with Mathlib and builds on two other entries of
the Lemmata repository: Lemmata entry 2611.00013 \citep{pokutta2026core},
whose definitions of uniformly convex sets and of linear minimization oracles
the statements use, and Lemmata entry 2610.00007
\citep{pokutta2026distributional} for the hard family and the estimation bound
(see the lower bounds below). The repository checks every declaration of the
entry again in the Lean kernel and admits no axioms beyond \texttt{propext},
\texttt{Classical.choice} and \texttt{Quot.sound}. The page of the entry
states the main results, numbered as in this paper, each with the Lean
statement it is bound to. These statements use the definitions of the core
entry, and the entry proves that they agree with the first-order formulations
used in the proofs. A badge means that the hypotheses and the conclusion of
the displayed statement are represented by declarations of the entry; for the
badged lemmas that the page does not state, \cref{tab:lean} names them. Where
a formal statement is packaged differently, the page or the paragraphs below
say so. All statements concern exact real arithmetic.

\begin{widetable}[htbp]
\centering\small
\caption{Declarations of Lemmata entry 2612.00028 for the badged lemmas that
its page does not state, in the namespace
\texttt{Lemmata.LinearOracleStronglyConvex.Proof}. In
\cref{lem:move,lem:uc-stage}, the minimizer $p_h^\star$ of $G$ over $Q_h$ is
characterized as the point $p\in Q_h$ with $p=\proj_{Q_h}(y-s)$, where $s$ is
the support point of $S$ in direction $p$.}\label{tab:lean}
\begin{tabularx}{\linewidth}{@{}lY@{}}
\toprule
Result & Declarations\\
\midrule
\cref{lem:estimate} & \texttt{stage\_certificate}, \texttt{half\_opt\_exists}, \texttt{dual\_growth}\\
\cref{lem:move} & \texttt{opt\_angle}, \texttt{opt\_movement}, \texttt{levels\_bound}\\
\cref{lem:uc-support} & \texttt{uc\_support\_inequality}, \texttt{uc\_support\_unique}, \texttt{uc\_diam\_bound}, \texttt{uc\_two\_atom\_inball}\\
\cref{lem:uc-model} & \texttt{uc\_half\_dual\_upper}, \texttt{uc\_dual\_model}\\
\cref{lem:uc-stage} & \texttt{stage\_with\_error}\\
\cref{lem:uc-constants} & \texttt{uc\_stage\_error}, \texttt{ucLength\_ucB\_le}\\
\cref{prop:uc-model} & \texttt{uc\_inner\_solver\_bound}, \texttt{levelsG\_bound}\\
\cref{lem:uc-pieces} & \texttt{uc\_of\_curved}, \texttt{uc\_add}\\
\cref{lem:uc-geometry} & \texttt{tight\_geometry}\\
\cref{lem:uc-discovery} & \texttt{discovery\_answer}, \texttt{discovery\_spec}\\
\cref{lem:uc-simulate} & \texttt{liftedZ\_lmo\_eq}\\
\cref{lem:uc-variance} & \texttt{estimator\_randomized\_gen\_ennreal}, \texttt{estimator\_half\_error\_gen}\\
\bottomrule
\end{tabularx}
\end{widetable}

\paragraph{Upper bounds.}
\Cref{thm:upper} is verified for the exact-real algorithm with a given
feasible starting point. The proof covers both stopping rules: for every
tolerance $0<\eps'\le D$, \cref{alg:inner} returns a feasible point with model
error at most $\eps'^2/2$ after at most $256(1+D/r)\sqrt{1/(\alpha\eps')}$
linear minimizations. The outer proof therefore does not assume an accurate
projection. Starting from an $L$-Lipschitz gradient and the strong convexity
inequality, the formal theorem gives $f(\widehat x)\le f(z)+\eps$ for every
$z\in S$, with separate-oracle counts satisfying
\[
\begin{aligned}
 N_{\mathrm{LMO}}+N_{\nabla}&\le 5+2080\left(1+\frac{128}{(\alpha D)^3}\right)
       \kappa^{5/4}\left(\frac{L}{\alpha^2\eps}\right)^{1/4},\\
 N_{\nabla}&\le 3+2\kappa\log(2+LD^2/\eps).
\end{aligned}
\]
These bounds include the initialization, every change of halfspace, and early
returns at a zero gradient. As in \cref{sec:model}, separate calls can be
implemented by oracle calls that discard the unused answer. The geometric
facts behind the algorithm, \cref{lem:support,lem:inball,lem:averages}, the
estimate of \cref{lem:estimate} and the change of halfspace in \cref{lem:move},
are separate declarations, and so is \cref{prop:model}. The compact variant in
\cref{prop:compact} is checked end to end: the duality-gap test passes by the
worst-case level, with each failed test reused in its stage and the final
successful one counted. \Cref{prop:proj-oracle} is checked with the
approximate-projection accuracy as an explicit hypothesis and every feasible
point as comparator; it proves \eqref{eq:proj-oracle-rate}, not an
implementation cost for that oracle. The accelerated outer loop of
\cref{prop:accelerated} is checked end to end for the actual restarted
algorithm with primal--dual pairs of small gap, under the same hypotheses as
\cref{thm:upper}; the gap bound for these pairs and the three-point inequality
\eqref{eq:three-point} are separate declarations. The formal theorem gives
$f(\widehat x)\le f(z)+\eps$ for every $z\in S$ with
\[
\begin{aligned}
 N_{\mathrm{LMO}}+N_{\nabla}&\le 3+\left(1+\frac{128}{(\alpha D)^3}\right)
   \left(4500\sqrt{\frac{\kappa}{\alpha D}}\log\Bigl(2+\frac{LD^2}{\eps}\Bigr)
   +9100\,\kappa^{3/8}\Bigl(\frac{L}{\alpha^2\eps}\Bigr)^{1/4}\right),\\
 N_{\nabla}&\le 1+\lceil4\sqrt\kappa\,\rceil\max\Bigl\{0,\Bigl\lceil\log_2\frac{LD^2}{2\eps}\Bigr\rceil\Bigr\}.
\end{aligned}
\]

\paragraph{Lower bounds.}
The formalization separates the inherited ingredients from ours. The permuted
family of \citet{grimmer2026lower} and the distributional estimate of
\citet{pokutta2026randomized} are taken from Lemmata entry 2610.00007
\citep{pokutta2026distributional}, which formalizes Theorems~2.7 and~2.9 of
\citet{pokutta2026randomized} together with the facts about the hard family.
On top of it, our entry derives the estimator
bound in \cref{lem:variance} for outputs anywhere in $\R^d$ from the actual
transcript fibers of the original oracle; the average over the random seed is
taken in $[0,\infty]$, so no integrability is assumed. For the lift,
\cref{lem:hard-geometry,lem:sharp} are checked for the actual family $K_\pi$
with the parameters of \eqref{eq:shape}: the optimizer formula and the loss
inequality \eqref{eq:loss}, the diameter exactly $D$, and strong convexity with
constant exactly $\alpha$ and no larger one. The entry also checks the existence
of parameters in \eqref{eq:shape}, the ordering of the water levels, the
restriction to the active coordinates and the final scalar estimate.
\Cref{lem:simulate} is checked in the following form: every exact selection
with $\LMO_{K_\pi}(0)=0$ agrees with an explicit function of the public data and
the single original answer. There, the multiplier in \eqref{eq:threshold} is
selected by the intermediate value theorem among levels that are determined by
the original answer, so the exact solution of that scalar equation is not
formalized; the lower bound does not need it. The transfer in
\cref{sec:lower-proof} is checked by induction on the transcript, and
\cref{thm:lower} is assembled for every method whose output is feasible and,
for each instance, measurable in the seed. This measurability follows from the
conventions of \cref{sec:model}, since the oracle answers depend measurably on
the queries. The formal statement has the explicit constant
$c_0=1/(3\cdot2^{35})$ and includes the fixed member of the family. A separate
declaration shows that the oracle returns the gradient of the common quadratic
and that this quadratic is $L$-smooth and $\mu$-strongly convex, with neither
constant improvable. For \cref{prop:horizon}, the mixing step is a separate
declaration in which the per-horizon bound is an explicit hypothesis: the
weights $p_j$ sum to one, $P$ is a probability distribution carried by the
instances of its components, and \eqref{eq:horizon} holds for every method
that uses at most $T$ calls. The formal version of \cref{thm:lower} discharges
this hypothesis, so \cref{prop:horizon} is checked for the actual family,
including the constants of every instance in its support.

\paragraph{Oracle complexity.}
\Cref{cor:main} is checked with the complexity \eqref{eq:complexity} defined
formally. The supremum ranges over all dimensions $n$ and all instances in
$\R^n$ of the stated class, consisting of the objective with its gradient, the
set, an exact LMO selection and a feasible starting point, or only over those
instances that attain the constants exactly. A randomized method is a family of
deterministic adaptive methods, one for each dimension and starting point,
indexed by a seed, whose outputs are feasible and measurable in the seed; the
error is $f(\widehat x_T)-\inf_Sf$ with values in $[0,\infty]$. For the upper
bound, \cref{alg:outer}, the accelerated outer loop of \cref{prop:accelerated}
and the two-call method in the proof of \cref{cor:main} are written as adaptive
query trees whose value is the output of the verified algorithm and whose
number of calls equals the counted gradient evaluations and linear
minimizations. Their duality-gap loops are cut at $T+1$ probes, which never
happens on a run with at most $T$ calls. Choosing $\eps$ so that the call bound
is at most $T$ gives a deterministic method with $T$ calls. For the lower
bound, the family of \cref{thm:lower} is transported isometrically to
$\R^{64(T+1)+2}$; for every valid method, some fixed member of the family has
error at least the rate of \cref{thm:lower}. The formal statement gives
\eqref{eq:minimax} with $c_0=1/(3\cdot2^{35})$ and $C=16\cdot2080^4$ for every
$T\ge2$, its accelerated form with $C=16\cdot18200^4$ and the threshold $T_0$
of the proof of \cref{cor:main}, and both forms of \eqref{eq:calls}, for all
four combinations of methods and instance classes. \Cref{cor:uc} is checked in
the same way for the class of compact convex $(\alpha,q)$-uniformly convex sets
of diameter $D$: the method of \cref{thm:uc}\,(i) is written as a query tree,
the family of \cref{thm:uc}\,(ii) is transported isometrically to
$\R^{128(T+1)+2}$ and equipped with an explicit exact LMO, and the formal
statement gives \eqref{eq:uc-minimax} and \eqref{eq:uc-calls} with the
constants $c_{\rm lo}$ and $c_{\rm up}$ of \cref{app:uc-complexity}, for
randomized and for deterministic methods. Here the instances of the lower
bound are only shown to belong to the class, not to attain its constants
exactly.

\paragraph{Full correction and uniform convexity.}
For \cref{thm:fcfw}, the body of \cref{app:fcfw} is defined explicitly in
$\R^{T+1}$, and exact FCFW is the all-atoms run displayed in \cref{sec:fcfw}:
an exact linear minimizer is added to the active set, and the next iterate
minimizes $f$ over the convex hull of the new active set. The run in Lemmata
entry 2611.00017 \citep{pokutta2026variants}, which formalizes fully-corrective
Frank--Wolfe as presented by \citet{braun2025conditional}, is stated only for
finitely many vertices, so our formal version uses its own definition for
arbitrary compact sets. The formal statement
contains compactness, a nonempty interior, the diameter exactly $32$, strong
convexity with constant $1/128$ and no larger one, the exposed starting atom,
the existence of exact runs, and the error formula for every exact run, with
$f^\star=0$ because $0\in S$; a second declaration derives the absence of an
$O(T^{-4})$ guarantee on this class. All results of \cref{app:uniform} are
proved for the definition of uniform convexity in Lemmata entry 2611.00013
\citep{pokutta2026core}, which is \eqref{eq:uc}; a separate declaration shows that for $q=2$ and convex sets it
is the strong convexity of \cref{def:set} with twice the constant. For the
upper bound, \cref{alg:inner} is verified once more, for a dual that satisfies
the smoothness inequality only up to an additive error, so only the uniqueness
of support points is used; the constant $C$ of \cref{thm:uc}\,(i) is an
explicit expression, and its invariance under changes of $\alpha$ and $D$ that
preserve $\alpha D^{q-1}$ is a separate declaration. For the lower bound, the
modified family is verified with its geometry (\cref{lem:uc-geometry}) and its
own simulation lemma (\cref{lem:uc-simulate}, in the form described above for
\cref{lem:simulate}); the $T+1$ queries that locate the replaced weights are
part of the simulating procedure, and the estimation bound of
\cref{lem:uc-variance} is used at horizon $2T+1$. That lemma is checked, like
\cref{lem:variance}, for every estimator that is measurable in the seed, with
the average over the seed taken in $[0,\infty]$; in the proof of
\cref{thm:uc}\,(ii) the squared error is bounded, because the output is
feasible. The formal rate of \cref{thm:uc}\,(ii) is
defined by a different but equal expression, and the equality with the right
side of \eqref{eq:uc-lower} is checked as well. \Cref{cor:small-curvature} is
checked both for the family and as a lower bound on the complexity
\eqref{eq:complexity} of the class of $\alpha$-strongly convex sets.

\paragraph{What is not formally verified.}
\Cref{prop:ball,prop:fw,prop:backtracking} have paper proofs only. Results of
other work that we quote without proof,
such as the Frank--Wolfe rates in \cref{app:comparisons} and on uniformly
convex sets, and the
$O(T^{-2})$ bound for exact FCFW of \citet{garber2015faster}, are not part of
the formalization, and neither are the numerical experiments.

\end{document}